%% file: main.tex
\documentclass[reqno]{amsart} 

\usepackage[margin=1.5in]{geometry}        

\usepackage{amsthm, amssymb, amsfonts, mathtools, thmtools}

\usepackage[english]{babel}                
\usepackage[utf8]{inputenc}                
\usepackage[T1]{fontenc}                   
\usepackage{anyfontsize}                   
\usepackage{exscale}                       
\usepackage[light]{plex-serif}             
\usepackage{newtxmath}                     
\SetSymbolFont{operators}{normal}{OT1}{plxSerif-TLF}{l}{n} 
\usepackage[cal=cm]{mathalpha}             
\usepackage[italic,basic,defaultmathsizes,LGRgreek,itgreek,upGreek]{mathastext} 
\AtBeginDocument{\let\varepsilon\epsilon\let\varphi\phi} 
\MTsetmathskips{f}{2mu}{0mu}              
\MTsetmathskips{j}{1mu}{0mu}              
\AtBeginDocument{\urlstyle{same}}          
\usepackage{needspace}                     
\usepackage[light]{plex-mono}              
\begingroup\fontencoding{T1}\fontfamily{plxSerif-TLF}\fontseries{l}\fontshape{n}\selectfont\endgroup
\DeclareFontShape{T1}{plxSerif-TLF}{l}{sc}{<->ssub * plxSerif-TLF/medium/n}{} 
\usepackage{microtype}                     
\usepackage{bbm}                           
\usepackage{amsmath}
\DeclareFontFamily{U}{skulls}{}
\DeclareFontShape{U}{skulls}{m}{n}{ <-> skull }{}

\usepackage{tikz, tikz-cd}                 
\usepackage{graphics,graphicx}             
\usepackage[all]{xy}                       
\usepackage{pdfpages} 

\usepackage{xcolor}                        
\usepackage{stackengine}                    

\usepackage[hypertexnames=false]{hyperref} 
\usepackage[shortlabels]{enumitem}         

\theoremstyle{plain}
\newtheorem{theorem}{Theorem}[section]
\newtheorem*{theorem*}{Theorem}
\newtheorem*{definition*}{Definition}
\newtheorem{lemma}[theorem]{Lemma}
\newtheorem{proposition}[theorem]{Proposition}
\newtheorem{corollary}[theorem]{Corollary}

\theoremstyle{definition}
\newtheorem{definition}[theorem]{Definition}

\newtheorem{example}[theorem]{Example}

\newtheorem{remark}[theorem]{Remark}

\newcommand{\N}{\mathbb{N}}        
\newcommand{\Z}{\mathbb{Z}}        
\newcommand{\Q}{\mathbb{Q}}        
\newcommand{\C}{\mathbb{C}}        
\newcommand{\kk}{\Bbbk}            
\newcommand{\CC}{\mathcal{C}}      

\newcommand{\id}{\mathrm{Id}}        
\newcommand{\op}{\mathrm{op}}        
\newcommand{\Hom}{\operatorname{Hom}}      
\newcommand{\Img}{\operatorname{Img}}      
\renewcommand{\Vec}{\mathrm{Vec}_{\kk}}    
\newcommand{\unit}{\mathbbm{1}}   
\newcommand{\ot}{\otimes}

\newcommand{\eval}{\mathord{\operatorname{ev}}}      

\setlist[enumerate,1]{label=\normalfont(\roman*)}  
\numberwithin{equation}{section}                 
\allowdisplaybreaks                              

\newif\ifmorphismappendix
\morphismappendixtrue   

\hypersetup{
  colorlinks  = true,
  urlcolor    = blue,
  linkcolor   = blue,
  citecolor   = black
}

\usetikzlibrary{fit,calc, backgrounds}
\usetikzlibrary{patterns}
\pgfdeclarelayer{background}
\pgfsetlayers{background,main}
\usetikzlibrary{arrows}
\usetikzlibrary{decorations.markings}

\tikzset{dotgrid/.style={line width=3pt, dash pattern=on 0mm off 10mm, line cap=round}}

\tikzset{
  string diagram/.style={
    baseline={([yshift=-.5ex]current bounding box.center)},
    every node/.style={inner sep=2.5, font=\footnotesize},
    scale=.4,
  }
}

\tikzset{
  marrow/.style={
    postaction={
      decorate,
      decoration={
        markings,
        mark=at position 0.5 with {\arrow{Latex}}
      }
    }
  }
}

\tikzset{
  tarrow/.style={
    postaction={
      decorate,
      decoration={
        markings,
        mark=at position 0.9990 with {\arrow{Latex}}
      }
    }
  }
}

\tikzset{
  sarrow/.style={
    postaction={
      decorate,
      decoration={
        markings,
        mark=at position 0 with {\arrow{Latex}}
      }
    }
  }
}

\tikzset{
  varwire/.style={
    dashed,
    dash pattern=on 3pt off 3pt,
    dash phase=1.5pt,
    line cap=round
  }
}

\usetikzlibrary{external}

\tikzcdset{arrow style=tikz, diagrams={>=stealth}}

\SelectTips{eu}{}

\newcommand{\diag}[2][]{%
  \vcenter{\hbox{\color{black}\includegraphics[#1]{#2}}}%
}

\makeatletter
\@namedef{subjclassname@2020}{%
  \textup{2020} Mathematics Subject Classification}
\makeatother

\begin{document}

	\title{Globalization of partial Hopf actions in braided monoidal categories}

	\author{Fabio Calder\'{o}n and H\'{e}ctor Pinedo}

	\address{Calder\'{o}n: Escuela de Matem\'{a}ticas, Universidad Industrial de Santander, Bucaramanga, Colombia}
	\email{facalmat@uis.edu.co}

	\address{Pinedo: Escuela de Matem\'{a}ticas, Universidad Industrial de Santander, Bucaramanga, Colombia}
	\email{hpinedot@uis.edu.co}

	\begin{abstract}
We prove that, in a braided monoidal category that is abelian and left closed, every partial action of a Hopf algebra~$H$ on an algebra~$A$ has a minimal enveloping action, which is unique up to a unique isomorphism and terminal among all enveloping actions. This enveloping action lies inside the convolution algebra~$[H,A]$, and its construction is functorial. The braiding need not be symmetric, and most proofs use string diagrams. Over vector spaces this result recovers the classical globalization theorem for partial actions of Hopf algebras; graded, super and anyonic vector spaces give further examples, as do abelian groups, whose tensor product is not exact.
	\end{abstract}


	\maketitle

	\section{Introduction}\label{sec:intro}

Partial actions of groups arose in operator algebras~\cite{Exe17}. They generalize global actions: the restriction of a global action to a subset that need not be invariant is a partial action, and this suggests the question of globalization, whether a partial action is the restriction of a global action on a larger set, called an enveloping action. An early instance is the globalization of local transformation groups of Lie groups on smooth manifolds, which need not be Hausdorff~\cite{Pal57}. For partial actions of topological groups on topological spaces, the question was studied in~\cite{Aba03} and~\cite{KL04}; it has also been considered for semilattices~\cite{KL04}, $2$-complexes~\cite{Ste03}, Polish and Borel spaces~\cite{PU17,PU18}, $C^*$-algebras~\cite{Aba03,EGG11} and, more recently, monoidal categories~\cite{BCK24}. For partial actions of groups on unital algebras, where the restriction is to an ideal, the answer is a globalization theorem by~\cite{DE05}, which~\cite{DJVR26} extends to algebras in a variety of non-associative algebras. For partial actions of Hopf algebras, introduced in~\cite{CJ08}, it is the globalization theorem together with the uniqueness of minimal enveloping actions~\cite{AB10}. 

The theory of partial actions has grown in many directions, among them partial (co)representations~\cite{DEP00,ABC+21,ABV15}, twisted partial actions~\cite{ABDP13}, partial actions and coactions of Hopf algebras on non-unital algebras~\cite{AF25,AF26}, and partial actions of groupoids~\cite{BP12,BP16,MP20} and of Hopf algebras on generalized matrix algebras~\cite{BBP26}. Globalization has also been an efficient tool in several of these directions, such as partial actions of groupoids and partial actions on non-unital algebras; see~\cite{Bat17,Dok19} for surveys.

Hopf algebras in a braided monoidal category, such as Hopf superalgebras and transmutations~\cite{Maj95}, act on algebras in the same category. We prove the globalization theorem for partial actions of Hopf algebras in this setting. Closest to our results are two works: twisted partial actions of a Hopf algebra on an algebra in a braided monoidal category are defined in~\cite{FGR13}, but their globalization is not treated there, and global actions of ordinary Hopf algebras on algebras in tensor categories are studied in~\cite{BD21}. Other categorical frameworks include geometrically partial actions~\cite{HV20}, geometric partial comodules~\cite{SV22}, the biactegory of partial modules~\cite{BHV27}, and partial actions of groups on monoidal categories, whose unital ones can be globalized in a functor category~\cite{BCK24}.

In~\S\ref{subsec:global_act} and~\S\ref{subsec:partial_act} we define global and partial actions of a bialgebra in a braided monoidal category~$\CC$; a global action restricts to a partial action on each unital right ideal (Proposition~\ref{prop:partialization}). Our main result, Theorem~\ref{thm:globalization} in~\S\ref{subsec:glob_act}, says that if $\CC$ is abelian and left closed and $H$ is a Hopf algebra in~$\CC$, then every partial action of~$H$ on an algebra~$A$ in~$\CC$ has an enveloping action: a global action of~$H$ on a non-unital algebra~$B$ in~$\CC$, with an embedding of~$A$ into~$B$ as a unital right ideal that recovers the partial action and generates~$B$ as an $H$-module. The antipode is used to show that the $H$-submodule of~$[H,A]$ generated by the image of~$A$ is closed under the product (Lemma~\ref{lem:B_module_alg}); \S\ref{subsec:no_antipode} gives a bialgebra for which this closure, and with it the existence of an enveloping action, fails.

In~\S\ref{subsec:minimal} we define minimality, which for vector spaces coincides with the classical definition of~\cite{AB10} (Proposition~\ref{prop:minimal_forms}). The enveloping action of Theorem~\ref{thm:globalization} is minimal (Proposition~\ref{prop:standard_minimal}), minimal enveloping actions are unique up to a unique isomorphism, and every enveloping action maps onto the minimal one by a unique morphism (Theorem~\ref{thm:uniqueness} and Corollary~\ref{cor:minimal_unique}). Following the theorems for symmetric partial actions in~\cite{AF25}, minimal enveloping actions have a universal property (Theorem~\ref{thm:universal}), and globalization is a functor (Corollary~\ref{cor:functor}). This functor preserves finite products (Proposition~\ref{prop:products}). Uniqueness and the universal property hold for a bialgebra and without assuming the symmetry condition~\eqref{eq:pa4}. In~\S\ref{subsec:two_sided} we show that the image of~$A$ in a minimal enveloping action is a two-sided ideal if and only if~\eqref{eq:pa4} holds (Proposition~\ref{prop:two_sided}).

Most proofs are chains of string diagrams~\cite{JS91,JS93}, valid for any braiding: no step uses the symmetry of the braiding. Internal Homs replace elements: the internal Hom from~$H$ to~$A$ is a convolution algebra with a global action of~$H$ (Lemma~\ref{lem:conv_alg} and Proposition~\ref{prop:conv_act}), inside which we build the enveloping action. Section~\ref{sec:prelim} sets up this calculus. In~\cite[\S4.2.1]{Wal24}, a right ideal of an algebra in an abelian monoidal category is defined by three commutative diagrams; we take one string-diagram identity as the axiom, derive the other two, and add unital right ideals, whose unit need not be that of the ambient algebra (\S\ref{subsec:ideals}). We draw the left internal Hom on a shaded region, with a dashed string for its contravariant argument (\S\ref{subsec:conv_alg}); this notation uses no symmetry, and it is close to the bracketing calculus for closed symmetric monoidal categories developed independently in~\cite{RDG26}.

A running example of Section~\ref{sec:glob_act} is a partial action of the group algebra of a cyclic group of order three that is not global (Example~\ref{ex:induced}) and does not satisfy~\eqref{eq:pa4}, with a minimal enveloping action that has a unit (Example~\ref{ex:not_symmetric}). Section~\ref{sec:examples} specializes the results to vector spaces, where they recover the classical globalization theorems~\cite{AB10} (\S\ref{subsec:vec}), to graded vector spaces with any braiding given by a bicharacter (\S\ref{subsec:vecg}), to super vector spaces, where an enveloping action can have no unit, already for even objects (\S\ref{subsec:super}), and to anyonic vector spaces, where a transmutation gives a partial action whose axioms depend on the braiding (\S\ref{subsec:anyonic}); another example shows that the antipode cannot be dropped (\S\ref{subsec:no_antipode}), and a last one, in abelian groups, that Theorem~\ref{thm:globalization} applies although the tensor product is not exact (\S\ref{subsec:nonflat}).

\ifmorphismappendix
An appendix, included only in the arXiv version of this paper, rewrites the diagrammatic proofs as composites of morphisms, for readers who prefer formulas to string diagrams and for checking each diagrammatic step symbol by symbol.
\fi

In a separate paper, already in progress, we will study the Morita theory of these partial actions, which generalizes the Morita equivalence between the partial skew group ring and the skew group ring of an enveloping action~\cite[Thm.~5.4]{DE05} and its analogue for the partial smash product of a Hopf algebra~\cite[Thm.~4]{AB10}.

\subsection*{Conventions}
String diagrams are read from top to bottom, and composition of morphisms from right to left. We write~$c$ for the braiding of a category, $S$ for the antipode of a Hopf algebra and~$\kk$ for an arbitrary field. Monoidal categories are treated as strict. The standing hypothesis of Section~\ref{sec:glob_act} is a bialgebra in a braided monoidal category; left closedness, abelianness and the antipode are assumed only where they are needed, and no result assumes the braiding to be symmetric. Algebras have a unit unless they are called non-unital, and partial actions are left-sided.

\subsection*{Acknowledgements}
The authors were supported by the Vicerrector\'{i}a de Investigaci\'{o}n y Extensi\'{o}n of the Universidad Industrial de Santander under project code 4463, \emph{Acciones parciales de \'{a}lgebras de Hopf, sus generalizaciones y t\'{o}picos relacionados}. The string diagrams were drawn with the Ipe extensible drawing editor (\url{https://ipe.otfried.org}).

During the preparation of this work the authors used Claude Opus 5.5 and GPT-6.2 to assist with searching the literature and verifying citations, and with language editing; they also helped with drafting some proofs and examples, and with computations. The authors reviewed and edited the content as needed and take full responsibility for it.

\section{Preliminaries and notation}\label{sec:prelim}
This section fixes notation and collects the monoidal-category language that we shall use. We refer the reader to~\cite{EGNO15,ML98,Par77,Wal24} for background on monoidal categories and on algebras and modules in them, to~\cite{HM23} for a recent account of string-diagram calculus, with monads and comonads drawn as monoids and comonoids, and to~\cite{Bor94,Kel82,Str07} for closed monoidal categories.

\subsection{Monoidal and braided categories}\label{subsec:mon_cat}
Let $(\CC,\otimes,\unit,a,l,r)$ be a monoidal category, with monoidal product $\otimes$, monoidal unit $\unit$, and associativity and unitality constraints $a$, $l$, $r$; the defining coherence axioms can be found, for example, in~\cite{EGNO15}. We work throughout with strict monoidal categories, that is, those for which $a$, $l$, $r$ are identities, and suppress the constraints from the notation. By Mac~Lane's coherence theorem every monoidal category is monoidally equivalent to a strict one, so this entails no loss of generality. Our primary example is $\CC=\Vec$, the category of $\kk$-vector spaces; it is not strict but is treated as such in the usual way, again by coherence.

Morphisms in $\CC$ are depicted by string diagrams: the identity $\id_X$ of an object $X$ is a vertical strand labeled by~$X$, the monoidal product of two morphisms is their horizontal juxtaposition, and composition is vertical stacking; for morphisms $f \colon X \to Y$, $g \colon Y \to Z$ and $f' \colon X' \to Y'$ in~$\CC$,
	\[
	\id_X \; = \; \diag{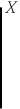}\;, \qquad f \; = \; \diag{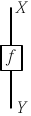}\;, \qquad g \circ f \; = \; \diag{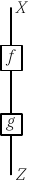}\;, \qquad f \ot f' \; = \; \diag{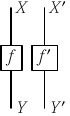}\;.
	\]
We shall freely denote a monoidal category simply by $\CC$, omitting reference to its monoidal structure when this is unambiguous, and use subscripts to disambiguate when several (co)algebra objects are in play. In all diagrammatic proofs, a red box highlights the subregion to which a previously established relation is applied in the next step.

We also use freely the \emph{level exchange} move
		\[
(f \otimes \id) \circ (\id \otimes g) \; = \; f \otimes g \; = \; (\id \otimes g) \circ (f \otimes \id),
		\]
valid by the bifunctoriality of~$\otimes$, to slide morphisms along parallel strands without further comment. Strings carry labels only where their objects are not clear from the context; in a chain of equalities, the later diagrams keep the inputs and outputs of the first in their places and label only the objects that no earlier diagram shows.

A monoidal category $\CC$ is called \emph{braided} if it is equipped with a natural isomorphism $c = \{ c_{X,Y}: X \otimes Y \xrightarrow{\sim} Y \otimes X \}_{X,Y \in \CC}$ (\emph{braiding}). In string diagram notation this is depicted as:
	\[
	c_{X,Y} \; = \;
	 \diag{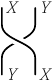}\;.
	\]
Here the strand of~$X$, which enters on the left, passes over the strand of~$Y$. In all our diagrams, this crossing denotes the braiding, and the crossing in which the strand of~$X$ passes under the strand of~$Y$ denotes the \emph{reverse braiding} $\bar c_{X,Y} := c_{Y,X}^{-1} \colon X \otimes Y \to Y \otimes X$. Each such crossing is drawn with a gap in the strand that passes under. The braiding is required to satisfy the \emph{hexagon identities}:
	\begin{gather}
		c_{X, Y \otimes Z} = (\id_Y \otimes c_{X,Z}) \circ (c_{X,Y} \otimes \id_Z), \label{eq:braid1}\\
		c_{X \otimes Y, Z} = (c_{X,Z} \otimes \id_Y) \circ (\id_X \otimes c_{Y,Z}). \label{eq:braid2}
	\end{gather}
Since $\CC$ is strict, \eqref{eq:braid1} with $Y = Z = \unit$ gives $c_{X,\unit} = c_{X,\unit} \circ c_{X,\unit}$, and \eqref{eq:braid2} with $X = Y = \unit$ gives $c_{\unit,Z} = c_{\unit,Z} \circ c_{\unit,Z}$; as these morphisms are invertible, $c_{X,\unit} = \id_X$ and $c_{\unit,Z} = \id_Z$ for all objects $X, Z \in \CC$. Furthermore, $\CC$ is called a \emph{symmetric monoidal category} if it is braided and, in addition, the braiding obeys $c_{Y,X} \circ c_{X,Y} = \id_{X \otimes Y}$ for all objects $X, Y \in \CC$. In this case $\bar c_{X,Y} = c_{X,Y}$, so the two crossings of the strands of~$X$ and~$Y$ denote the same morphism.

By naturality of the braiding, for any morphisms $f : X \to Y$ and $g : Z \to W$ one has
	\begin{equation}\label{eq:nat_braid}\tag{NAT}
		\diag{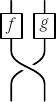}
		\; = \;
		\diag{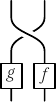}
	\end{equation}
as string diagrams.

To simplify computations, we adopt the \emph{leg-numbering notation}. For $n \ge 2$, objects $X_1, \dots, X_n \in \CC$, and $1 \le i \le n-1$, set
	\[
	c_i \; := \; \id_{X_1} \otimes \cdots \otimes \id_{X_{i-1}} \otimes c_{X_i, X_{i+1}} \otimes \id_{X_{i+2}} \otimes \cdots \otimes \id_{X_n},
	\]
i.e.\ the braiding is applied only to the $i$-th and $(i+1)$-st tensor factors. These morphisms satisfy the \emph{far-commutativity relations} $c_i \circ c_j = c_j \circ c_i$ whenever $|i-j| \ge 2$. Leg indices always refer to all the tensor factors at the point of the composite where the symbol acts.

\subsection{Algebras and coalgebras}\label{subsec:alg}

A \emph{non-unital algebra} in~$\CC$, that is, a not necessarily unital one, is a pair $(A, m)$, where $A$ is an object of $\CC$ and $m : A \otimes A \to A$ (\emph{multiplication}) is a morphism in $\CC$ subject to the \emph{associativity} axiom. A \emph{(unital) algebra} in $\CC$ is a triple $(A, m, u)$, where $(A, m)$ is a non-unital algebra in~$\CC$ and $u : \unit \to A$ (\emph{unit}) is a morphism in $\CC$ subject, moreover, to the \emph{unitality} axiom. We depict $m$ and $u$ respectively by
\[m \; = \; \diag{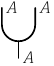} \;
\qquad \text{and} \qquad u \; = \; \diag{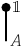} \; ,
\]
and the associativity and unitality axioms read
	\begin{equation}\label{eq:alg}
		\diag{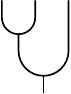}
		\; = \;
		\diag{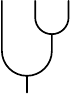}
		\qquad \text{and} \qquad
		\diag{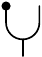}
		\; = \;
		\diag{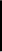}
		\; = \;
		\diag{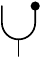} \; . \tag{ALG}
\end{equation}
Thus a non-unital algebra is only required to satisfy the first equation of~\eqref{eq:alg}, and every algebra is a non-unital algebra once its unit is forgotten.

Dually, a \emph{(counital) coalgebra} in $\CC$ is a triple $(C, \Delta, \varepsilon)$, where $C$ is an object of $\CC$, $\Delta : C \to C \otimes C$ (\emph{comultiplication}) is a morphism in $\CC$ subject to the \emph{coassociativity} axiom, and $\varepsilon : C \to \unit$ (\emph{counit}) is a morphism in $\CC$ subject, moreover, to the \emph{counitality} axiom. We depict $\Delta$ and $\varepsilon$ respectively by
	\[
	\Delta \; = \; \diag{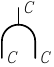}
	\qquad \text{and} \qquad
	\varepsilon \; = \; \diag{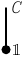} \; ,
	\]
and the coassociativity and counitality axioms read
	\begin{equation}\label{eq:coalg}
		\diag{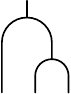}
		\; = \;
		\diag{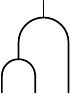}
		\qquad \text{and} \qquad
		\diag{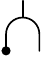}
		\; = \;
		\diag{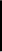}
		\; = \;
		\diag{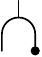}\; . \tag{COAL}
\end{equation}
A \emph{morphism of non-unital algebras} $f : (A, m_A) \to (B, m_B)$, also called a \emph{multiplicative} morphism, is a morphism $f : A \to B$ in $\CC$ that preserves the multiplication, and a \emph{morphism of algebras} $f : (A, m_A, u_A) \to (B, m_B, u_B)$ is a morphism of non-unital algebras that also preserves the unit; these two conditions read, respectively,
	\[
	\diag{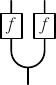}
	\; = \;
	\diag{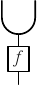}
	\qquad \text{and} \qquad
	\diag{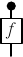}
	\; = \;
	\diag{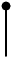}
	\;.
	\]

\subsection{Ideals and subalgebras}\label{subsec:ideals}
Throughout this subsection, let $A$ denote a non-unital algebra in a monoidal category $\CC$, with multiplication~$m_A$; when $A$ needs to be unital, we say so and write $u_A$ for its unit. A \emph{right ideal} of $A$ is a triple $(I,\iota,\rho)$, where $I \in \CC$ is an object, $\iota: I \hookrightarrow A$ is a monomorphism in $\CC$ (so $I$ is a subobject of $A$), and $\rho: I \otimes A \to I$ is a morphism in $\CC$, which we depict as
	\[
	\iota \; = \;
	\diag{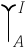}
	\qquad \text{and} \qquad
	\rho \; = \;
	 	\diag{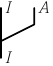}\;,
	\]
such that
	\begin{equation}
		m_A \circ (\iota \otimes \id_A) = \iota \circ \rho, \label{eq:ri1}\tag{RI1}
	\end{equation}
which can be rendered in string diagrams as
	\[
	\diag{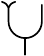}
	\; = \;
	 \diag{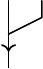}\; .
	\]

In $\CC = \Vec$, the map $\rho$ recovers the right action of a $\kk$-algebra, possibly without unit, on one of its right ideals. We next state some useful identities.

\needspace{5\baselineskip}
\begin{lemma}\label{lem:ideal1}
Let $(I,\iota,\rho)$ be a right ideal of~$A$.
\begin{enumerate}
\item The morphism~$\rho$ satisfies
	\begin{equation}
		\rho \circ (\rho \otimes \id_A) = \rho \circ (\id_I \otimes m_A). \label{eq:ri2}\tag{RI2}
	\end{equation}
\item If $A$ is unital, then
	\begin{equation}
		\rho \circ (\id_I \otimes u_A) = \id_I. \label{eq:ri3}\tag{RI3}
	\end{equation}
\item The morphism
\begin{equation}\label{eq:ri4}\tag{RI4} m_I := \rho \circ (\id_I \otimes \iota)
\end{equation}
satisfies
\begin{equation}\label{eq:ri5}\tag{RI5} \iota \circ m_I = m_A \circ (\iota \otimes \iota),
\end{equation}
and $(I,m_I)$ is a non-unital algebra in~$\CC$.
\end{enumerate}
\end{lemma}
In string diagrams, \eqref{eq:ri2} and~\eqref{eq:ri3} read
	\[
	\diag{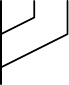}
	\; = \;
	\diag{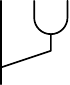}
	\qquad \text{and} \qquad
	\diag{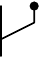}
	\; = \;
	\diag{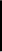}\; .
	\]
\begin{proof}
(i) By~\eqref{eq:ri1} and the associativity of~$m_A$,
\begin{align*}
			\iota \circ \rho \circ (\rho \otimes \id_A)
			&\; = \; \diag{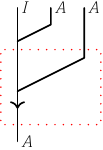}
			\; \overset{\eqref{eq:ri1}}{=} \; \diag{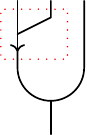}
			\; \overset{\eqref{eq:ri1}}{=} \; \diag{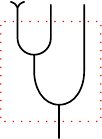}\displaybreak[0]\\
			&\; \overset{\eqref{eq:alg}}{=} \; \diag{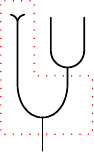}
			\; \overset{\eqref{eq:ri1}}{=} \; \diag{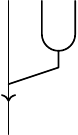}
			\; = \; \iota \circ \rho \circ (\id_I \otimes m_A),
\end{align*}
and canceling the monomorphism~$\iota$ yields~\eqref{eq:ri2}.

(ii) Similarly, if $A$ is unital,
		\[
			\iota \circ \rho \circ (\id_I \otimes u_A)
			\; = \; \diag{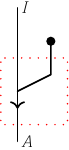}
			\; \overset{\eqref{eq:ri1}}{=} \; \diag{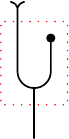}
			\; \overset{\eqref{eq:alg}}{=} \; \diag{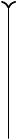}
			\; = \; \iota,
		\]
so canceling~$\iota$ yields~\eqref{eq:ri3}.

(iii) By the definition of $m_I$ we have
		\[	m_I \; = \; \diag{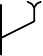}
		\qquad \Rightarrow \qquad
		\iota \circ m_I \; = \;
		\diag{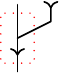}
		\; \overset{\eqref{eq:ri1}}{=} \;
		\diag{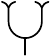}
		\; = \; m_A \circ (\iota \otimes \iota),
		\]
which establishes \eqref{eq:ri5}.

To prove associativity of $m_I$, we compute:
		\begin{align*}
			\iota \circ m_I \circ (\id_I \otimes m_I)
			&\; \overset{\eqref{eq:ri5}}{=} \;
			\diag{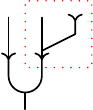}
			\; \overset{\eqref{eq:ri5}}{=} \;
			\diag{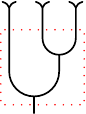}
			\; \overset{\eqref{eq:alg}}{=} \;
			\diag{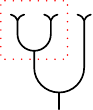}
			\; \overset{\eqref{eq:ri5}}{=} \;
			\diag{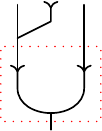}\\
			&\; \overset{\eqref{eq:ri5}}{=} \; \iota \circ m_I \circ (m_I \otimes \id_I).
		\end{align*}
Since $\iota$ is a monomorphism, $m_I$ is associative.
	\end{proof}

The previous result might be folklore (for part~(iii), cf.~\cite[Prop.~4.11]{Wal24}, stated there for two-sided ideals), but we include it to illustrate the use of string diagrams. Usually~\eqref{eq:ri2} and~\eqref{eq:ri3} are taken as part of the definition of a right ideal of an algebra.

A \emph{left ideal} of $A$ is a triple $(I,\iota,\lambda)$, where $\iota\colon I\hookrightarrow A$ is a monomorphism and $\lambda\colon A\ot I\to I$ is a morphism in~$\CC$ such that
\begin{equation}
m_A\circ(\id_A\ot\iota)=\iota\circ\lambda. \label{eq:li1}\tag{LI1}
\end{equation}
By the mirror image of the first chain of the proof of Lemma~\ref{lem:ideal1}, it satisfies
\begin{equation}
\lambda\circ(\id_A\ot\lambda)=\lambda\circ(m_A\ot\id_I), \label{eq:li2}\tag{LI2}
\end{equation}
and, if $A$ is unital, by the mirror image of the second chain, $\lambda\circ(u_A\ot\id_I)=\id_I$. A pair $(I,\iota)$ is a \emph{two-sided ideal} of~$A$ if it admits morphisms $\rho$ and $\lambda$ that make it a right and a left ideal. These definitions, like that of a right ideal above, use only the monoidal structure of~$\CC$.

We say that a right ideal $I$ of $A$ is \emph{unital} if it is endowed with a morphism $u_I : \unit \to I$ such that $(I, m_I, u_I)$ becomes a unital algebra in $\CC$, where $m_I$ is as in~\eqref{eq:ri4}. Note that this notion makes sense even if $A$ is not unital. We now record several useful consequences of the unitality of~$I$.

\begin{lemma}\label{lem:ideal2}	Let $(I, \iota, \rho)$ be a unital right ideal of $A$. Then the following identities hold:
\begin{gather}
	\rho \circ (\id_I \otimes (\iota \circ u_I)) = \id_I = \rho \circ (u_I \otimes \iota), \label{eq:ri6}\\
			\rho \circ (\rho \otimes \id_A) = \rho\circ(\id_I \otimes \iota) \circ (\rho \otimes \rho) \circ (\id_{I\otimes A} \otimes u_I \otimes \id_A). \label{eq:ri7}
\end{gather}
	\end{lemma}
\begin{proof}	The first identity is obtained immediately by substituting~\eqref{eq:ri4} into the unitality condition. In string-diagram form:
		\[
		\diag{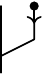}
		\; = \;
		\diag{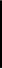}
		\; = \;
		\diag{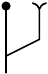}
		\]

For the second relation, we proceed as follows:
		\begin{align*}
			\rho \circ (\rho \otimes \id_A)
			&\; = \;
			\diag{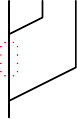}
			\; \overset{\eqref{eq:ri6}}{=} \;
			\diag{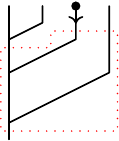}
			\; \overset{\eqref{eq:ri2}}{=} \;
			\diag{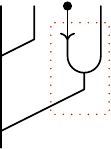}
			\; \overset{\eqref{eq:ri1}}{=} \;
			\diag{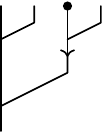}\\
			&\; = \; \rho\circ(\id_I \otimes \iota) \circ (\rho \otimes \rho) \circ (\id_{I\otimes A} \otimes u_I \otimes \id_A).
		\end{align*}
	\end{proof}

While the second relation~\eqref{eq:ri7} may appear somewhat technical, it actually encodes a familiar compatibility from the classical setting: if $I$ is a right ideal of a $\kk$-algebra $A$, possibly without unit, and $I$ has a unit element $1_I$, then for all $x \in I$ and $a,b \in A$ we have $xab = (xa)(1_I b)$, because $xa \in I$. This basic observation will be used in an essential way in the arguments on partial actions.

Let $A$ be unital. If a right ideal $I$ of $A$, unital or not, \emph{contains} the unit of $A$, that is, if $u_A = \iota \circ u_I$ for a morphism $u_I \colon \unit \to I$, then $\iota$ is an isomorphism, so $I \cong A$ as algebras in $\CC$ and $I$ is unital with unit~$u_I$ (cf.~\cite[Cor.~4.12]{Wal24}). Our definition of a unital right ideal does not impose this containment.

We finish this subsection with subalgebras. A \emph{non-unital subalgebra} of $A$ is a pair $(B, \iota)$, where $B$ is an object of $\CC$ that carries a multiplication $m_B \colon B \otimes B \to B$, with no unit prescribed, and $\iota : B \hookrightarrow A$ is a monomorphism in $\CC$ (so $B$ is a subobject of $A$) such that $\iota \circ m_B = m_A \circ (\iota \otimes \iota)$; then $(B,m_B)$ is a non-unital algebra, since $\iota$ is a monomorphism. If $A$ is unital, a \emph{subalgebra} of $A$ is a pair $(B, \iota)$, where $(B, m_B, u_B)$ is an algebra in $\CC$ and $\iota : B \hookrightarrow A$ is a monomorphism in $\CC$ which is also a morphism of algebras; in particular $\iota \circ u_B = u_A$, and $(B, \iota)$ is a non-unital subalgebra of~$A$.

	\subsection{Bialgebras and Hopf algebras}\label{subsec:Hopf}

A \emph{bialgebra} in a braided monoidal category $\CC$ is a quintuple $(H, m, u, \Delta, \varepsilon)$ such that $(H, m, u)$ is an algebra, $(H, \Delta, \varepsilon)$ is a coalgebra, and the following compatibility relations hold:
	\begin{gather}
		\Delta \circ m = (m \otimes m) \circ (\id_H \otimes c_{H,H} \otimes \id_H) \circ (\Delta \otimes \Delta), \qquad \Delta \circ u = u \otimes u, \label{eq:bi1}\tag{BI1}\\
		\varepsilon \circ m = \varepsilon \otimes \varepsilon, \qquad
		\varepsilon \circ u = \id_{\unit}. \label{eq:bi2}\tag{BI2}
	\end{gather}

Because the braiding ensures that the tensor product of two algebras in $\CC$ naturally acquires an algebra structure, equation~\eqref{eq:bi1} states that $\Delta$ is a homomorphism of algebras. Similarly, the monoidal unit $\unit$ comes equipped with a canonical algebra structure, and \eqref{eq:bi2} expresses that $\varepsilon$ is an algebra homomorphism.

Finally, a \emph{Hopf algebra} in a braided monoidal category $\CC$ is a  bialgebra in $\CC$ together with a morphism $S: H \to H$ in $\CC$ (\emph{antipode}) such that
\begin{equation}\label{eq:antipode}\tag{HOPF}
m \circ (\id_H \otimes S) \circ \Delta = u \circ \varepsilon = m \circ (S \otimes \id_H) \circ \Delta,
	\end{equation}
called the \emph{antipode axiom}. The antipode is depicted in string diagrams by a white circle with a plus sign inside,
	\[
	S \; = \;
	 \diag{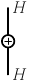}\;,
	\]
and the antipode axiom then is
    \[
    \diag{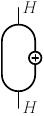}
    \; = \;
     \diag{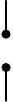}
    \; = \;
     \diag{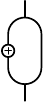} \; .
    \]

\subsection{Internal Homs and the convolution algebra}\label{subsec:conv_alg}

Let $\CC$ be a monoidal category. We say that $\CC$ is \emph{left closed} if, for every object $X \in \CC$, the functor $X \ot - : \CC \to \CC$ admits a right adjoint, denoted by $[X,-] : \CC \to \CC$. Equivalently, for all objects $Y,Z \in \CC$ there is a natural bijection
	\begin{equation}\label{eq:cmc}\tag{ADJ}
		\Hom_{\CC}(X \ot Z, Y) \cong \Hom_{\CC}(Z, [X,Y]).
	\end{equation}
The resulting bifunctor $[-,-] : \CC^{\op} \times \CC \to \CC$ is called the \emph{left internal Hom}. In particular, left closedness guarantees that each functor $X \ot -$ preserves colimits and hence is right exact whenever $\CC$ is abelian. Some authors use the mirror convention, in which closedness, or left closedness, refers to right adjoints of the functors $- \ot X$.

Right closed monoidal categories are defined dually, and a monoidal category is \emph{biclosed} if it is both left and right closed; a braided monoidal category that is closed on one side is biclosed; see~\cite[p.~78]{Str07} and~\cite[App.~B.1.2 and B.2.3]{AM20}.

Graphical calculi for (symmetric) closed monoidal categories have been developed in several places; see, for example, \cite{AGSZ22,BS11,GZ24}, and~\cite{Sel11} for a survey of graphical languages for monoidal categories. However, to our knowledge there is no standard graphical notation for internal Homs. The notation we adopt below is tailored to the computations in this paper; as we became aware during the preparation of this manuscript, it closely aligns with the bracketing calculus of \cite{RDG26}.

Let $\CC$ be a left closed monoidal category. For any objects $X, Y \in \CC$, we depict
	\[
	[X,Y] \; = \;
	\diag{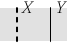}\; .
	\]
This convention sets it apart from the standard diagram for $X \ot Y$, while simultaneously highlighting its role as an adjoint. Observe that the first argument of the internal Hom is drawn as a dashed wire, to stress its contravariant behavior. In \cite{RDG26} this is achieved by equivalently considering directed strings.

The picture of an internal Hom lies on a shaded region. When the first argument of an internal Hom is a product, as in~$[X \ot Y, V]$, its dashed strings lie, from left to right, in the order~$Y$, $X$, since $[X \ot Y, V] \cong [Y,[X,V]]$:
	\[
	[X \ot Y, V] \; = \; \diag{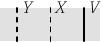}\;.
	\]
A morphism drawn on several of them then appears rotated by a half turn, as in the picture of the morphism~$[f,\id_V] \colon [X \ot Y, V] \to [Z,V]$ induced by a morphism~$f \colon Z \to X \ot Y$:
	\[
	[f,\id_V] \; = \; \diag{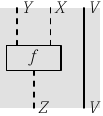}\;.
	\]
Where no step of a proof evaluates an internal Hom~$[X,Y]$, we draw it as a plain string labeled~$[X,Y]$, without a shaded region:
	\[
	[X,Y] \; = \; \diag{Graphics/02-prelim-b/curry1.pdf} \quad \text{or} \quad \diag{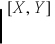}\;.
	\]

We recall some basic facts about internal Homs. Setting $Z = [X,Y]$ in \eqref{eq:cmc}, the identity $\id_{[X,Y]}$ corresponds to a canonical \emph{evaluation} morphism
\begin{equation}\label{eq:eval}
\eval_{X,Y} : X \ot [X,Y] \longrightarrow Y, \qquad  \forall \; X,Y\in \CC.
\end{equation}
This morphism is precisely the counit of the adjunction at $Y$. In string diagrams, it is depicted as
	\[
	\eval_{X,Y} \; = \;
	 \diag{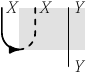}\;.
	\]
Let $f: X \ot Z \to Y$ be a morphism in $\CC$, and let $\widehat{f} : Z \to [X,Y]$ denote the transpose of $f$ under the bijection~\eqref{eq:cmc}. Then
	\begin{equation}\label{eq:curry}
		f = \eval_{X,Y} \circ (\id_X \ot \widehat{f}).
	\end{equation}
The morphism $\widehat{f}$, also called the \emph{curried form} of $f$ under the adjunction, is uniquely characterized by this identity. In string-diagram notation, this relationship is depicted as
	\[
	\diag{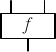}
	\;=\;
	 \diag{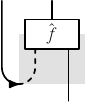}\; .
	\]
In particular, a morphism $\xi \colon Z \to [X,Y]$ is determined by the composite $\eval_{X,Y} \circ (\id_X \ot \xi)$, of which it is the curried form; we refer to this as the uniqueness of currying. In string diagrams, for morphisms $\xi, \xi' \colon Z \to [X,Y]$,
	\[
	\diag{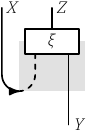}
	\; = \;
	\diag{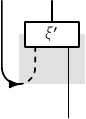}
	\qquad \text{implies} \qquad
	\diag{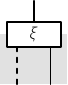}
	\; = \;
	\diag{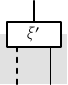}\;.
	\]
We call $f$ the \emph{uncurried form} of~$\widehat{f}$; by~\eqref{eq:curry} and the uniqueness of currying, currying and uncurrying are mutually inverse.

Furthermore, given objects $X, Y, Z, W \in \CC$ and morphisms $g : Z \to X$, $h : Y \to W$ in $\CC$, the left internal Hom functor yields an induced morphism $[g,h] : [X, Y] \to [Z, W]$. In terms of string diagrams, we represent this as
	\[
	[g,h]
	\; = \;
	\diag{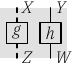}\; .
	\]
Here, the shaded boxes serve to further distinguish this from the diagram for $g \ot h$. Observe that, because the functor $[-,-]$ is contravariant in its first variable, the box~$g$ on the dashed strand has its source~$Z$ below and its target~$X$ above, against the top-to-bottom reading of diagrams; the dashed string signals this reversal.

By the adjunction, the morphism $[g,h]$ is uniquely determined by the relation
	\begin{equation}\label{eq:curry1}
		\eval_{Z,W} \circ (\id_Z \ot [g,h]) = h \circ \eval_{X,Y} \circ (g \ot \id_{[X,Y]}),
	\end{equation}
which can be represented diagrammatically as:
	\[
	\diag{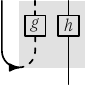}
	\; = \;
	\diag{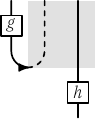}
	\; .
	\]

If $\CC$ is braided and left closed, then for objects $X, Y, Z, W \in \CC$ we may form the composite
	\[
	(\eval_{X,Z} \ot \eval_{Y,W}) \circ c_{2} \colon X \ot Y \ot [X,Z] \ot [Y,W] \longrightarrow Z \ot W,
	\]
whose currying is
	\[
	\tau_{X,Y,Z,W} : [X,Z] \ot [Y,W] \to [X \ot Y, Z \ot W],
	\]
satisfying
	\begin{equation}
		\eval_{X \ot Y, Z \ot W} \circ (\id_{X \ot Y} \ot \tau_{X,Y,Z,W} ) = (\eval_{X,Z} \ot \eval_{Y,W}) \circ c_{2}. \label{eq:curry2}
	\end{equation}
We represent $\tau_{X,Y,Z,W}$ by the diagram
	\[
	\tau_{X,Y,Z,W} \; = \;
	  \diag{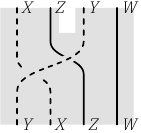}\; .
	\]
In this picture, the top boundary indicates that the source is a product of two internal Homs, while the bottom boundary corresponds to a single internal Hom whose arguments are themselves products. The crossings in the shaded region are part of this picture and do not denote braidings on their own; the picture is our notation for the morphism~$\tau_{X,Y,Z,W}$ defined by~\eqref{eq:curry2}. In string diagrams, \eqref{eq:curry2} reads
\[
\diag{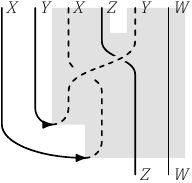} \; = \; \diag{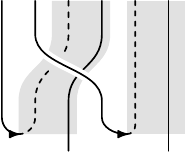}\;,
\]
where, on the left, the evaluation of~$X \ot Y$ is drawn as the evaluation of~$Y$ followed by that of~$X$, in agreement with the order $Y$, $X$ of the dashed strings.

In addition, for each object $X\in\CC$, the right unit constraint $r_X : X \ot \unit \to X$, which is the identity under our assumption that $\CC$ is strict, has a currying $\varphi_X : \unit \to [X,X]$. This is precisely the unit of the adjunction at~$\unit$, and satisfies
	\begin{equation}
		\eval_{X,X} \circ (\id_X \ot \varphi_X) = \id_X. \label{eq:curry3}
	\end{equation}
Graphically, we draw:
	\[
	\varphi_X \; = \;
	  \diag{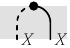}\;.
	\]

When $\CC = \Vec$, the object $[X,Y]$ is simply the Hom space $\Hom_{\kk}(X,Y)$. In this situation, the morphism $\tau$ is identified with the tensor product of linear maps, and $\varphi_X$ is identified with the scalar multiplication map. Moreover, the construction below reproduces the usual convolution product on $\Hom_{\kk}(C,A)$, where $A$ is a $\kk$-algebra and $C$ is a $\kk$-coalgebra.

\begin{lemma}\label{lem:conv_alg}
Let $\CC$ be a braided monoidal category that is left closed, $A$ an algebra in $\CC$, and $C$ a coalgebra in $\CC$. Define the morphisms
\begin{gather}
			m_{[C,A]} := [\Delta_C, m_A] \circ \tau_{C,C,A,A} : [C,A] \ot [C,A] \to [C,A], \label{eq:conv1} \\
			u_{[C,A]} := [\varepsilon_C, u_A] \circ \varphi_{\unit} : \unit \to [C,A]. \label{eq:conv2}
		\end{gather}
Then $([C, A], m_{[C,A]}, u_{[C,A]})$ is an algebra in $\CC$, called the \emph{convolution algebra} associated with $C$ and $A$. In addition, the following identities are satisfied:
		\begin{gather}
			\eval_{C,A} \circ (\id_C \ot m_{[C,A]})
			= m_A \circ (\eval_{C,A} \ot \eval_{C,A}) \circ c_{2} \circ (\Delta_C \ot \id_{[C,A] \ot [C,A]}), \label{eq:conv3} \\
			\eval_{C,A} \circ (\id_C \ot u_{[C,A]})
			= u_A \circ \varepsilon_C. \label{eq:conv4}
		\end{gather}
	\end{lemma}

\begin{proof}
	This construction of the convolution algebra is classical; for a braided monoidal category, see \cite[Prop.~B.9]{AM20}, and see also \cite{Day70} and \cite[Lem.~2.3]{HLV17}. The displayed identities follow from \eqref{eq:curry1}, \eqref{eq:curry2}, and \eqref{eq:curry3}. To draw their derivations, we represent the operations on $[C,A]$, as defined in~\eqref{eq:conv1} and~\eqref{eq:conv2}, by
	\[
	m_{[C,A]} \; = \; \diag{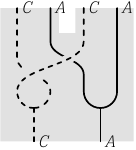} \qquad \text{and} \qquad u_{[C,A]} \; = \; \diag{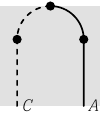}\;.
	\]
In the picture of~$m_{[C,A]}$, the junction of the dashed strings is~$\Delta_C$, rotated by a half turn: the second factor~$C_{(2)}$ of~$C \ot C$ is on its left leg. Then the two sides of~\eqref{eq:conv3} are the ends of the chain
	\[
	\diag[scale=0.85]{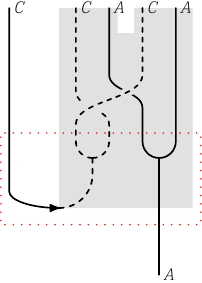}
	\; \overset{\eqref{eq:curry1}}{=} \;
	\diag[scale=0.85]{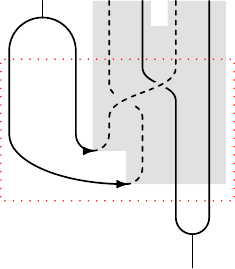}
	\; \overset{\eqref{eq:curry2}}{=} \;
	\diag[scale=0.85]{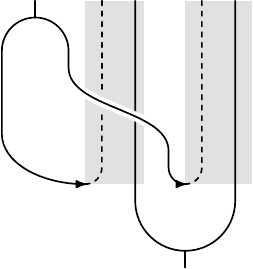}\;,
	\]
and the two sides of~\eqref{eq:conv4} are the ends of the chain
	\[
	\diag[scale=0.85]{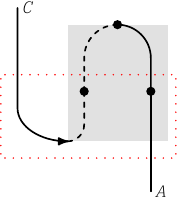}
	\; \overset{\eqref{eq:curry1}}{=} \;
	\diag[scale=0.85]{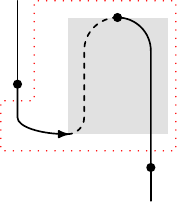}
	\; \overset{\eqref{eq:curry3}}{=} \;
	\diag{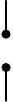}\;. \qedhere
	\]
	\end{proof}

	\subsection{Modules and images}\label{subsec:modules}

A \emph{left module} over an algebra $A$ in a monoidal category $\CC$ is a pair $(M,\triangleright)$, where $M \in \CC$ is an object and $\triangleright: A \ot M \to M$ is a morphism in $\CC$ (\emph{left action}). In string diagram notation, this is drawn as
	\[
	\triangleright \; = \;
	\diag{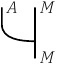} \;.
	\]

The left action is required to obey \emph{left associativity} and \emph{unitality}, expressed by the identities
	\begin{equation}\label{eq:lm}
		\diag{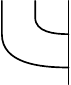}
		\; = \;
		\diag{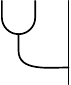}
		\qquad \text{and} \qquad
		\diag{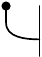}
		\; = \;
		\diag{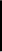}
		\;.
	\end{equation}

A \emph{morphism of left $A$-modules} $f: (M,\triangleright_M) \to (N,\triangleright_N)$ is a morphism $f: M \to N$ in $\CC$ such that $f$ commutes with the left actions:
	\[
	\diag{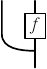}
	\qquad = \qquad
	\diag{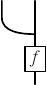} \; .
	\]

Given a left module $(M, \triangleright_M)$ over an algebra $A$ in~$\CC$, a \emph{left $A$-submodule} of $M$ is a left $A$-module $(N, \triangleright_N)$ together with a monomorphism $\iota : N \hookrightarrow M$ in~$\CC$ such that $\iota$ is also a morphism of left $A$-modules, i.e.,
\begin{equation}\label{eq:submodule}
\iota\circ\triangleright_N=\triangleright_M\circ(\id_A\ot\iota).
\end{equation}

If $H$ is a Hopf algebra in a braided monoidal category~$\CC$ and $(M,\triangleright)$ is a left $H$-module, then~\eqref{eq:lm} and~\eqref{eq:antipode} give
	\begin{equation}
		\triangleright\circ(\id_H\ot\triangleright)\circ(\id_H\ot S\ot\id_M)\circ(\Delta_H\ot\id_M)=\varepsilon_H\ot\id_M.
		\label{eq:lm_hopf}
	\end{equation}
Indeed, using string diagrams,
	\[
		\diag{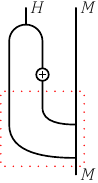}
		\;\overset{\eqref{eq:lm}}{=}\;
		\diag{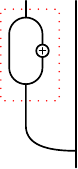}
		\;\overset{\eqref{eq:antipode}}{=}\;
		\diag{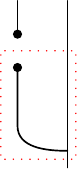}
		\;\overset{\eqref{eq:lm}}{=}\;
		\diag{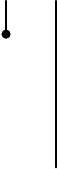}
		\;.
	\]
We record this identity because we will use it below.

The next statement is a direct consequence of standard results in category theory. Recall that in a category $\CC$, a morphism $a$ is said to factor through another morphism $b$ if there exists a morphism $c$ such that $a = b \circ c$. Recall also that a \emph{regular epimorphism} is a morphism that is the coequalizer of some pair of morphisms.

\begin{lemma}\label{lem:abelian}
Let $\CC$ be a category. Suppose $e\colon B\twoheadrightarrow A$ is a regular epimorphism, $m\colon N\hookrightarrow M$ is a monomorphism, and $f\colon A\to M$ is a morphism. If the composite $f\circ e$ factors through $m$, then $f$ itself factors through $m$.
	\end{lemma}

\begin{proof}
Let $e$ be the coequalizer of $x,y\colon K\to B$, and assume $f\circ e=m\circ g$ for some morphism $g$. Then $m\circ g\circ x = f\circ e\circ x = f\circ e\circ y = m\circ g\circ y$, so $g\circ x = g\circ y$, since $m$ is a monomorphism, and $g$ factors as $g = g'\circ e$ for a unique morphism $g'$. Then $f\circ e = m\circ g = m\circ g'\circ e$, and since $e$ is epi we conclude $f = m\circ g'$.
	\end{proof}

	In particular, Lemma~\ref{lem:abelian} holds when $\CC$ is abelian and $e$ is any epimorphism, since $e$ is then the cokernel of its kernel, that is, the coequalizer of its kernel and the zero morphism.

\begin{remark}\label{rem:images}
If $\CC$ is abelian, we factor a morphism $f : X \to Y$ in~$\CC$ as $f = \iota^f \circ e^f$, where $e^f : X \longrightarrow \Img(f)$ is the canonical epimorphism and $\iota^f : \Img(f) \longrightarrow Y$ is the canonical monomorphism arising from the definition of the image of $f$. If $f$ is a monomorphism, in any~$\CC$, we take $\Img(f)=X$, $e^f = \id_X$ and $\iota^f = f$; in an abelian~$\CC$ this is, without loss of generality, the factorization above.
\end{remark}

	\begin{lemma}
		\label{lem:submod}
Let $\CC$ be a monoidal abelian category, let $H$ be an algebra in $\CC$ such that the endofunctor $H\ot-$ of~$\CC$ preserves epimorphisms (for example, when $\CC$ is left closed), let $(M,\triangleright)$ be a left $H$-module, and let $\theta:M'\to M$ be a morphism in $\CC$. Define
		\[
		\delta:=\triangleright\circ (\id_H\ot \theta):H\ot M'\longrightarrow M,
		\]
and set $N=\Img(\delta)$. Then there exists a morphism $\triangleright_N: H\ot N\to N$ such that $(N,\triangleright_N)$ becomes an $H$-submodule of $M$.
	\end{lemma}

	\begin{proof}
By Remark~\ref{rem:images}, $\delta=\iota^\delta\circ e^\delta$, where $e^\delta : H\ot M'\to N$ is the canonical epimorphism and $\iota^\delta : N\to M$ the canonical monomorphism. Since $\iota^\delta\circ e^\delta=\delta=\triangleright\circ(\id_H\ot\theta)$, we compute
		\begin{align*}
			\triangleright\circ(\id_H\ot \iota^\delta)\circ(\id_H\ot e^\delta)
			\;&=\; \diag{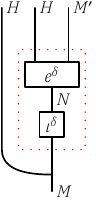}
			\;\overset{\text{def. }\delta}{=}\; \diag{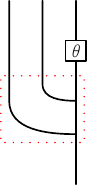}
			\;\overset{\eqref{eq:lm}}{=}\; \diag{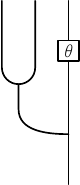}\displaybreak[0]\\[2ex]
			&=\; \diag{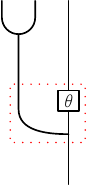}
			\;\overset{\text{def. }\delta}{=}\; \diag{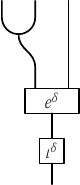}
			\;=\; \iota^\delta\circ e^\delta\circ(m_H\ot \id_{M'}).
		\end{align*}
Since $H\ot -$ preserves epimorphisms, $\id_H\ot e^\delta:H\ot H\ot M'\to H\ot N$ is an epimorphism. Consequently, $\triangleright\circ(\id_H\ot \iota^\delta)\circ(\id_H\ot e^\delta)$ factors through the monomorphism $\iota^\delta$. By Lemma~\ref{lem:abelian}, this implies that $\triangleright\circ(\id_H\ot \iota^\delta)$ itself factors through $\iota^\delta$. Hence there exists a unique morphism $\triangleright_N:H\ot N\to N$ such that
		\begin{equation}\label{eq:submod}
			\iota^\delta\circ \triangleright_N \;=\; \triangleright\circ(\id_H\ot \iota^\delta).
		\end{equation}
To verify that $(N,\triangleright_N)$ is a left $H$-module, we compose either side of each module axiom (associativity and unitality) with $\iota^\delta$; by~\eqref{eq:submod}, this reduces it to the corresponding axiom for $\triangleright$:
		\begin{align*}
			\iota^\delta \circ \triangleright_N \circ (\id_H \ot \triangleright_N)
			\;&=\; \diag{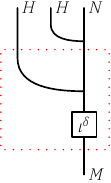}
			\;\overset{\eqref{eq:submod}}{=}\; \diag{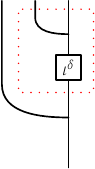}
			\;\overset{\eqref{eq:submod}}{=}\; \diag{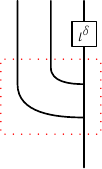}\displaybreak[0]\\[2ex]
			&\overset{\eqref{eq:lm}}{=}\; \diag{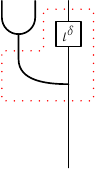}
			\;\overset{\eqref{eq:submod}}{=}\; \diag{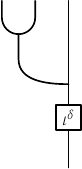}
			\;=\; \iota^\delta \circ \triangleright_N \circ (m_H \ot \id_N),
		\end{align*}
and
		\[
			\iota^\delta \circ \triangleright_N \circ (u_H \ot \id_N)
			\;=\; \diag{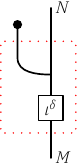}
			\;\overset{\eqref{eq:submod}}{=}\; \diag{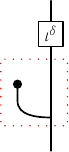}
			\;\overset{\eqref{eq:lm}}{=}\; \diag{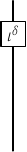}
			\;=\; \iota^\delta.
		\]
Since $\iota^\delta$ is a monomorphism, the axioms already hold on $N$. Thus $(N,\triangleright_N)$ is a left $H$-module, and \eqref{eq:submod} says precisely that $\iota^\delta$ is a morphism of $H$-modules, i.e.\ $(N,\triangleright_N)$ is an $H$-submodule of $M$.
	\end{proof}

	\section{Globalization of partial actions}\label{sec:glob_act}

In this section, we develop the theory of partial actions of bialgebras on algebras in a braided monoidal category. The main result of the section is the globalization of partial actions, which extends~\cite{AB10,DE05} to the braided categorical setting. Throughout this section, unless otherwise stated, $H$ is a bialgebra in a braided monoidal category~$\CC$, and further hypotheses are stated where they are needed.

	\subsection{Global actions}\label{subsec:global_act}

We first define global actions of a bialgebra on an algebra in a braided monoidal category, extending~\cite[\S3]{BD21}.

	\begin{definition}[Global module algebra]\label{def:global_act}
A \emph{non-unital global left $H$-module algebra} in~$\CC$ consists of a left $H$-module $(A, \triangleright)$ in~$\CC$ such that $A$ is a non-unital algebra in~$\CC$, and the left action $\triangleright : H \ot A \to A$ satisfies the following compatibility condition:
		\begin{equation}
			\triangleright \circ (\id_H \ot m_A)
			= m_A \circ (\triangleright \ot \triangleright) \circ c_{2} \circ (\Delta_H \ot \id_{A \ot A}). \tag{GA1} \label{eq:ga1}
		\end{equation}
A \emph{global left $H$-module algebra} in~$\CC$ is a non-unital global left $H$-module algebra $(A, \triangleright)$ in~$\CC$ such that $A$ is a unital algebra in~$\CC$ and
		\begin{equation}
			\triangleright \circ (\id_H \ot u_A)
			= u_A \circ \varepsilon_H. \tag{GA2} \label{eq:ga2}
		\end{equation}
In both cases, we also call $\triangleright$ a \emph{left global action} of $H$ on $A$.

A \emph{morphism of non-unital global $H$-module algebras} is a morphism in $\CC$ that is both a morphism of left $H$-modules and a morphism of non-unital algebras, and a \emph{morphism of global $H$-module algebras} is a morphism of non-unital global $H$-module algebras between global $H$-module algebras that also preserves the units.
	\end{definition}

Observe that for a global left $H$-module algebra $A$, with the diagonal action $(\triangleright\ot\triangleright)\circ c_2\circ(\Delta_H\ot\id_{A\ot A})$ on~$A\ot A$ and the action of~$H$ on~$\unit$ through~$\varepsilon_H$, conditions~\eqref{eq:ga1}--\eqref{eq:ga2} precisely state that both the multiplication and the unit of $A$ are morphisms of left $H$-modules. These identities can be represented diagrammatically as
	\[
	\diag{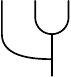}
	\; = \;
	\diag{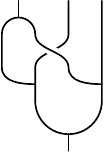}
	\qquad \text{and} \qquad
	\diag{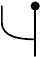}
	\; = \;
	\diag{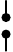}
	\quad.
	\]

We now give a standard example of a global action on internal Hom objects. For the string-diagram calculations, we will draw an action on an internal Hom as a junction, where the acting string enters the shaded region of the internal Hom and joins its solid string; compare this with a braiding, where the string passes over the whole shaded region:
		\[
		\begin{array}{c@{\qquad\qquad}c}
		\diag{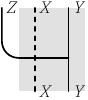} & \diag{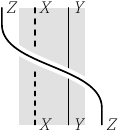}\\[3ex]
		\text{a junction} & \text{the braiding } c_{Z,[X,Y]}
		\end{array}
		\]

	\begin{proposition}\label{prop:conv_act}
Suppose that $\CC$ is left closed, and let $A$ be an algebra in $\CC$. Define $\triangleright : H \ot [H,A] \to [H,A]$ to be the transpose of the composite
		\begin{equation}\label{eq:conv_act1}
			\eval_{H,A} \circ (m_H \ot \id_{[H,A]} ) .
		\end{equation}
Then $[H,A]$ is a global left $H$-module algebra via $\triangleright$.
	\end{proposition}

	\begin{proof}
Since $\triangleright$ is obtained by currying the composition \eqref{eq:conv_act1}, equation \eqref{eq:curry} implies that
		\begin{equation}\label{eq:conv_act2}
			\eval_{H,A} \circ (\id_H \ot \triangleright)
			= \eval_{H,A} \circ (m_H \ot \id_{[H,A]}).
		\end{equation}
In terms of string diagrams, this identity is represented as
		\[
		\diag[scale=0.85]{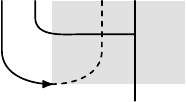}
		\; = \;
		\diag[scale=0.85]{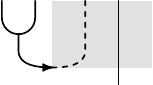} \; .
		\]

We begin by checking that $\triangleright$ equips $[H,A]$ with the structure of a left $H$-module. Consider the following computation:
		\begin{align*}
			&\eval_{H,A} \circ (\id_H \ot \triangleright) \circ (\id_H^{\ot 2} \ot \triangleright)
			\quad \; = \; \diag[scale=0.85]{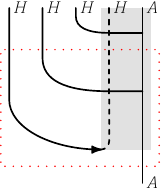}  \; \overset{\eqref{eq:conv_act2}}{=} \; \diag[scale=0.85]{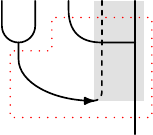}\displaybreak[0]\\
			&\overset{\eqref{eq:conv_act2}}{=} \; \diag[scale=0.85]{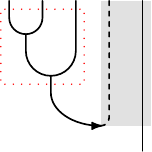} \; \overset{\eqref{eq:alg}}{=} \;\diag[scale=0.85]{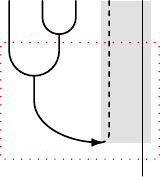} \; \overset{\eqref{eq:conv_act2}}{=} \; \diag[scale=0.85]{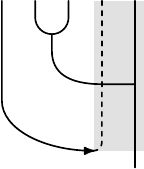} \\
			&\quad \;= \;\eval_{H,A} \circ (\id_H \ot \triangleright) \circ (\id_H \ot m_H \ot \id_{[H,A]})
		\end{align*}
By the uniqueness property of the currying correspondence, this implies that
		\[
		\triangleright \circ (\id_H \ot \triangleright) = \triangleright \circ (m_H \ot \id_{[H,A]}),
		\]
which proves associativity of the action.

An analogous computation shows unitality. It suffices to check:
		\begin{align*}
			&\eval_{H,A} \circ (\id_H \ot \triangleright) \circ (\id_H \ot u_H \ot \id_{[H,A]})
			= \diag{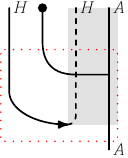} \overset{\eqref{eq:conv_act2}}{=} \diag{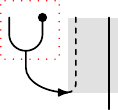} \overset{\eqref{eq:alg}}{=} \eval_{H,A}.
		\end{align*}
Consequently, $[H,A]$ is a left $H$-module via $\triangleright$.

We now check that $[H,A]$ satisfies condition~\eqref{eq:ga1}. As before, by the uniqueness of the currying isomorphism, it is enough to verify the following sequence of equalities:
		\begingroup\predisplaypenalty=0
		\begin{align*}
			&\eval_{H,A} \circ (\id_H \ot \triangleright) \circ (\id_H^{\ot 2} \ot m_{[H,A]}) = \diag[scale=0.85]{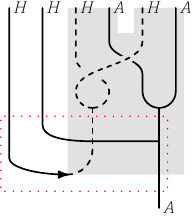}
			\overset{\eqref{eq:conv_act2}}{=} \diag[scale=0.85]{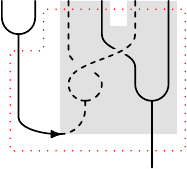}\displaybreak[0]\\
			&\overset{\eqref{eq:conv3}}{=} \diag[scale=0.85]{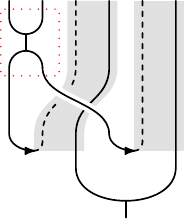}
			\overset{\eqref{eq:bi1}}{=} \diag[scale=0.85]{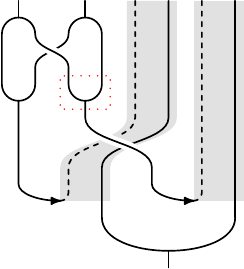}
			\overset{\substack{\eqref{eq:nat_braid}\\\eqref{eq:braid2}}}{=} \diag[scale=0.85]{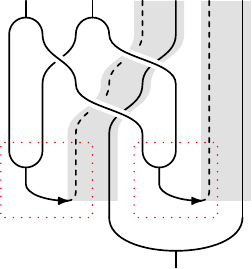}\displaybreak[0]\\
			&\overset{\eqref{eq:conv_act2}}{=} \diag[scale=0.85]{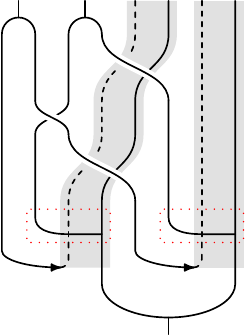} \overset{\substack{\eqref{eq:nat_braid}\\\eqref{eq:braid1}}}{=} \diag[scale=0.85]{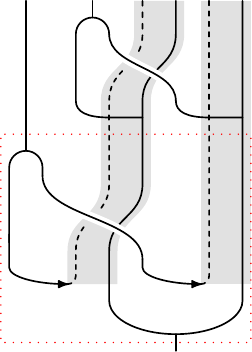} \overset{\eqref{eq:conv3}}{=}\diag[scale=0.85]{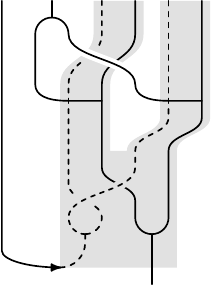}\\*
			&= \eval_{H,A} \circ (\id_H \ot m_{[H,A]}) \circ (\id_H \ot \triangleright \ot \triangleright) \circ c_{3} \circ (\id_H \ot \Delta_H \ot \id_{[H,A]}^{\ot 2})
		\end{align*}\endgroup

Next, we check condition~\eqref{eq:ga2}. Again, by currying it is enough to prove:
		\begin{align*}
			&\eval_{H,A} \circ  (\id_H \ot \triangleright) \circ (\id_H^{\ot 2} \ot u_{[H,A]}) = \diag{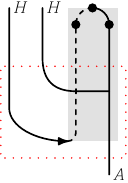}
			\overset{\eqref{eq:conv_act2}}{=} \diag{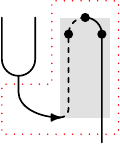}\displaybreak[0]\\
			& \overset{\eqref{eq:conv4}}{=} \diag{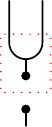}
			\overset{\eqref{eq:bi2}}{=} \diag{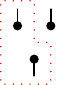}
			\overset{\eqref{eq:conv4}}{=} \diag{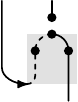}=\eval_{H,A} \circ (\id_H \ot u_{[H,A]}) \circ (\id_H \ot \varepsilon_H).
		\end{align*}
Therefore, $[H,A]$ is indeed a global $H$-module algebra.
	\end{proof}

The computations of the associativity and the unitality in this proof use only~\eqref{eq:conv_act2}, the associativity and the right unit law of~$m_H$, and the uniqueness of currying. Hence, for an algebra $H$ in a left closed monoidal category~$\CC$ and any object $A$ of~$\CC$, the transpose $\triangleright$ of~\eqref{eq:conv_act1} satisfies~\eqref{eq:conv_act2} and makes $[H,A]$ a left $H$-module.

The following result gives an identity that holds in any non-unital global module algebra over a Hopf algebra, in particular in any global one. It will be used below.

	\begin{lemma}\label{lem:Hopf1}
Let $H$ be a Hopf algebra in $\CC$, and let $A$ be a non-unital global left $H$-module algebra in $\CC$ with action $\triangleright: H\ot A\to A$. Then
		\begin{align}
			m_A\circ (\triangleright\ot \triangleright) &= \triangleright \circ (\id_H\ot m_A) \circ (\id_{H\ot A} \ot (\triangleright \circ (m_H\ot \id_A) \circ (S\ot \id_{H\ot A}))) \label{eq:mult2}\\
			&\quad \circ c_{2} \circ (\Delta_H\ot \id_{A\ot H\ot A}).\notag
		\end{align}
	\end{lemma}

	\begin{proof}
We first show the identity
\begin{equation}\label{eq:mult1}
m_A\circ (\triangleright\ot \id_A) = \triangleright \circ (\id_H\ot m_A) \circ (\id_{H\ot A} \ot \triangleright) \circ c_{2}\circ (((\id_H\ot S)\circ\Delta_H)\ot \id_{A\ot A}).
\end{equation}
We have:
		\begin{align*}
			& \triangleright \circ (\id_H\ot m_A) \circ (\id_{H\ot A} \ot \triangleright) \circ c_{2}\circ (((\id_H\ot S)\circ\Delta_H)\ot \id_{A\ot A}) = \diag[scale=0.85]{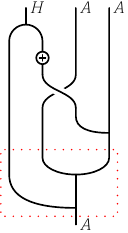}\displaybreak[0]\\
			& \overset{\eqref{eq:ga1}}{=} \diag[scale=0.85]{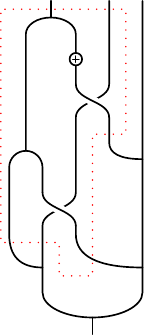}
			\overset{\substack{\eqref{eq:coalg}\\\eqref{eq:nat_braid}\\\eqref{eq:braid2}}}{=} \diag[scale=0.85]{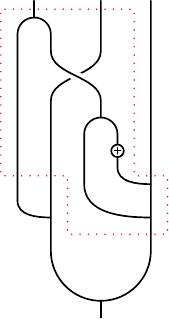}
			\overset{\substack{\eqref{eq:lm_hopf}\\\eqref{eq:nat_braid}\\\eqref{eq:coalg}}}{=}
			\diag{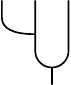} = m_A \circ (\triangleright \ot \id_A).
		\end{align*}
Now we check \eqref{eq:mult2}:
		\begin{align*}
			&m_A\circ (\triangleright\ot \triangleright)
			= \diag{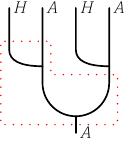}
			\overset{\eqref{eq:mult1}}{=} \diag[scale=0.85]{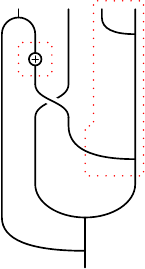} \overset{\substack{\eqref{eq:lm}\\\eqref{eq:nat_braid}}}{=} \diag[scale=0.85]{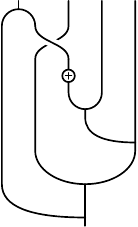}\\
			&=\triangleright \circ (\id_H\ot m_A) \circ (\id_{H\ot A} \ot (\triangleright \circ (m_H\ot \id_A) \circ (S\ot \id_{H\ot A}))) \circ c_{2} \circ (\Delta_H\ot \id_{A\ot H\ot A})
		\end{align*}
	\end{proof}

	\subsection{Partial actions}\label{subsec:partial_act}

To define partial actions, one suitably weakens the axioms of global actions. When $\CC = \Vec$, this recovers the classical notion of a partial action of a $\kk$-bialgebra on a $\kk$-algebra, as introduced in~\cite{AB09, CJ08}.

	\begin{definition}[Partial module algebra]\label{def:partial_act}
A \emph{partial (left) $H$-module algebra} in~$\CC$ is a pair $(A, \gamma)$, where $A$ is an algebra in~$\CC$ and $\gamma : H \ot A \to A$ is a morphism in~$\CC$ satisfying:
		\begin{gather}
			\gamma \circ (u_H \ot \id_A) = \id_A, \tag{PA1} \label{eq:pa1} \\
			\gamma \circ (\id_H \ot m_A) = m_A \circ (\gamma \ot \gamma) \circ (\id_H \ot c_{H,A} \ot \id_A) \circ (\Delta_H \ot \id_{A \ot A}), \tag{PA2} \label{eq:pa2} \\
			\gamma \circ (\id_H \ot \gamma) = m_A \circ (\gamma \ot \gamma) \circ (\id_H \ot u_A \ot m_H \ot \id_A) \circ (\Delta_H \ot \id_{H \ot A}). \tag{PA3} \label{eq:pa3}
		\end{gather}
In this context, we also refer to $\gamma$ as a \emph{(left) partial action} of $H$ on $A$.

If $(A, \gamma)$ and $(A', \gamma')$ are partial $H$-module algebras in~$\CC$, a \emph{morphism of partial $H$-module algebras} is a morphism of algebras $f : A \to A'$ in~$\CC$ such that
		\begin{equation}\label{eq:pa_mor}
			f \circ \gamma = \gamma' \circ (\id_H \ot f).
		\end{equation}
	\end{definition}

Conditions~\eqref{eq:pa1} and~\eqref{eq:pa2} state that the partial action is unital and compatible with the multiplication on $A$, respectively, analogous to the requirements in the global setting. However, instead of full associativity, the partial action is required to satisfy~\eqref{eq:pa3}, which is commonly referred to as \emph{left partial associativity}. We also emphasize that, in contrast to the global case, the unit $u_A$ is not required to be $H$-linear under a partial action. When $H$ is a Hopf algebra, \eqref{eq:pa1} and~\eqref{eq:pa2} are conditions~(i) and~(ii) of~\cite[Def.~2.1]{FGR13}, which defines twisted partial actions of a Hopf algebra in a braided monoidal category; the other two conditions there involve a second morphism $H\ot H\to A$.

The left partial action $\gamma$ is represented graphically as:
	\[
	\gamma \; = \;
	\diag{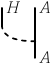}\;.
	\]

Here the string of~$H$ is dashed where it bends into the string of~$A$. The dashed string marks the action as partial; a global action is drawn in the same way, but with a solid string. The dashed string is read from top to bottom like any other string. It is not the argument of an internal Hom, the other use of dashed strings, since such an argument always runs inside the shaded region of its internal Hom; thus the two notations do not clash.

Accordingly, the axioms~\eqref{eq:pa1}--\eqref{eq:pa3} admit the following string diagrammatic interpretations:
	\begin{gather*}
		\diag{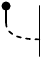}
		\; = \;
		\diag{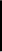}
		\qquad , \qquad
		\diag{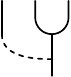}
		\; = \;
		\diag{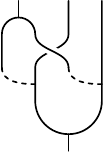}
		\qquad , \qquad
		\diag{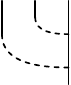}
		\; = \;
		\diag[scale=0.85]{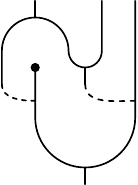}
		\quad.
	\end{gather*}

Moreover, the condition~\eqref{eq:pa_mor} for morphisms of partial actions admits the following string diagrammatic representation:
	\[
    \diag{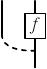}
	\qquad = \qquad
	\diag{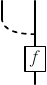}
	\quad .
	\]

In~\cite[Def.~3]{AB09} and~\cite[Def.~1]{AB10}, isomorphisms of partial $H$-module algebras are called \emph{equivalences}; we use the former term.

The following result shows that global actions induce partial actions, by restriction to unital right ideals, thereby generalizing \cite[Prop.~1]{AB10} to the setting of braided monoidal categories. In particular, if $I$ contains the unit of $A$, this implies that every global $H$-module algebra is also a partial one.

\begin{proposition}\label{prop:partialization} Let $(A,\triangleright)$ be a non-unital global $H$-module algebra in~$\CC$ and $(I, \iota, \rho)$ a unital right ideal of~$A$. Then the morphism
\begin{equation}\label{eq:ind}
	\gamma := \rho \circ (\id_I \ot \triangleright) \circ (u_I \ot \id_H \ot \iota) : H \ot I \longrightarrow I
		\end{equation}
defines a left partial action of $H$ on $I$.\end{proposition}
\begin{proof} We begin by observing that the composite defining $\gamma$ is given graphically as:
		\[
		\gamma \; = \; \diag{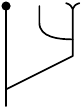}
		\]

To verify \eqref{eq:pa1}, we compute:
		\[
		\gamma \circ (u_H \ot \id_I) \; = \;
		\diag{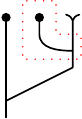}
		\; \overset{\eqref{eq:lm}}{=} \;
		\diag{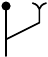}
		\; \overset{\eqref{eq:ri6}}{=} \;
		\id_I.
		\]

For \eqref{eq:pa2}, we have:
		\begin{align*}
			\gamma \circ (\id_H \ot m_I) &\; = \;
			\diag[scale=0.85]{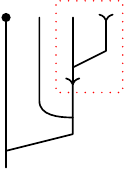}
			\; \overset{\eqref{eq:ri5}}{=} \;
			\diag[scale=0.85]{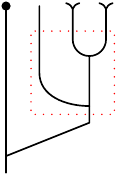}
			\; \overset{\eqref{eq:ga1}}{=} \;
			\diag[scale=0.85]{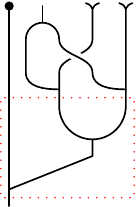}\displaybreak[0]\\
			&\; \overset{\substack{\eqref{eq:ri2}\\\eqref{eq:ri7}}}{=} \;
			\diag[scale=0.85]{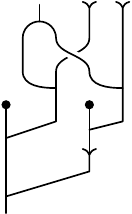}
			\; = \; m_I \circ (\gamma \ot \gamma) \circ (\id_H \ot c_{H,I} \ot \id_I) \circ (\Delta_H \ot \id_{I\ot I}).
		\end{align*}

Finally, for \eqref{eq:pa3}, we compute:
		\begin{align*}
			&\gamma \circ (\id_H \ot \gamma)
			\; = \;
			\diag[scale=0.85]{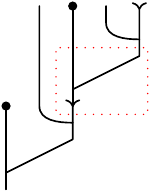}
			\; \overset{\eqref{eq:ri1}}{=} \;
			\diag[scale=0.85]{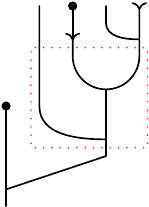}
			\; \overset{\eqref{eq:ga1}}{=} \;
			\diag[scale=0.85]{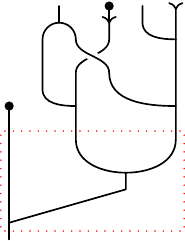}\displaybreak[0]\\
			& \quad \overset{\substack{\eqref{eq:ri2}\\\eqref{eq:ri7}}}{=} \;
			\diag[scale=0.85]{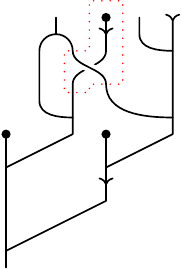}
			\; \overset{\eqref{eq:nat_braid}}{=} \;
			\diag[scale=0.85]{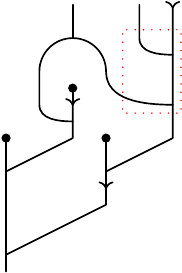}
			\; \overset{\eqref{eq:lm}}{=} \;
			\diag[scale=0.85]{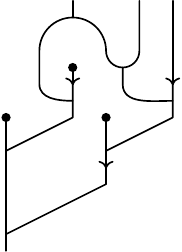}\\
			& \quad = \;
			m_I \circ (\gamma \ot \gamma) \circ (\id_H \ot u_I \ot m_H \ot \id_I) \circ (\Delta_H \ot \id_{H \ot I}).
		\end{align*}
This verifies all axioms of a partial action, so $I$ is a partial $H$-module algebra via $\gamma$.
	\end{proof}

The partial action defined in~\eqref{eq:ind} is called the \emph{induced partial action} on $I$.

\begin{example}\label{ex:induced}
An induced partial action need not be global. Let $\CC=\Vec$, let $H=\kk[\Z/3\Z]$, and let the generator~$r$ of $\Z/3\Z$ act on $B'=T_2(\kk)^3$, where $T_2(\kk)$ is the algebra of upper triangular $2\times2$ matrices over~$\kk$, by the algebra automorphism $r\triangleright'(x_0,x_1,x_2)=(x_2,x_0,x_1)$, so that $(B',\triangleright')$ is a global $H$-module algebra. The idempotent $f=(1,f_1,f_2)$, with $f_\mu=\mu E_{12}+E_{22}$ in terms of the matrix units, satisfies $fB'(1-f)=0$, so $A=fB'=T_2(\kk)\times\kk f_1\times\kk f_2$ is a unital right ideal of~$B'$, with unit~$f$, and Proposition~\ref{prop:partialization} gives the induced partial action $h\cdot a=f(h\triangleright'a)$ of~$H$ on~$A$. It is not a global action, since $r\cdot1_A=(f_2,f_1,f_2)\neq f$, contrary to~\eqref{eq:ga2}.
\end{example}

\subsection{Construction of enveloping actions}\label{subsec:glob_act}

We now construct enveloping actions for partial actions on algebras, extending the results of~\cite{AB10}.

\begin{definition}[Dilation]\label{def:alg_dilation}
Let $A$ be an algebra in~$\CC$, let $(B',\triangleright')$ be a non-unital global left $H$-module algebra in~$\CC$, and let $\theta'\colon A\to B'$ be a morphism in~$\CC$. We say that the triple $(B',\triangleright',\theta')$ \emph{induces a partial action} on~$A$ if:
		\begin{enumerate}[label=\normalfont(EA\arabic*), ref=EA\arabic*, series=ea]
\item\label{cond:ea1} $\theta'$ is multiplicative and is a monomorphism in~$\CC$.
\item\label{cond:ea2} $\Img(\theta')$ is a unital right ideal of $B'$.
		\end{enumerate}
		If, moreover, $\gamma$ is a partial action of~$H$ on~$A$, we say that $(B',\triangleright',\theta')$ is a \emph{dilation} of $(A,\gamma)$ if it induces a partial action on~$A$ and:
		\begin{enumerate}[resume*=ea]
\item\label{cond:ea3} $\theta'$, corestricted to $\Img(\theta')$, is an isomorphism from $(A,\gamma)$ to the partial $H$-action induced on $\Img(\theta')$.
		\end{enumerate}
	\end{definition}

In this definition, $\Img(\theta')$ and $\theta'=\iota^{\theta'}\circ e^{\theta'}$ are as in Remark~\ref{rem:images}, since $\theta'$ is a monomorphism by~\eqref{cond:ea1}, and the corestriction of $\theta'$ to $\Img(\theta')$ is the isomorphism~$e^{\theta'}$. By~\eqref{cond:ea2} and Proposition~\ref{prop:partialization}, the global action~$\triangleright'$ gives the induced partial action on~$\Img(\theta')$, and $e^{\theta'}$ transports it to~$A$, since $e^{\theta'}$ is multiplicative by~\eqref{eq:ri1} and~\eqref{cond:ea1}, hence an isomorphism of algebras, because units are unique. This is the partial action that the triple induces on~$A$, and~\eqref{cond:ea3} says that it is~$\gamma$.

We single out the dilations whose image generates the global module algebra as an $H$-module. Following~\cite{AB10}, if $(B',\triangleright')$ is a non-unital global left $H$-module algebra in~$\CC$ and $(I,\iota,\rho)$ is a unital right ideal of~$B'$, we say that the induced partial action on~$I$ is \emph{admissible} if the composition $\triangleright'\circ(\id_H\ot\iota)\colon H\ot I\to B'$ is an epimorphism in~$\CC$. When $\CC=\Vec$, this says that every element of~$B'$ is a sum of elements $h\triangleright'\iota(x)$ with $h\in H$ and $x\in I$.

\begin{definition}[Enveloping action]\label{def:env_action}
Let $(A, \gamma)$ be a partial left $H$-module algebra in $\CC$. An \emph{enveloping action} for $(A,\gamma)$ is a dilation $(B',\triangleright',\theta')$ of $(A,\gamma)$ such that:
		\begin{enumerate}[resume*=ea]
\item\label{cond:ea4} The partial $H$-action induced on $\Img(\theta')$ is admissible.
		\end{enumerate}
	\end{definition}

Thus, an enveloping action for $(A,\gamma)$ is a triple that satisfies \eqref{cond:ea1} to~\eqref{cond:ea4}. The names of these notions vary in the literature. The term dilation comes from the analogous notion for partial modules in~\cite{ABV19}, where a dilation that the image generates is called \emph{proper}, so an enveloping action corresponds to a proper dilation in that language; \cite{BHV27} uses the terms globalization and enveloping action interchangeably, and calls the generated globalizations proper. For each notion, we keep the name introduced in the definitions above, and we use the word \emph{globalization} only for the process of constructing these actions.

In~\cite[Def.~3]{AB10}, the partial action induced on $\Img(\theta')$ is only required to be isomorphic to $(A,\gamma)$. If $\varphi\colon A\to\Img(\theta')$ is such an isomorphism, then $(B',\triangleright',\iota^{\theta'}\circ\varphi)$ satisfies \eqref{cond:ea1} to~\eqref{cond:ea4}: the morphism $\iota^{\theta'}\circ\varphi=\theta'\circ(e^{\theta'})^{-1}\circ\varphi$ has the same image as~$\theta'$, and its corestriction to $\Img(\theta')$ is~$\varphi$. So an enveloping action in the sense of~\cite{AB10} becomes one in the sense of Definition~\ref{def:env_action} after $\theta'$ is composed with the isomorphism $(e^{\theta'})^{-1}\circ\varphi$ of~$A$.

We now show that every partial left $H$-module algebra admits an enveloping action when $H$ is a Hopf algebra and $\CC$ is abelian and left closed. This extends the classical globalization theorems for partial group actions~\cite[Thm.~4.5]{DE05} and for partial Hopf algebra actions~\cite[Thm.~1]{AB10} to the present categorical setting.

In the rest of this subsection, let $\CC$ be left closed, and let $(A,\gamma)$ be a partial left $H$-module algebra in~$\CC$. Define the morphism $\theta : A \longrightarrow [H,A]$ as the transpose of $\gamma$ and let
\begin{equation}\label{eq:gl}\tag{GL}
\delta := \triangleright \circ (\id_H \otimes \theta) : H \otimes A \longrightarrow [H,A],
\end{equation}
where $\triangleright$ denotes the canonical global $H$-action on $[H,A]$ described in Proposition~\ref{prop:conv_act}.

The next result collects the identities of~$\theta$ and~$\delta$ that the construction uses.

\begin{lemma}\label{lem:theta_delta}
The morphisms $\theta$ and $\delta$ satisfy the identities
\begin{gather}
\eval_{H,A}\circ(u_H\ot\id_{[H,A]})\circ\theta=\id_A, \tag{GL1}\label{eq:gl1}\\
\delta\circ (u_H\ot \id_A)=\theta, \tag{GL2}\label{eq:gl2}\\
\eval_{H,A}\circ(\id_H\ot\delta)=\gamma\circ(m_H\otimes\id_A), \tag{GL3}\label{eq:gl3}\\
m_{[H,A]} \circ (\theta \otimes \delta)=\theta \circ m_A \circ (\id_A \otimes \gamma), \tag{GL4}\label{eq:gl4}\\
m_{[H,A]}\circ(\theta\otimes\theta)=\theta\circ m_A, \tag{GL5}\label{eq:gl5}
\end{gather}
and, if $H$ is a Hopf algebra with antipode~$S$,
\begin{equation}\tag{GL6}\label{eq:gl6}
\begin{aligned}
m_{[H,A]}\circ(\delta\ot\delta)&=\delta\circ(\id_H\ot m_A)\circ(\id_{H\ot A}\ot\gamma)\circ(\id_{H\ot A}\ot m_H\ot\id_A)\\
&\quad\circ(\id_{H\ot A}\ot S\ot\id_{H\ot A})\circ c_{2}\circ(\Delta_H\ot\id_{A\ot H\ot A}).
\end{aligned}
\end{equation}
In particular, $\theta$ is a split monomorphism and is multiplicative, and $\delta$ is the transpose of $\gamma\circ(m_H\otimes\id_A)$.
\end{lemma}
\begin{proof}
For~\eqref{eq:gl1}, we have
\[
\eval_{H,A}\circ(u_H\ot\id_{[H,A]})\circ\theta
\;=\; \diag[scale=0.85]{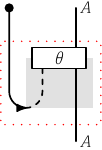}
\;\overset{\eqref{eq:curry}}{=}\; \diag[scale=0.85]{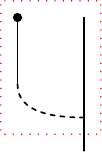}
\;\overset{\eqref{eq:pa1}}{=}\; \id_A,
\]
so $\theta$ is a split monomorphism, and in particular a monomorphism.

For~\eqref{eq:gl2}, we compute
\[
\delta\circ (u_H\ot \id_A)
\;=\; \diag[scale=0.85]{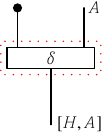}
\;\overset{\text{def. }\delta}{=}\; \diag[scale=0.85]{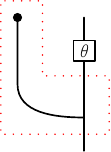}
\;\overset{\eqref{eq:lm}}{=}\; \theta.
\]

For~\eqref{eq:gl3}, we have
\begin{align*}
\eval_{H,A}\circ(\id_H\ot\delta)
\;&=\; \diag[scale=0.85]{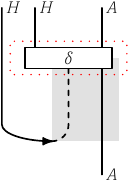}
\;\overset{\text{def. }\delta}{=}\; \diag[scale=0.85]{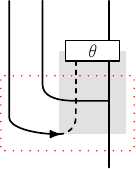}
\;\overset{\eqref{eq:conv_act2}}{=}\; \diag[scale=0.85]{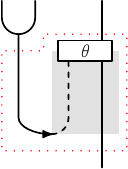}\displaybreak[0]\\[2ex]
&\overset{\eqref{eq:curry}}{=}\; \diag[scale=0.85]{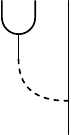}
\;=\; \gamma\circ(m_H\ot\id_A),
\end{align*}
so, by~\eqref{eq:curry} with $X=H$ and $Z=H\ot A$, $\delta$ is the transpose of $\gamma\circ(m_H\otimes\id_A)$.

For~\eqref{eq:gl4}, the uncurried form of the left side can be rewritten as
\begin{align*}
&\eval_{H,A}\circ\bigl(\id_H\ot(m_{[H,A]}\circ(\theta\ot\delta))\bigr)\\*
&\quad=\; \diag[scale=0.85]{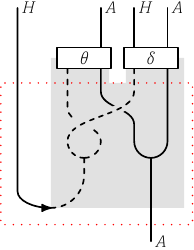}
\;\overset{\eqref{eq:conv3}}{=}\; \diag[scale=0.85]{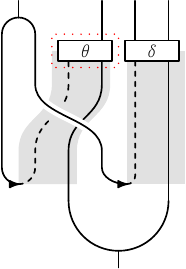}
\;\overset{\eqref{eq:nat_braid}}{=}\; \diag[scale=0.85]{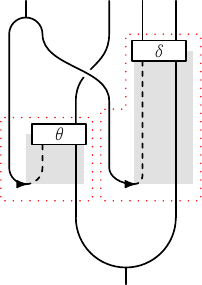}\displaybreak[0]\\[2ex]
&\quad\overset{\substack{\eqref{eq:curry}\\\eqref{eq:gl3}}}{=}\; \diag[scale=0.85]{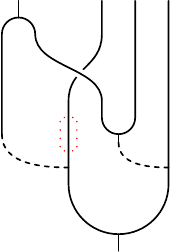}
\;\overset{\eqref{eq:alg}}{=}\; \diag[scale=0.75]{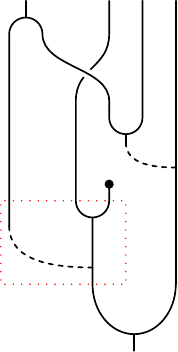}
\;\overset{\eqref{eq:pa2}}{=}\; \diag[scale=0.75]{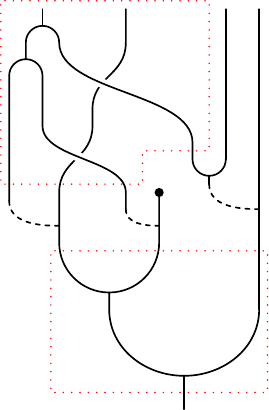}\displaybreak[0]\\[2ex]
&\quad\overset{\substack{\eqref{eq:nat_braid},\,\eqref{eq:braid2}\\\eqref{eq:coalg},\,\eqref{eq:alg}}}{=}\; \diag[scale=0.75]{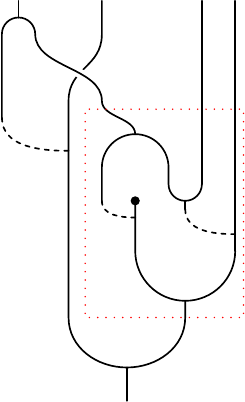}
\;\overset{\eqref{eq:pa3}}{=}\; \diag[scale=0.85]{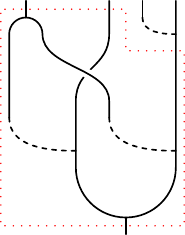}
\;\overset{\eqref{eq:pa2}}{=}\; \diag[scale=0.85]{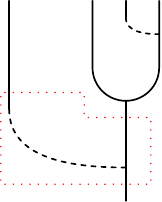}\displaybreak[0]\\[2ex]
&\quad\overset{\eqref{eq:curry}}{=}\; \diag[scale=0.85]{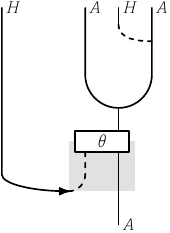}
\;=\; \eval_{H,A}\circ\bigl(\id_H\ot(\theta\circ m_A\circ(\id_A\ot\gamma))\bigr),
\end{align*}
which is the uncurried form of the right side, so the uniqueness of currying gives~\eqref{eq:gl4}.

For~\eqref{eq:gl5}, we have
\begin{align*}
m_{[H,A]}\circ(\theta\ot\theta)
\;&=\; \diag[scale=0.85]{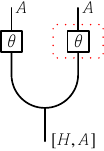}
\;\overset{\eqref{eq:gl2}}{=}\; \diag[scale=0.85]{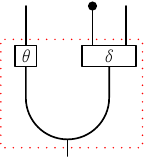}\displaybreak[0]\\[2ex]
&\overset{\eqref{eq:gl4}}{=}\; \diag[scale=0.85]{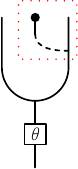}
\;\overset{\eqref{eq:pa1}}{=}\; \diag[scale=0.85]{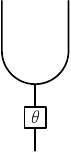}
\;=\; \theta\circ m_A.
\end{align*}

For~\eqref{eq:gl6}, we compute
\begin{align*}
&m_{[H,A]}\circ(\delta\ot\delta)
\;=\; \diag[scale=0.85]{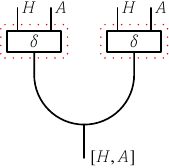}
\;\overset{\text{def. }\delta}{=}\; \diag[scale=0.85]{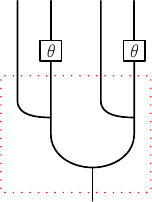}\displaybreak[0]\\[2ex]
&\quad\overset{\eqref{eq:mult2}}{=}\; \diag[scale=0.85]{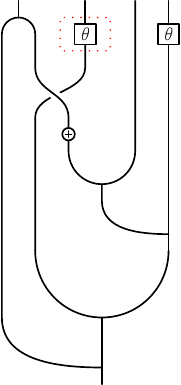}
\;\overset{\eqref{eq:nat_braid}}{=}\; \diag[scale=0.85]{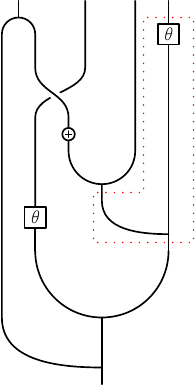}
\;\overset{\text{def. }\delta}{=}\; \diag[scale=0.85]{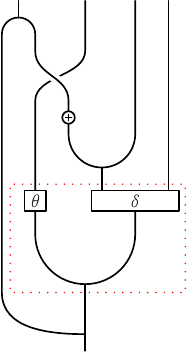}\displaybreak[0]\\[2ex]
&\quad\overset{\eqref{eq:gl4}}{=}\; \diag[scale=0.85]{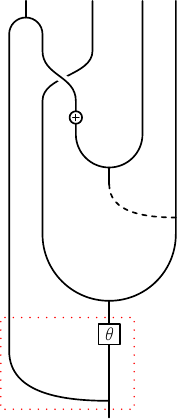}
\;\overset{\text{def. }\delta}{=}\; \diag[scale=0.85]{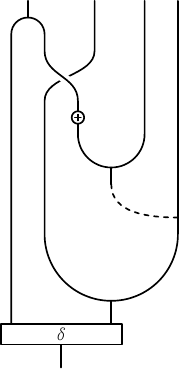}\;,
\end{align*}
and the last diagram draws the right side of the identity.
\end{proof}

In the subsequent results, we build an enveloping action for~$(A,\gamma)$ on the image of~$\delta$. In addition to the standing hypotheses on~$\CC$ (that is, it is braided monoidal and left closed), from here to the end of this subsection we assume that $\CC$ is abelian and that $H$ is a Hopf algebra. We use the notation of Remark~\ref{rem:images} for the factorizations through the image, $\delta=\iota^\delta\circ e^\delta$ and $\theta=\iota^\theta\circ e^\theta$. The first step is that the image of~$\delta$ is a non-unital global $H$-module algebra. The action $\triangleright_B$ on the image $B$ of~$\delta$ is the one induced by~$\triangleright$: by Lemma~\ref{lem:submod}, applied to the $H$-module $([H,A],\triangleright)$ and to~$\theta$, it is the morphism $\triangleright_B\colon H\ot B\to B$, unique because $\iota^\delta$ is a monomorphism, such that $\iota^\delta\circ\triangleright_B=\triangleright\circ(\id_H\ot\iota^\delta)$, which is~\eqref{eq:submod}.

\begin{lemma}\label{lem:B_module_alg}
The object $B=\Img(\delta)$ is a non-unital subalgebra and an $H$-submodule of $[H,A]$, with the induced action $\triangleright_B$. In particular, $(B,\triangleright_B)$ is a non-unital global $H$-module algebra, whose multiplication $m_B$ is the unique morphism such that
\begin{equation}\label{eq:mB}
\iota^\delta\circ m_B=m_{[H,A]}\circ(\iota^\delta\ot\iota^\delta).
\end{equation}
\end{lemma}
\begin{proof}
The $H$-submodule property follows from Lemma~\ref{lem:submod}. By~\eqref{eq:gl6}, $m_{[H,A]}\circ(\delta\ot\delta)$ factors through~$\delta$, so $B$ is closed under the multiplication of $[H,A]$, and we conclude that it is a non-unital subalgebra and an $H$-submodule of $[H,A]$. Its multiplication $m_B$ is obtained as follows: since $\CC$ is left closed, $X\ot-$ preserves epimorphisms for every object~$X$, and so does $-\ot X$, which the braiding makes isomorphic to $X\ot-$. Hence $e^\delta\ot e^\delta=(e^\delta\ot\id_B)\circ(\id_{H\ot A}\ot e^\delta)$ is an epimorphism, and
\[m_{[H,A]}\circ(\iota^\delta\ot\iota^\delta)\circ(e^\delta\ot e^\delta)=m_{[H,A]}\circ(\delta\ot\delta) \]
factors through the monomorphism~$\iota^\delta$, so Lemma~\ref{lem:abelian} gives a morphism $m_B\colon B\ot B\to B$, unique because $\iota^\delta$ is a monomorphism, that satisfies~\eqref{eq:mB}. Since $\iota^\delta$ is a monomorphism, the associativity of $m_{[H,A]}$ gives that of $m_B$, and \eqref{eq:ga1} for $[H,A]$ gives \eqref{eq:ga1} for $B$, so $(B,\triangleright_B)$ is a non-unital global $H$-module algebra.
\end{proof}

Notice that, by~\eqref{eq:gl2}, $\theta=\delta\circ(u_H\ot\id_A)$ factors through the monomorphism~$\iota^\delta$. Thus, the corestriction of~$\theta$ to~$B$ is the unique morphism $\theta_0\colon A\to B$ such that $\iota^\delta\circ\theta_0=\theta$.

The next theorem, our main result, says that $\theta_0$ embeds $(A,\gamma)$ in $(B,\triangleright_B)$ as an enveloping action.

\begin{theorem}\label{thm:globalization}
Let $H$ be a Hopf algebra in a braided monoidal category~$\CC$ that is abelian and left closed. Let $(A,\gamma)$ be a partial left $H$-module algebra in~$\CC$, let $\theta\colon A\to[H,A]$ be the transpose of~$\gamma$, let $\delta:=\triangleright\circ(\id_H\ot\theta)$, with $\triangleright$ the canonical global $H$-action on~$[H,A]$, let $B=\Img(\delta)$, with the action~$\triangleright_B$ and the multiplication induced by those of~$[H,A]$, and let $\theta_0\colon A\to B$ be the corestriction of~$\theta$ to~$B$. Then $(B,\triangleright_B,\theta_0)$ is an enveloping action for $(A,\gamma)$.
\end{theorem}

\begin{proof}
By Lemma~\ref{lem:B_module_alg}, $(B,\triangleright_B)$ is a non-unital global $H$-module algebra, so it remains to check \eqref{cond:ea1} to~\eqref{cond:ea4} for~$\theta_0$.

\emph{Part~1.} We construct a retraction of~$\theta_0$. Let
\[
\pi:=\eval_{H,A}\circ(u_H\ot\iota^\delta)\colon B\longrightarrow A.
\]
We draw $\pi$ as follows:
\[
\pi=\diag[scale=0.85]{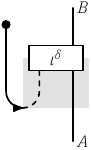}
\]
We show that
\begin{equation}\label{eq:pi}
\pi\circ\theta_0=\id_A
\qquad\text{and}\qquad
\pi\circ e^\delta=\eval_{H,A}\circ(u_H\ot\delta)=\gamma.
\end{equation}
By the definition of~$\theta_0$, $\pi\circ\theta_0=\eval_{H,A}\circ(u_H\ot\id_{[H,A]})\circ\theta$, which is~$\id_A$ by~\eqref{eq:gl1}. In the second identity, the first equality holds because $\delta=\iota^\delta\circ e^\delta$, and the second one is the chain
\[
\eval_{H,A}\circ(u_H\ot\delta)
\;=\; \diag[scale=0.85]{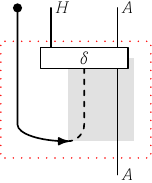}
\;\overset{\eqref{eq:gl3}}{=}\; \diag[scale=0.85]{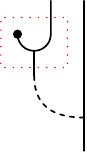}
\;\overset{\eqref{eq:alg}}{=}\; \gamma.
\]
By the first identity of~\eqref{eq:pi}, $\theta_0$ is a split monomorphism, so Remark~\ref{rem:images} gives $\Img(\theta_0)=A$, $\iota^{\theta_0}=\theta_0$ and $e^{\theta_0}=\id_A$. From here on, the drawings show~$\theta_0$ as the monomorphism of a right ideal in~\S\ref{subsec:ideals}, and Part~2 shows that it is one.

\emph{Part~2.} We show that $(A,\theta_0,\rho)$ is a right ideal of~$B$, where
\[
\rho:=m_A\circ(\id_A\ot\pi)\colon A\ot B\longrightarrow A.
\]
On the one hand,
\begin{align*}
m_{[H,A]}\circ(\theta\ot\delta)
\;&=\; \diag[scale=0.85]{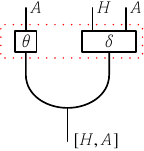}
\;\overset{\substack{\text{def. }\theta_0\\\text{epi-mono}}}{=}\; \diag[scale=0.85]{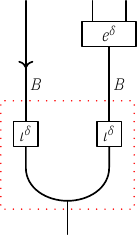}
\;\overset{\text{def. }m_B}{=}\; \diag[scale=0.85]{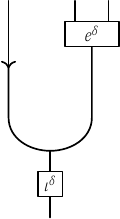}\\*[2ex]
&=\; \iota^\delta\circ m_B\circ(\theta_0\ot\id_B)\circ(\id_A\ot e^\delta),
\end{align*}
and, on the other hand,
\begin{align*}
\theta\circ m_A\circ(\id_A\ot\gamma)
\;&=\; \diag[scale=0.85]{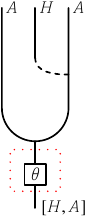}
\;\overset{\text{def. }\theta_0}{=}\; \diag[scale=0.85]{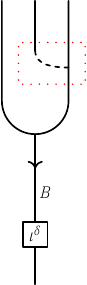}
\;\overset{\eqref{eq:pi}}{=}\; \diag[scale=0.85]{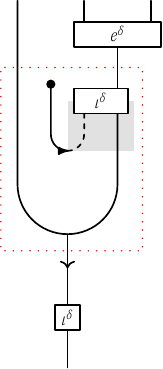}\\*[2ex]
&\overset{\text{def. }\rho}{=}\; \iota^\delta\circ\theta_0\circ\rho\circ(\id_A\ot e^\delta).
\end{align*}
By~\eqref{eq:gl4}, the first terms of the two displays are equal, so the last ones are equal too. Since $\CC$ is left closed, $A\ot-$ preserves epimorphisms, so $\id_A\ot e^\delta$ is an epimorphism. Canceling it and the monomorphism~$\iota^\delta$ gives
\[
m_B\circ(\theta_0\ot\id_B)=\theta_0\circ\rho,
\]
which is~\eqref{eq:ri1}. Since $\theta_0$ is a monomorphism by Part~1, $(A,\theta_0,\rho)$ is a right ideal of~$B$.

\emph{Part~3.} We obtain \eqref{cond:ea1} and~\eqref{cond:ea2}. The multiplication~\eqref{eq:ri4} of the right ideal of Part~2 is~$m_A$:
\[
\rho\circ(\id_A\ot\theta_0)
\;\overset{\text{def. }\rho}{=}\; \diag[scale=0.85]{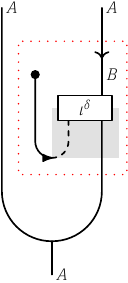}
\;\overset{\eqref{eq:pi}}{=}\; m_A.
\]
Hence~\eqref{eq:ri5} reads $m_B\circ(\theta_0\ot\theta_0)=\theta_0\circ m_A$, so $\theta_0$ is multiplicative. It is a monomorphism by Part~1, so \eqref{cond:ea1} holds. Since $m_A$ has the unit~$u_A$, the right ideal $(A,\theta_0,\rho)$ is unital, with unit~$u_A$. Since $\Img(\theta_0)=A$ and $\iota^{\theta_0}=\theta_0$ by Part~1, this is~\eqref{cond:ea2}. By Proposition~\ref{prop:partialization}, the non-unital global $H$-module algebra $(B,\triangleright_B)$ induces on this unital right ideal the partial action
\[
\gamma^{\theta_0}:=\rho\circ(\id_A\ot\triangleright_B)\circ(u_A\ot\id_H\ot\theta_0)\colon H\ot A\longrightarrow A,
\]
which is the partial action of \eqref{cond:ea3} and~\eqref{cond:ea4}.

\emph{Part~4.} We show that $\gamma^{\theta_0}$ is admissible, which is \eqref{cond:ea4}. Notice that
\[
\delta
\;\overset{\text{def. }\delta}{=}\; \diag[scale=0.85]{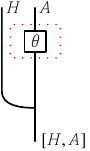}
\;\overset{\text{def. }\theta_0}{=}\; \diag[scale=0.85]{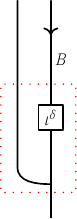}
\;\overset{\eqref{eq:submod}}{=}\; \diag[scale=0.85]{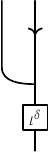}
\;=\; \iota^\delta\circ\triangleright_B\circ(\id_H\ot\theta_0).
\]
Since $\delta=\iota^\delta\circ e^\delta$ and $\iota^\delta$ is a monomorphism, this display gives
\begin{equation}\label{eq:e_delta}
e^\delta=\triangleright_B\circ(\id_H\ot\theta_0),
\end{equation}
so $\triangleright_B\circ(\id_H\ot\theta_0)$ is an epimorphism, and $\gamma^{\theta_0}$ is admissible; since $\iota^{\theta_0}=\theta_0$ by Part~1, this is \eqref{cond:ea4}.

\emph{Part~5.} We show that $\gamma^{\theta_0}=\gamma$, which gives \eqref{cond:ea3}:
\[
\gamma^{\theta_0}
\;\overset{\substack{\eqref{eq:ind}\\\text{def. }\rho}}{=}\; \diag[scale=0.85]{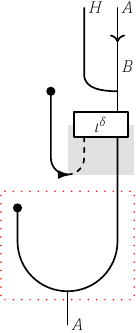}
\;\overset{\eqref{eq:alg}}{=}\; \pi\circ\triangleright_B\circ(\id_H\ot\theta_0)
\;\overset{\eqref{eq:e_delta}}{=}\; \pi\circ e^\delta
\;\overset{\eqref{eq:pi}}{=}\; \gamma.
\]
By Part~1, the corestriction of~$\theta_0$ to $\Img(\theta_0)=A$ is $e^{\theta_0}=\id_A$. By Part~3, the multiplication and the unit of the right ideal are $m_A$ and~$u_A$, so $\id_A$ is an isomorphism of algebras. Since $\gamma^{\theta_0}=\gamma$, it is an isomorphism from $(A,\gamma)$ to $(A,\gamma^{\theta_0})$, which is~\eqref{cond:ea3} and finishes the proof.
\end{proof}

From here on, $\theta_0$ is the corestriction of~$\theta$ to~$B$, a split monomorphism with $\Img(\theta_0)=A$, $\iota^{\theta_0}=\theta_0$ and $e^{\theta_0}=\id_A$, and $\gamma^{\theta_0}$ is the partial action that $(B,\triangleright_B,\theta_0)$ induces on~$A$, constructed in the proof of Theorem~\ref{thm:globalization}. We call $(B,\triangleright_B,\theta_0)$ the \emph{standard enveloping action} for~$(A,\gamma)$.

\subsection{Minimal enveloping actions}\label{subsec:minimal}

Now, we extend the minimality of~\cite{AB10} to the present setting. We write the triples of this subsection as $(B',\triangleright',\theta')$, with primes, so that $\theta$ and $\delta$ keep their meaning and $(B,\triangleright_B,\theta_0)$ still denotes the standard enveloping action. For an algebra~$A$, a non-unital global left $H$-module algebra $(B',\triangleright')$ and a morphism $\theta'\colon A\to B'$ in~$\CC$, we write $\delta':=\triangleright'\circ(\id_H\ot\theta')\colon H\ot A\to B'$, the analogue of the morphism~$\delta$ of~\eqref{eq:gl}; an index on the triple passes to~$\delta'$, as in $\delta'_i=\triangleright'_i\circ(\id_H\ot\theta'_i)$.

The partial action of a dilation is its global action cut down by the unit of the image, as the next result shows.

\begin{lemma}\label{lem:env_identity}
Let $(A,\gamma)$ be a partial left $H$-module algebra in~$\CC$, and let $(B',\triangleright',\theta')$ be a dilation of $(A,\gamma)$. Then
\begin{equation}\label{eq:env_identity}
\theta'\circ\gamma=m_{B'}\circ\bigl((\theta'\circ u_A)\ot(\triangleright'\circ(\id_H\ot\theta'))\bigr).
\end{equation}
\end{lemma}

\begin{proof}
Write $\theta'=\iota^{\theta'}\circ e^{\theta'}$ as in Remark~\ref{rem:images}, let $(\Img(\theta'),\iota^{\theta'},\rho')$ be the unital right ideal of \eqref{cond:ea2}, with unit $u'$, and let $\gamma'$ be the partial action that it induces on $\Img(\theta')$, \eqref{eq:ind}. By \eqref{cond:ea3}, $e^{\theta'}$ is a morphism of algebras, so $e^{\theta'}\circ u_A=u'$, and $e^{\theta'}\circ\gamma=\gamma'\circ(\id_H\ot e^{\theta'})$ by~\eqref{eq:pa_mor}. Hence
\[
\theta'\circ\gamma
\;=\; \diag[scale=0.85]{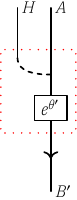}
\;\overset{\eqref{cond:ea3}}{=}\; \diag[scale=0.85]{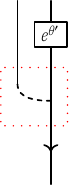}
\;\overset{\eqref{eq:ind}}{=}\; \diag[scale=0.85]{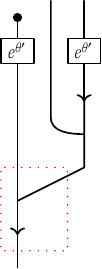}
\;\overset{\eqref{eq:ri1}}{=}\; \diag[scale=0.85]{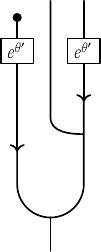}\;,
\]
where the third diagram draws the unit $u'$ as $e^{\theta'}\circ u_A$, and the last one is the right-hand side of~\eqref{eq:env_identity}.
\end{proof}

\begin{remark}\label{rem:triple}
Let $A$ be a unital algebra in~$\CC$ and let $(B',\triangleright',\theta')$ be a triple that induces a partial action on~$A$. Since $\theta'$ is a monomorphism, we take $\Img(\theta')=A$, $\iota^{\theta'}=\theta'$ and $e^{\theta'}=\id_A$, as in Remark~\ref{rem:images}; \eqref{cond:ea3} does not depend on this choice. Then~\eqref{cond:ea2} gives a morphism $\rho'\colon A\ot B'\to A$, unique because $\theta'$ is a monomorphism, such that $(A,\theta',\rho')$ is a unital right ideal of~$B'$, that is, $m_{B'}\circ(\theta'\ot\id_{B'})=\theta'\circ\rho'$ by~\eqref{eq:ri1}. Its multiplication~\eqref{eq:ri4} is $m_A$, since, by~\eqref{eq:ri1} and~\eqref{cond:ea1},
\[
\theta'\circ\rho'\circ(\id_A\ot\theta')=m_{B'}\circ(\theta'\ot\theta')=\theta'\circ m_A,
\]
so its unit is~$u_A$. We write
\[
\gamma^{\theta'}:=\rho'\circ(\id_A\ot\triangleright')\circ(u_A\ot\id_H\ot\theta')
\]
for the partial action~\eqref{eq:ind} that it induces on~$A$; \eqref{cond:ea3} for a partial action $(A,\gamma)$ then says that $\gamma^{\theta'}=\gamma$.
\end{remark}

Let $(A,\gamma)$ be a partial left $H$-module algebra in~$\CC$. A \emph{morphism of enveloping actions} $(B'_1,\triangleright'_1,\theta'_1)\to(B'_2,\triangleright'_2,\theta'_2)$ for $(A,\gamma)$ is a morphism of non-unital global $H$-module algebras $f\colon B'_1\to B'_2$ such that $f\circ\theta'_1=\theta'_2$.

\begin{definition}[Minimality]\label{def:minimal}
Let $A$ be a unital algebra in~$\CC$, and let $(B',\triangleright',\theta')$ be a triple that induces a partial action on~$A$. Let
\begin{equation}\label{eq:psi}
\Psi_{B'}:=\rho'\circ(u_A\ot\triangleright')\colon H\ot B'\to A.
\end{equation}
The triple $(B',\triangleright',\theta')$ is \emph{minimal} if, for every object $X$ of~$\CC$, the map $\Hom_\CC(X,B')\to\Hom_\CC(H\ot X,A)$, given by $f\mapsto\Psi_{B'}\circ(\id_H\ot f)$, is injective.
\end{definition}

From here to the end of this subsection, we also assume that $\CC$ is left closed. The \emph{comparison morphism} of a triple $(B',\triangleright',\theta')$ that induces a partial action on a unital algebra~$A$ is the transpose $\Phi_{B'}\colon B'\to[H,A]$ of~$\Psi_{B'}$ under~\eqref{eq:cmc}; by~\eqref{eq:curry},
\begin{equation}\label{eq:phi}
\eval_{H,A}\circ(\id_H\ot\Phi_{B'})=\Psi_{B'}.
\end{equation}
The next lemma compares the triple with~$[H,A]$, where the standard enveloping action lives, and reduces minimality to $\Phi_{B'}$ being a monomorphism.

\begin{lemma}\label{lem:comparison}
Let $A$ be a unital algebra in~$\CC$, and $(B',\triangleright',\theta')$ a triple that induces a partial action on~$A$, with comparison morphism~$\Phi_{B'}$. Then:
\begin{enumerate}
\item $\Phi_{B'}\circ\triangleright'=\triangleright\circ(\id_H\ot\Phi_{B'})$, with $\triangleright$ the canonical global $H$-action on~$[H,A]$.
\item $\Phi_{B'}\circ m_{B'}=m_{[H,A]}\circ(\Phi_{B'}\ot\Phi_{B'})$, so $\Phi_{B'}$ is a morphism of non-unital global $H$-module algebras $(B',\triangleright')\to([H,A],\triangleright)$.
\item $\Psi_{B'}\circ(\id_H\ot\theta')=\gamma^{\theta'}$, and $\Phi_{B'}\circ\theta'$ is the transpose of~$\gamma^{\theta'}$.
\item For every morphism $f\colon X\to B'$, the morphism $\Psi_{B'}\circ(\id_H\ot f)$ is the uncurried form of $\Phi_{B'}\circ f$; so the triple is minimal if and only if $\Phi_{B'}$ is a monomorphism.
\end{enumerate}
\end{lemma}

\begin{proof}
(i) The two sides have the same uncurried form:
\begin{align*}
&\diag[scale=0.85]{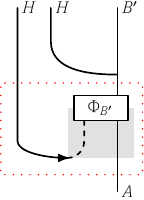}
\;\overset{\eqref{eq:phi}}{=}\; \diag[scale=0.85]{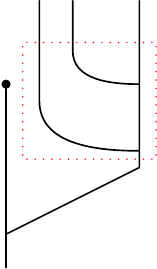}
\;\overset{\eqref{eq:lm}}{=}\; \diag[scale=0.85]{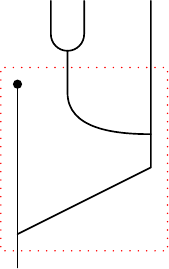}\displaybreak[0]\\[2ex]
&\quad\overset{\eqref{eq:phi}}{=}\; \diag[scale=0.85]{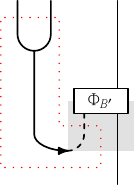}
\;\overset{\eqref{eq:conv_act2}}{=}\; \diag[scale=0.85]{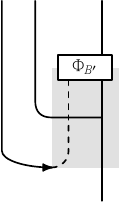}\;,
\end{align*}
so they are equal by the uniqueness of currying.

(ii) The two sides have the same uncurried form, where~\eqref{eq:ri4} is used in the form $\rho'\circ(\id_A\ot\theta')=m_A$:
\begin{align*}
&\diag[scale=0.85]{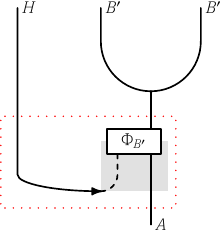}
\;\overset{\eqref{eq:phi}}{=}\; \diag[scale=0.85]{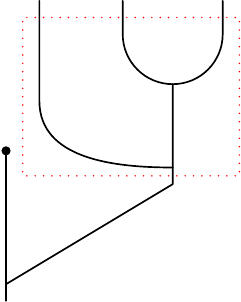}
\;\overset{\eqref{eq:ga1}}{=}\; \diag[scale=0.85]{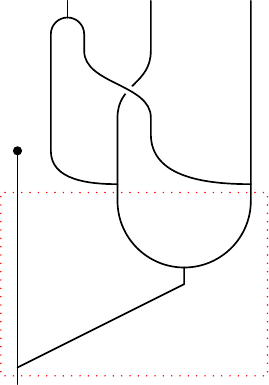}\displaybreak[0]\\[2ex]
&\quad\overset{\eqref{eq:ri2}}{=}\; \diag[scale=0.85]{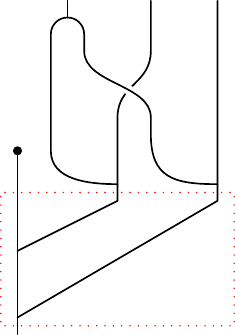}
\;\overset{\eqref{eq:ri7}}{=}\; \diag[scale=0.85]{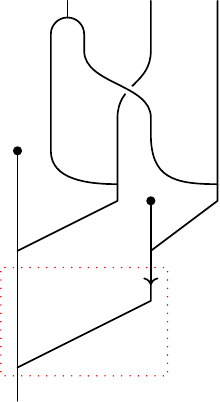}
\;\overset{\eqref{eq:ri4}}{=}\; \diag[scale=0.85]{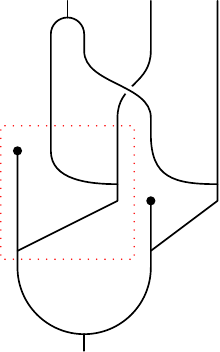}\displaybreak[0]\\[2ex]
&\quad\overset{\eqref{eq:phi}}{=}\; \diag[scale=0.85]{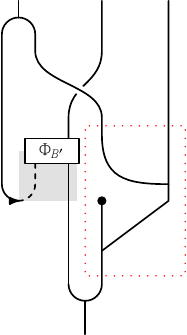}
\;\overset{\eqref{eq:phi}}{=}\; \diag[scale=0.85]{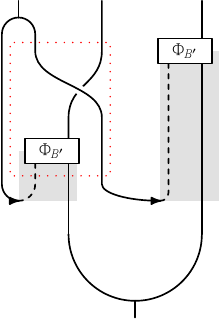}
\;\overset{\eqref{eq:nat_braid}}{=}\; \diag[scale=0.85]{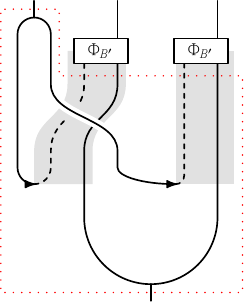}\displaybreak[0]\\[2ex]
&\quad\overset{\eqref{eq:conv3}}{=}\; \diag[scale=0.85]{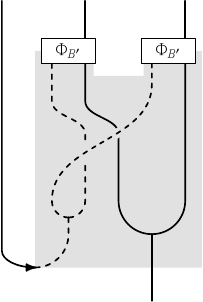}\;.
\end{align*}
By the uniqueness of currying, the two sides of~(ii) are equal; with~(i) and Proposition~\ref{prop:conv_act}, $\Phi_{B'}$ is a morphism of non-unital global $H$-module algebras. No step uses an antipode.

(iii) By~\eqref{eq:psi} and~\eqref{eq:ind},
\[
\Psi_{B'}\circ(\id_H\ot\theta')=\rho'\circ(\id_A\ot\triangleright')\circ(u_A\ot\id_H\ot\theta')=\gamma^{\theta'}.
\]
By~\eqref{eq:phi},
\[
\eval_{H,A}\circ(\id_H\ot(\Phi_{B'}\circ\theta'))=\Psi_{B'}\circ(\id_H\ot\theta')=\gamma^{\theta'},
\]
so $\Phi_{B'}\circ\theta'$ is the transpose of~$\gamma^{\theta'}$.

(iv) By~\eqref{eq:phi},
\[
\eval_{H,A}\circ(\id_H\ot(\Phi_{B'}\circ f))=\Psi_{B'}\circ(\id_H\ot f).
\]
Since currying is a bijection, $\Phi_{B'}\circ f=\Phi_{B'}\circ g$ if and only if $\Psi_{B'}\circ(\id_H\ot f)=\Psi_{B'}\circ(\id_H\ot g)$.
\end{proof}

From here to the end of this subsection, we further assume that $\CC$ is abelian. Minimality is also a condition on submodules, as the next result shows: no nonzero $H$-submodule of~$B'$ is annihilated by the unit of the image.

\begin{proposition}\label{prop:minimal_forms}
Let $A$ be an algebra in~$\CC$, and $(B',\triangleright',\theta')$ a triple that induces a partial action on~$A$. The triple is minimal if and only if, for every left $H$-submodule $j\colon M\hookrightarrow B'$ of $(B',\triangleright')$ such that $m_{B'}\circ((\theta'\circ u_A)\ot j)=0$, the object $M$ is zero.
\end{proposition}

\begin{proof}
Since $\CC$ is abelian and left closed, $H\ot-$ is a left adjoint between additive categories, so it is additive: $\id_H\ot0=0$, and the transpose of a zero morphism is zero. We use three chains, for an $H$-submodule $j\colon M\hookrightarrow B'$ with action $\triangleright_M$:
\[
\diag[scale=0.85]{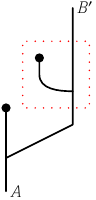}
\;\overset{\eqref{eq:lm}}{=}\; \diag[scale=0.85]{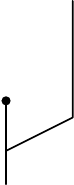}\;,
\qquad
\diag[scale=0.85]{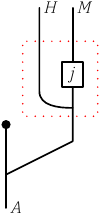}
\;\overset{\eqref{eq:submodule}}{=}\; \diag[scale=0.85]{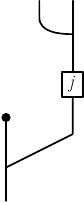}\;,
\qquad
\diag[scale=0.85]{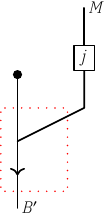}
\;\overset{\eqref{eq:ri1}}{=}\; \diag[scale=0.85]{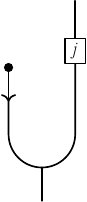}\;,
\]
that is,
\begin{gather}
\Psi_{B'}\circ(u_H\ot\id_{B'})=\rho'\circ(u_A\ot\id_{B'}),\label{eq:forms1}\\
\Psi_{B'}\circ(\id_H\ot j)=\rho'\circ(u_A\ot j)\circ\triangleright_M,\label{eq:forms2}\\
\theta'\circ\rho'\circ(u_A\ot j)=m_{B'}\circ((\theta'\circ u_A)\ot j).\label{eq:forms3}
\end{gather}

Suppose that the triple is minimal, and let $j\colon M\to B'$ be an $H$-submodule with $m_{B'}\circ((\theta'\circ u_A)\ot j)=0$. By~\eqref{eq:forms3}, $\theta'\circ\rho'\circ(u_A\ot j)=0$, so $\rho'\circ(u_A\ot j)=0$, since $\theta'$ is a monomorphism. By~\eqref{eq:forms2},
\[
\Psi_{B'}\circ(\id_H\ot j)=0=\Psi_{B'}\circ(\id_H\ot0),
\]
so $j=0$ by minimality, and $M$ is zero, since $j$ is a monomorphism. Conversely, let $k\colon K\to B'$ be the kernel of $\Phi_{B'}$. By Lemma~\ref{lem:comparison}(i),
\[
\Phi_{B'}\circ\triangleright'\circ(\id_H\ot k)=\triangleright\circ(\id_H\ot(\Phi_{B'}\circ k))=0,
\]
so $\triangleright'\circ(\id_H\ot k)=k\circ\triangleright_K$ for a unique $\triangleright_K$, and $(K,\triangleright_K)$ is an $H$-submodule of $(B',\triangleright')$: the module axioms follow from those of $\triangleright'$ by canceling the monomorphism~$k$, as in the last paragraph of the proof of Lemma~\ref{lem:submod}. By Lemma~\ref{lem:comparison}(iv), $\Psi_{B'}\circ(\id_H\ot k)$ is the uncurried form of $\Phi_{B'}\circ k=0$, so it is zero. By~\eqref{eq:forms1},
\[
\rho'\circ(u_A\ot k)=\Psi_{B'}\circ(\id_H\ot k)\circ(u_H\ot\id_K)=0,
\]
and by~\eqref{eq:forms3}, $m_{B'}\circ((\theta'\circ u_A)\ot k)=0$. By the hypothesis, $K$ is zero, so $\Phi_{B'}$ is a monomorphism, and the triple is minimal by Lemma~\ref{lem:comparison}(iv).
\end{proof}

For $\CC=\Vec$, Proposition~\ref{prop:minimal_forms} recovers the minimality of~\cite[Def.~4]{AB10}: an $H$-submodule $j\colon M\hookrightarrow B'$ is a subspace that~$\triangleright'$ maps into itself, and $m_{B'}\circ((\theta'\circ u_A)\ot j)=0$ says that $\theta'(1_A)M=0$; so the triple is minimal if and only if, for every $H$-submodule~$M$ of~$B'$, $\theta'(1_A)M=0$ implies $M=0$. The same condition, with a projection in place of $b\mapsto\theta'(1_A)b$, defines the minimal dilations of~\cite{ABV19}. For an enveloping action $(B',\triangleright',\theta'')$ in the sense of~\cite[Def.~3]{AB10}, with an isomorphism $\varphi\colon A\to\Img(\theta'')$ and $\theta'=\iota^{\theta''}\circ\varphi$ as in the second paragraph after Definition~\ref{def:env_action}, the element $\theta'(1_A)=\theta''(1_A)$ is the unit of~$\Img(\theta'')$, so the condition is the same for $\theta''$ and for~$\theta'$. Moreover, $\Phi_{B'}(b)(h)=\theta'^{-1}\bigl(\theta'(1_A)(h\triangleright'b)\bigr)$; on the elements $h\triangleright'\theta'(a)$ this is the map~$\Phi$ of Theorem~2 of that paper, whose multiplicativity is shown there with the antipode, which Lemma~\ref{lem:comparison} does not use. The next proposition computes the comparison morphism of the standard enveloping action and shows that this action is minimal.

\begin{proposition}\label{prop:standard_minimal}
Let $H$ be a Hopf algebra, and let $(A,\gamma)$ be a partial left $H$-module algebra in~$\CC$. Then the comparison morphism of the standard enveloping action $(B,\triangleright_B,\theta_0)$ for $(A,\gamma)$ is $\Phi_B=\iota^\delta$. In particular, $(B,\triangleright_B,\theta_0)$ is minimal.
\end{proposition}

\begin{proof}
By Theorem~\ref{thm:globalization}, $(B,\triangleright_B,\theta_0)$ satisfies~\eqref{cond:ea3}, so $\gamma^{\theta_0}=\gamma$, and the transpose of $\gamma^{\theta_0}$ is~$\theta$. By~\eqref{eq:e_delta}, $e^\delta=\triangleright_B\circ(\id_H\ot\theta_0)$. By Lemma~\ref{lem:comparison}(i) and~(iii),
\[
\Phi_B\circ e^\delta=\Phi_B\circ\triangleright_B\circ(\id_H\ot\theta_0)=\triangleright\circ(\id_H\ot(\Phi_B\circ\theta_0))=\triangleright\circ(\id_H\ot\theta)=\delta=\iota^\delta\circ e^\delta.
\]
Canceling the epimorphism $e^\delta$ gives $\Phi_B=\iota^\delta$, a monomorphism, so the triple is minimal by Lemma~\ref{lem:comparison}(iv).
\end{proof}

Comparison morphisms also give uniqueness: two minimal enveloping actions are isomorphic, by a unique isomorphism of enveloping actions, and, as a consequence, when $H$ is a Hopf algebra, every enveloping action maps onto the standard one by a unique morphism.

\begin{theorem}\label{thm:uniqueness}
Let $(A,\gamma)$ be a partial left $H$-module algebra in~$\CC$, let $\theta\colon A\to[H,A]$ be the transpose of~$\gamma$, and let $\delta:=\triangleright\circ(\id_H\ot\theta)$, with $\triangleright$ the canonical global $H$-action on~$[H,A]$. Then:
\begin{enumerate}
\item For every enveloping action $(B',\triangleright',\theta')$ for $(A,\gamma)$, its comparison morphism satisfies $\Phi_{B'}\circ\delta'=\delta$, with $\delta'=\triangleright'\circ(\id_H\ot\theta')$. Therefore, $\Img(\Phi_{B'})=\Img(\delta)$.
\item Between two enveloping actions for $(A,\gamma)$ there is at most one morphism of enveloping actions.
\item Two minimal enveloping actions for $(A,\gamma)$ are isomorphic, by a unique isomorphism of enveloping actions.
\end{enumerate}
\end{theorem}

\begin{proof}
(i) By~\eqref{cond:ea4}, $\delta'$ is an epimorphism. By Lemma~\ref{lem:comparison}(i) and~(iii), with $\gamma^{\theta'}=\gamma$,
\[
\Phi_{B'}\circ\delta'=\triangleright\circ(\id_H\ot(\Phi_{B'}\circ\theta'))=\triangleright\circ(\id_H\ot\theta)=\delta,
\]
so $\Img(\Phi_{B'})=\Img(\delta)$.

(ii) If $f$ is a morphism of enveloping actions $(B'_1,\triangleright'_1,\theta'_1)\to(B'_2,\triangleright'_2,\theta'_2)$, then
\[
f\circ\delta'_1=f\circ\triangleright'_1\circ(\id_H\ot\theta'_1)=\triangleright'_2\circ(\id_H\ot(f\circ\theta'_1))=\delta'_2,
\]
and $\delta'_1$ is an epimorphism, so $f$ is unique.

(iii) Let $(B'_1,\triangleright'_1,\theta'_1)$ and $(B'_2,\triangleright'_2,\theta'_2)$ be minimal enveloping actions for $(A,\gamma)$, with comparison morphisms $\Phi_1$ and $\Phi_2$, which are monomorphisms by Lemma~\ref{lem:comparison}(iv). Since $\Phi_1\circ\delta'_1=\delta=\Phi_2\circ\delta'_2$ by~(i), Lemma~\ref{lem:abelian}, with the epimorphism $\delta'_1$ and the monomorphism $\Phi_2$, gives a morphism $k\colon B'_1\to B'_2$ with $\Phi_1=\Phi_2\circ k$; canceling the monomorphism $\Phi_2$ in $\Phi_2\circ k\circ\delta'_1=\Phi_1\circ\delta'_1=\Phi_2\circ\delta'_2$ gives $k\circ\delta'_1=\delta'_2$. In the same way, $\Phi_2=\Phi_1\circ k'$ and $k'\circ\delta'_2=\delta'_1$ for a morphism $k'\colon B'_2\to B'_1$. Then $k'\circ k\circ\delta'_1=\delta'_1$ and $k\circ k'\circ\delta'_2=\delta'_2$, so $k'\circ k=\id$ and $k\circ k'=\id$, since $\delta'_1$ and $\delta'_2$ are epimorphisms. By Lemma~\ref{lem:comparison} for both enveloping actions,
\begin{gather*}
\Phi_2\circ k\circ\triangleright'_1=\Phi_1\circ\triangleright'_1=\triangleright\circ(\id_H\ot\Phi_1)=\triangleright\circ(\id_H\ot(\Phi_2\circ k))=\Phi_2\circ\triangleright'_2\circ(\id_H\ot k),\\
\Phi_2\circ k\circ m_{B'_1}=m_{[H,A]}\circ(\Phi_1\ot\Phi_1)=m_{[H,A]}\circ(\Phi_2\ot\Phi_2)\circ(k\ot k)=\Phi_2\circ m_{B'_2}\circ(k\ot k),\\
\Phi_2\circ k\circ\theta'_1=\Phi_1\circ\theta'_1=\theta=\Phi_2\circ\theta'_2,
\end{gather*}
so $k$ is a morphism of enveloping actions, since $\Phi_2$ is a monomorphism; so is its inverse $k'$. The isomorphism~$k$ is unique by~(ii).
\end{proof}

\begin{corollary}\label{cor:minimal_unique}
Let $H$ be a Hopf algebra, and let $(A,\gamma)$ be a partial left $H$-module algebra in~$\CC$. Then the standard enveloping action $(B,\triangleright_B,\theta_0)$ for $(A,\gamma)$ is minimal. Moreover, for every enveloping action $(B',\triangleright',\theta')$ for $(A,\gamma)$ there is a unique morphism of enveloping actions~$q$ from $(B',\triangleright',\theta')$ to $(B,\triangleright_B,\theta_0)$. The morphism~$q$ is an epimorphism with $\iota^\delta\circ q=\Phi_{B'}$, and it is an isomorphism if and only if $(B',\triangleright',\theta')$ is minimal.
\end{corollary}

\begin{proof}
By Proposition~\ref{prop:standard_minimal}, $(B,\triangleright_B,\theta_0)$ is minimal and $\Phi_B=\iota^\delta$. By Theorem~\ref{thm:uniqueness}(i), $\Phi_{B'}\circ\delta'=\delta=\iota^\delta\circ e^\delta$, and $\delta'$ is an epimorphism by~\eqref{cond:ea4}, so Lemma~\ref{lem:abelian} gives $q\colon B'\to B$ with $\Phi_{B'}=\iota^\delta\circ q$; canceling the monomorphism $\iota^\delta$ in $\iota^\delta\circ q\circ\delta'=\Phi_{B'}\circ\delta'=\iota^\delta\circ e^\delta$ gives $q\circ\delta'=e^\delta$, so $q$ is an epimorphism. By Lemma~\ref{lem:comparison}, \eqref{eq:submod} for $B=\Img(\delta)$, \eqref{eq:mB}, and $\iota^\delta\circ\theta_0=\theta$ (the definition of~$\theta_0$), we have
\begin{gather*}
\iota^\delta\circ q\circ\triangleright'=\Phi_{B'}\circ\triangleright'=\triangleright\circ(\id_H\ot(\iota^\delta\circ q))=\iota^\delta\circ\triangleright_B\circ(\id_H\ot q),\\
\iota^\delta\circ q\circ m_{B'}=m_{[H,A]}\circ(\Phi_{B'}\ot\Phi_{B'})=m_{[H,A]}\circ(\iota^\delta\ot\iota^\delta)\circ(q\ot q)=\iota^\delta\circ m_B\circ(q\ot q),\\
\iota^\delta\circ q\circ\theta'=\Phi_{B'}\circ\theta'=\theta=\iota^\delta\circ\theta_0,
\end{gather*}
so $q$ is a morphism of enveloping actions, since $\iota^\delta$ is a monomorphism; it is unique by Theorem~\ref{thm:uniqueness}(ii). If $(B',\triangleright',\theta')$ is minimal, then Theorem~\ref{thm:uniqueness}(iii) and Proposition~\ref{prop:standard_minimal} give an isomorphism of enveloping actions $B'\to B$, which is $q$ by uniqueness. If $q$ is an isomorphism, then $\Phi_{B'}=\iota^\delta\circ q$ is a monomorphism, so the enveloping action is minimal by Lemma~\ref{lem:comparison}(iv).
\end{proof}

This is the analogue of~\cite[Thms.~2 and~3]{AB10}. For partial modules, the corresponding result is~\cite[Prop.~4.7]{ABV19}. Notice that Theorem~\ref{thm:uniqueness}(ii), that there is at most one morphism between two enveloping actions for $(A,\gamma)$, uses only the definition of a morphism of enveloping actions and~\eqref{cond:ea4}, so it holds for a bialgebra in any braided monoidal category. No step of the proofs of Lemma~\ref{lem:comparison}, Proposition~\ref{prop:minimal_forms} and Theorem~\ref{thm:uniqueness} uses an antipode; the antipode enters only through Theorem~\ref{thm:globalization}.

We now prove some useful identities of the morphisms $[\id_H,\alpha]$ of~\S\ref{subsec:conv_alg}.

\begin{lemma}\label{lem:hom_alpha}
Let $\CC$ be a left closed braided monoidal category, let $A_1$ and $A_2$ be algebras in~$\CC$, and let $\alpha\colon A_1\to A_2$ be a morphism in~$\CC$. Write $\triangleright$ for the canonical global $H$-actions on $[H,A_1]$ and on $[H,A_2]$. Then:
\begin{enumerate}
\item $[\id_H,\alpha]\circ\triangleright=\triangleright\circ(\id_H\ot[\id_H,\alpha])$.
\item If $\alpha$ is multiplicative, then $[\id_H,\alpha]\circ m_{[H,A_1]}=m_{[H,A_2]}\circ([\id_H,\alpha]\ot[\id_H,\alpha])$.
\item If $\gamma_1\colon H\ot A_1\to A_1$ and $\gamma_2\colon H\ot A_2\to A_2$ are morphisms in~$\CC$ such that $\alpha\circ\gamma_1=\gamma_2\circ(\id_H\ot\alpha)$, then $[\id_H,\alpha]\circ\widehat{\gamma_1}=\widehat{\gamma_2}\circ\alpha$, where $\widehat{\gamma_i}\colon A_i\to[H,A_i]$ is the transpose of~$\gamma_i$.
\end{enumerate}
\end{lemma}

\begin{proof}
The morphism $[\id_H,\alpha]$ satisfies $\eval_{H,A_2}\circ(\id_H\ot[\id_H,\alpha])=\alpha\circ\eval_{H,A_1}$, by~\eqref{eq:curry1}. By the uniqueness of currying, each identity follows from the equality of the evaluations of its two sides.

(i) These evaluations agree by the chain
\[
\diag[scale=0.85]{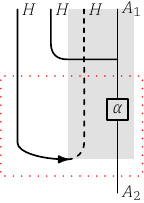}
\;\overset{\eqref{eq:curry1}}{=}\; \diag[scale=0.85]{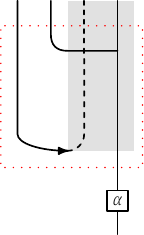}
\;\overset{\eqref{eq:conv_act2}}{=}\; \diag[scale=0.85]{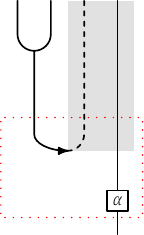}
\;\overset{\eqref{eq:curry1}}{=}\; \diag[scale=0.85]{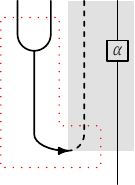}
\;\overset{\eqref{eq:conv_act2}}{=}\; \diag[scale=0.85]{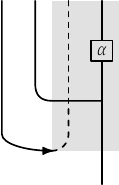}\;.
\]

(ii) If $\alpha$ is multiplicative, they agree by the chain
\begin{align*}
&\diag[scale=0.85]{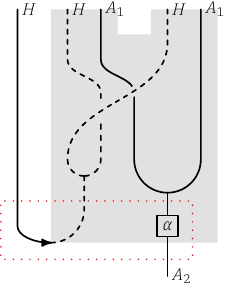}
\;\overset{\eqref{eq:curry1}}{=}\; \diag[scale=0.85]{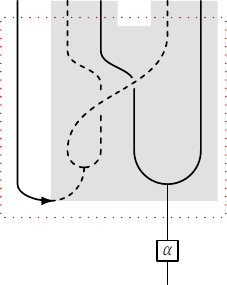}
\;\overset{\eqref{eq:conv3}}{=}\; \diag[scale=0.85]{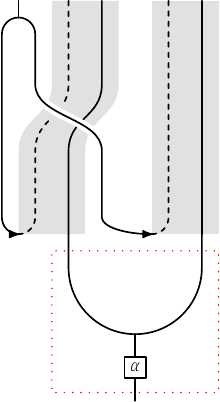}\displaybreak[0]\\[2ex]
&\quad\overset{\text{hyp.}}{=}\; \diag[scale=0.85]{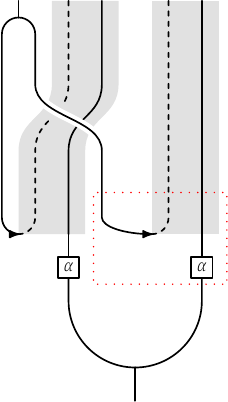}
\;\overset{\eqref{eq:curry1}}{=}\; \diag[scale=0.85]{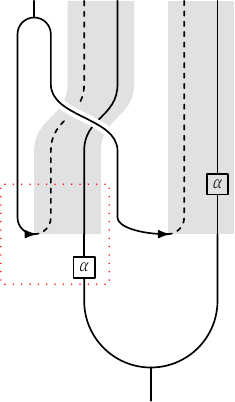}
\;\overset{\eqref{eq:curry1}}{=}\; \diag[scale=0.85]{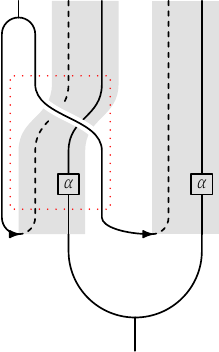}\displaybreak[0]\\[2ex]
&\quad\overset{\eqref{eq:nat_braid}}{=}\; \diag[scale=0.85]{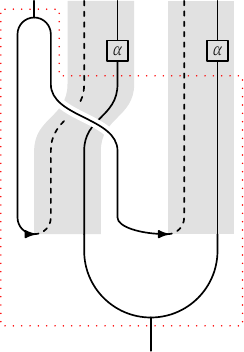}
\;\overset{\eqref{eq:conv3}}{=}\; \diag[scale=0.85]{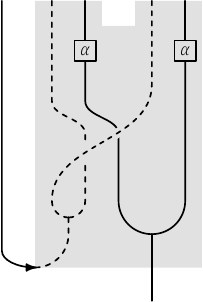}\;,
\end{align*}
where the step tagged \emph{hyp.} uses the multiplicativity of~$\alpha$.

(iii) They agree by the chain
\[
\diag[scale=0.85]{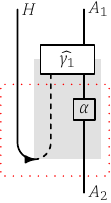}
\;\overset{\eqref{eq:curry1}}{=}\; \diag[scale=0.85]{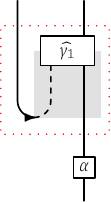}
\;\overset{\eqref{eq:curry}}{=}\; \diag[scale=0.85]{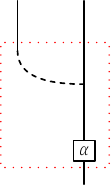}
\;\overset{\text{hyp.}}{=}\; \diag[scale=0.85]{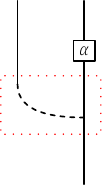}
\;\overset{\eqref{eq:curry}}{=}\; \diag[scale=0.85]{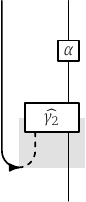}\;,
\]
where the step tagged \emph{hyp.} uses $\alpha\circ\gamma_1=\gamma_2\circ(\id_H\ot\alpha)$.
\end{proof}

With~$\CC$ again abelian and left closed, minimal dilations have the following universal property, with respect to enveloping actions and morphisms that commute with the partial actions.

\begin{theorem}\label{thm:universal}
Let $(A_1,\gamma_1)$ and $(A_2,\gamma_2)$ be partial left $H$-module algebras in~$\CC$, let $(B'_1,\triangleright'_1,\theta'_1)$ be an enveloping action for $(A_1,\gamma_1)$, and let $(B'_2,\triangleright'_2,\theta'_2)$ be a minimal dilation of $(A_2,\gamma_2)$. Let $\alpha\colon A_1\to A_2$ be a morphism in~$\CC$ such that $\alpha\circ\gamma_1=\gamma_2\circ(\id_H\ot\alpha)$. Then:
\begin{enumerate}
\item There is a unique morphism $F\colon B'_1\to B'_2$ satisfying
\begin{gather}
F\circ\triangleright'_1=\triangleright'_2\circ(\id_H\ot F),\label{eq:up1}\tag{UP1}\\
F\circ\theta'_1=\theta'_2\circ\alpha.\label{eq:up2}\tag{UP2}
\end{gather}
Moreover, $F$ satisfies
\begin{equation}\label{eq:up3}\tag{UP3}
\Phi_{B'_2}\circ F=[\id_H,\alpha]\circ\Phi_{B'_1}.
\end{equation}
\item If $\alpha$ is multiplicative, then $F$ is a morphism of non-unital global $H$-module algebras.
\end{enumerate}
\end{theorem}

\begin{proof}
Write $\Phi_i=\Phi_{B'_i}$ and $\widehat{\gamma_i}$ for the transpose of $\gamma_i$, for $i=1,2$, and let $\delta'_i=\triangleright'_i\circ(\id_H\ot\theta'_i)$ be the morphism~$\delta'$ of $(B'_i,\triangleright'_i,\theta'_i)$; the action of Proposition~\ref{prop:conv_act} on $[H,A_1]$ and on $[H,A_2]$ is written~$\triangleright$.

(i) Let $\delta_2=\triangleright\circ(\id_H\ot\widehat{\gamma_2})$. The composites $\Phi_2\circ\triangleright'_2\circ(\id_H\ot(\theta'_2\circ\alpha))$ and $[\id_H,\alpha]\circ\Phi_1\circ\delta'_1$ are both equal to $\delta_2\circ(\id_H\ot\alpha)$, by Lemma~\ref{lem:comparison}(i) and~(iii) for both triples, with $\gamma^{\theta'_i}=\gamma_i$, and by Lemma~\ref{lem:hom_alpha}(i) and~(iii):
\begin{gather*}
\Phi_2\circ\triangleright'_2\circ(\id_H\ot(\theta'_2\circ\alpha))=\triangleright\circ(\id_H\ot(\widehat{\gamma_2}\circ\alpha))=\delta_2\circ(\id_H\ot\alpha),\\
[\id_H,\alpha]\circ\Phi_1\circ\delta'_1=[\id_H,\alpha]\circ\triangleright\circ(\id_H\ot\widehat{\gamma_1})=\triangleright\circ(\id_H\ot([\id_H,\alpha]\circ\widehat{\gamma_1}))=\delta_2\circ(\id_H\ot\alpha).
\end{gather*}
By~\eqref{cond:ea4}, $\delta'_1$ is an epimorphism, and, by minimality and Lemma~\ref{lem:comparison}(iv), $\Phi_2$ is a monomorphism. So Lemma~\ref{lem:abelian} gives $F\colon B'_1\to B'_2$ with $\Phi_2\circ F=[\id_H,\alpha]\circ\Phi_1$, which is~\eqref{eq:up3}. To prove~\eqref{eq:up1} and~\eqref{eq:up2}, we compose their two sides with the monomorphism~$\Phi_2$; by Lemma~\ref{lem:comparison}(i) and~(iii), \eqref{eq:up3} and Lemma~\ref{lem:hom_alpha}(i) and~(iii),
\begin{gather*}
\Phi_2\circ F\circ\triangleright'_1=[\id_H,\alpha]\circ\triangleright\circ(\id_H\ot\Phi_1)=\triangleright\circ(\id_H\ot(\Phi_2\circ F))=\Phi_2\circ\triangleright'_2\circ(\id_H\ot F),\\
\Phi_2\circ F\circ\theta'_1=[\id_H,\alpha]\circ\widehat{\gamma_1}=\widehat{\gamma_2}\circ\alpha=\Phi_2\circ\theta'_2\circ\alpha.
\end{gather*}
If $F'\colon B'_1\to B'_2$ also satisfies \eqref{eq:up1} and~\eqref{eq:up2}, then $F\circ\delta'_1$ and $F'\circ\delta'_1$ are both equal to $\triangleright'_2\circ(\id_H\ot(\theta'_2\circ\alpha))$, by \eqref{eq:up1} and~\eqref{eq:up2}, so $F'=F$, since $\delta'_1$ is an epimorphism.

(ii) If $\alpha$ is multiplicative, then so is~$[\id_H,\alpha]$, by Lemma~\ref{lem:hom_alpha}(ii), and Lemma~\ref{lem:comparison}(ii) and~\eqref{eq:up3} give
\[
\Phi_2\circ F\circ m_{B'_1}=[\id_H,\alpha]\circ m_{[H,A_1]}\circ(\Phi_1\ot\Phi_1)=m_{[H,A_2]}\circ(\Phi_2\ot\Phi_2)\circ(F\ot F)=\Phi_2\circ m_{B'_2}\circ(F\ot F).
\]
Since $\Phi_2$ is a monomorphism, $F\circ m_{B'_1}=m_{B'_2}\circ(F\ot F)$, and, with~\eqref{eq:up1}, $F$ is a morphism of non-unital global $H$-module algebras.
\end{proof}

For unital algebras, Theorem~\ref{thm:universal} generalizes~\cite[Thm.~35]{AF25}, which assumes a further axiom on the partial action and whose proof of multiplicativity uses the antipode; the proof above needs neither, nor does it need~\eqref{cond:ea4} for $(B'_2,\triangleright'_2,\theta'_2)$.

For a single partial action and $\alpha=\id_A$, Theorem~\ref{thm:universal} shows that minimal enveloping actions are terminal and, when a minimal one exists, that the terminal ones are minimal.

\begin{corollary}\label{cor:terminal}
Let $(A,\gamma)$ be a partial left $H$-module algebra in~$\CC$. Then:
\begin{enumerate}
\item Every minimal enveloping action for $(A,\gamma)$ is a terminal object of the category of enveloping actions for $(A,\gamma)$ and their morphisms.
\item If $(A,\gamma)$ has a minimal enveloping action, then every terminal object of this category is minimal.
\end{enumerate}
\end{corollary}

\begin{proof}
(i) Let $(B',\triangleright',\theta')$ be a minimal enveloping action and $(B'',\triangleright'',\theta'')$ an enveloping action for $(A,\gamma)$. A minimal enveloping action is a minimal dilation, so Theorem~\ref{thm:universal}, with $(A_1,\gamma_1)=(A_2,\gamma_2)=(A,\gamma)$ and $\alpha=\id_A$, gives a unique morphism $F\colon B''\to B'$ that satisfies \eqref{eq:up1} and~\eqref{eq:up2}, and $F$ is a morphism of non-unital global $H$-module algebras by part~(ii) of that theorem. So $F$ is a morphism of enveloping actions. Every morphism of enveloping actions $B''\to B'$ satisfies \eqref{eq:up1} and~\eqref{eq:up2}, so it is~$F$.

(ii) Let $(T,\triangleright_T,\theta_T)$ be a terminal object and $(B',\triangleright',\theta')$ a minimal enveloping action for $(A,\gamma)$. By~(i), both are terminal, so the unique morphism of enveloping actions $g\colon T\to B'$ is an isomorphism. By the uniqueness in Theorem~\ref{thm:universal}(i), $g$ is the morphism~$F$ of that theorem for $\alpha=\id_A$, so \eqref{eq:up3} gives $\Phi_{B'}\circ g=\Phi_T$, since $[\id_H,\id_A]=\id_{[H,A]}$. Since $\Phi_{B'}$ is a monomorphism, by Lemma~\ref{lem:comparison}(iv), so is~$\Phi_T$, and $T$ is minimal by the same lemma.
\end{proof}

Under the hypotheses of Theorem~\ref{thm:globalization}, every partial left $H$-module algebra $(A,\gamma)$ has a minimal enveloping action, by Corollary~\ref{cor:minimal_unique}; so minimality is then a universal property among the enveloping actions for $(A,\gamma)$, which satisfy~\eqref{cond:ea4}.

Since standard enveloping actions are minimal, Theorem~\ref{thm:universal} makes their construction functorial.

\begin{corollary}\label{cor:functor}
Let $H$ be a Hopf algebra. Then there is a functor~$\mathcal G$ from the category of partial left $H$-module algebras in~$\CC$ to the category of non-unital global left $H$-module algebras in~$\CC$, given as follows.
\begin{enumerate}
\item For a partial left $H$-module algebra $(A,\gamma)$ in~$\CC$, with standard enveloping action $(B_\gamma,\triangleright_{B_\gamma},\theta_{0,\gamma})$, $\mathcal G(A,\gamma)=(B_\gamma,\triangleright_{B_\gamma})$.
\item For a morphism of partial $H$-module algebras $\alpha\colon(A_1,\gamma_1)\to(A_2,\gamma_2)$, $\mathcal G(\alpha)\colon B_{\gamma_1}\to B_{\gamma_2}$ is the unique morphism of $H$-modules such that $\mathcal G(\alpha)\circ\theta_{0,\gamma_1}=\theta_{0,\gamma_2}\circ\alpha$.
\end{enumerate}
Moreover, $\iota^{\delta_2}\circ\mathcal G(\alpha)=[\id_H,\alpha]\circ\iota^{\delta_1}$, where $\iota^{\delta_i}\colon B_{\gamma_i}\to[H,A_i]$ is the canonical monomorphism and $\delta_i$ is the morphism~$\delta$ of~\eqref{eq:gl} for $(A_i,\gamma_i)$.
\end{corollary}

\begin{proof}
By Proposition~\ref{prop:standard_minimal} the comparison morphism of each $B_\gamma$ is $\iota^\delta$, and $B_\gamma$ is minimal, so items~(i) and~(ii) of Theorem~\ref{thm:universal} give $\mathcal G(\alpha)$ and its multiplicativity, and \eqref{eq:up3} gives the identity with $[\id_H,\alpha]$. For a morphism of partial $H$-module algebras $\alpha'\colon(A_2,\gamma_2)\to(A_3,\gamma_3)$, the morphism $\id_{B_\gamma}$ has the two properties that characterize $\mathcal G(\id_A)$, and $\mathcal G(\alpha')\circ\mathcal G(\alpha)$ has those of $\mathcal G(\alpha'\circ\alpha)$: it commutes with the actions, and
\[
\mathcal G(\alpha')\circ\mathcal G(\alpha)\circ\theta_{0,\gamma_1}=\mathcal G(\alpha')\circ\theta_{0,\gamma_2}\circ\alpha=\theta_{0,\gamma_3}\circ\alpha'\circ\alpha.
\]
Uniqueness gives $\mathcal G(\id_A)=\id_{B_\gamma}$ and $\mathcal G(\alpha'\circ\alpha)=\mathcal G(\alpha')\circ\mathcal G(\alpha)$, so $\mathcal G$ is a functor.
\end{proof}

This result is the analogue of~\cite[Thm.~37 and Rem.~38]{AF25} for unital algebras, again without the further axiom on the partial actions.

We now show that the category of partial left $H$-module algebras and that of non-unital global left $H$-module algebras have finite products, and that $\mathcal G$ preserves them.

\begin{lemma}\label{lem:products}
Let $\CC$ be a braided monoidal category, and let $(A_k,\gamma_k)_{k\in K}$ be a family of partial left $H$-module algebras in~$\CC$ such that the objects~$A_k$ have a product~$A$ in~$\CC$, with projections~$p_k$, and let $m_A$, $u_A$ and~$\gamma$ be the unique morphisms with
\[
p_k\circ m_A=m_{A_k}\circ(p_k\ot p_k),\qquad p_k\circ u_A=u_{A_k}\qquad\text{and}\qquad p_k\circ\gamma=\gamma_k\circ(\id_H\ot p_k)
\]
for every~$k\in K$. Then $(A,\gamma)$, with the projections~$p_k$, is a product of the family $(A_k,\gamma_k)_{k\in K}$ in the category of partial left $H$-module algebras in~$\CC$. For a family of non-unital global left $H$-module algebras whose objects have a product in~$\CC$, the same construction without~$u_A$ gives their product.
\end{lemma}

\begin{proof}
Since a morphism into~$A$ is determined by its composites with the~$p_k$, the naturality of the braiding and the identities $p_k\circ u_A=u_{A_k}$ reduce each axiom of~\eqref{eq:alg} and of Definition~\ref{def:partial_act} for $(A,\gamma)$ to the same axiom for every $(A_k,\gamma_k)$. For the same reason, a morphism~$f$ into~$A$ is a morphism of partial $H$-module algebras if and only if every $p_k\circ f$ is one. So $(A,\gamma)$, with the~$p_k$, is a product; for $K=\varnothing$, a terminal object of~$\CC$ is a terminal object of the category. The same argument, without~$u_A$ and with the axioms of Definition~\ref{def:global_act}, gives the products of non-unital global left $H$-module algebras.
\end{proof}

For~$\mathcal G$, we return to the hypotheses of Theorem~\ref{thm:globalization}, that is, $H$ is a Hopf algebra in a braided monoidal category~$\CC$ that is abelian and left closed.

\begin{proposition}\label{prop:products}
The functor~$\mathcal G$ of standard enveloping actions preserves finite products.
\end{proposition}

\begin{proof}
Since $\CC$ is abelian, the product of two partial left $H$-module algebras $(A_1,\gamma_1)$ and $(A_2,\gamma_2)$ is the biproduct $A=A_1\oplus A_2$, with the structure of Lemma~\ref{lem:products}, and a zero object~$0$ is a terminal object of both categories. Let $\delta$, $\delta_1$ and~$\delta_2$ be the morphisms of~\eqref{eq:gl} for $(A,\gamma)$, $(A_1,\gamma_1)$ and $(A_2,\gamma_2)$, and let $\kappa\colon B_\gamma\to B_{\gamma_1}\oplus B_{\gamma_2}$ be the morphism with components $\mathcal G(p_1)$ and~$\mathcal G(p_2)$, a morphism of non-unital global $H$-module algebras into the product of $\mathcal G(A_1,\gamma_1)$ and $\mathcal G(A_2,\gamma_2)$. Since $[H,-]$ is a right adjoint, the morphism $\Lambda\colon[H,A]\to[H,A_1]\oplus[H,A_2]$ with components $[\id_H,p_1]$ and~$[\id_H,p_2]$ is an isomorphism, and $(\iota^{\delta_1}\oplus\iota^{\delta_2})\circ\kappa=\Lambda\circ\iota^\delta$ by Corollary~\ref{cor:functor}; so $\kappa$ is a monomorphism. Since $H\ot-$ is a left adjoint between additive categories, it is additive, so the morphism $\sigma\colon H\ot A\to(H\ot A_1)\oplus(H\ot A_2)$ with components $\id_H\ot p_1$ and~$\id_H\ot p_2$ is an isomorphism. By~\eqref{eq:e_delta}, $e^\delta=\triangleright_{B_\gamma}\circ(\id_H\ot\theta_{0,\gamma})$, and similarly for $\delta_1$ and~$\delta_2$; since $\mathcal G(p_k)\circ\triangleright_{B_\gamma}=\triangleright_{B_{\gamma_k}}\circ(\id_H\ot\mathcal G(p_k))$ and $\mathcal G(p_k)\circ\theta_{0,\gamma}=\theta_{0,\gamma_k}\circ p_k$ by~\eqref{eq:up1} and~\eqref{eq:up2}, the morphisms $\kappa\circ e^\delta$ and $(e^{\delta_1}\oplus e^{\delta_2})\circ\sigma$ have the same components $e^{\delta_k}\circ(\id_H\ot p_k)$. So $\kappa\circ e^\delta=(e^{\delta_1}\oplus e^{\delta_2})\circ\sigma$, a direct sum of epimorphisms composed with an isomorphism, is an epimorphism, and so is~$\kappa$. Since $\CC$ is abelian, $\kappa$ is an isomorphism, and its inverse is again a morphism of non-unital global $H$-module algebras. Finally, $\mathcal G(0)$ is a zero object, since its object is a subobject of $[H,0]$ by Lemma~\ref{lem:B_module_alg}, and $[H,0]$ is zero because $[H,-]$ is a right adjoint. So $\mathcal G$ preserves binary products and terminal objects, and hence all finite products.
\end{proof}

Countable products behave differently. The next example shows that, even under the hypotheses of Theorem~\ref{thm:globalization}, the two categories of Corollary~\ref{cor:functor} need not have them.

\begin{example}\label{ex:no_countable_products}
Let $\CC$ be the category of finite-dimensional vector spaces over~$\Q$, and let $H=\Q$ be the trivial Hopf algebra. If $P$ were a product of countably many copies of~$\Q$ in either category, the morphisms $\Q\times\Q\to P$ would correspond to the sequences of morphisms $\Q\times\Q\to\Q$. The sequences of the two projections $\Q\times\Q\to\Q$ already form an uncountable set, while $P$ is finite-dimensional over~$\Q$ and so receives only countably many linear maps from $\Q\times\Q$. Therefore neither category has a product of countably many copies of~$\Q$.
\end{example}

Where countable products do exist, $\mathcal G$ may still fail to preserve them, as we see in the following example.

\begin{example}\label{ex:countable_not_preserved}
Let $\CC=\Vec$, let $H=\kk G$ with $G$ an infinite group, and consider the partial action of~$H$ on~$\kk$ in which the neutral element of~$G$ acts as the identity and every other element of~$G$ acts as zero. Then $\mathcal G$ sends this partial action and the product $\kk^{\N}$ of countably many copies of it to the subspaces of finitely supported functions in $[H,\kk]=\kk^G$ and in $[H,\kk^{\N}]=(\kk^{\N})^G$. The canonical morphism from the second into the product of countably many copies of the first, which sends~$f$ to $(p_n\circ f)_n$, misses the sequence of the indicator functions of pairwise distinct elements $g_1,g_2,\dots$ of~$G$. Hence $\mathcal G$ does not preserve this countable product.
\end{example}

Finally, we also note that minimality cannot be dropped from Theorem~\ref{thm:uniqueness}(iii). We recall an example of~\cite{AB10}, with two enveloping actions for one partial action that are not isomorphic.

\begin{example}\label{ex:sweedler}
Let $\kk$ be a field of characteristic other than~$2$, let $\CC=\Vec$ and let $H_4$ be Sweedler's Hopf algebra, with basis $1,g,x,xg$ and
\begin{gather*}
g^2=1,\qquad x^2=0,\qquad xg=-gx,\\
\Delta(g)=g\ot g,\qquad \Delta(x)=x\ot1+g\ot x,\qquad \varepsilon(g)=1,\qquad \varepsilon(x)=0,\\
S(g)=g,\qquad S(x)=xg.
\end{gather*}
Let $e_1=(1+g)/2$, $e_2=(1-g)/2$, $h_1=xe_1$ and $h_2=xe_2$, let $H_4$ act on itself by the adjoint action, and let $\overline B=H_4/\langle h_2\rangle$, as in~\cite{AB10}. Let $A=\kk\bar e_1$, $B'=\kk\bar e_1\oplus\kk\bar h_1$, a non-unital $H_4$-module subalgebra of $\overline B$ isomorphic to $\left[\begin{smallmatrix}\kk&0\\\kk&0\end{smallmatrix}\right]$, and $\iota\colon A\to B'$ the inclusion. Then:
\begin{enumerate}
\item $(B',\triangleright',\iota)$ is an enveloping action for $(A,\gamma)$, where $\gamma(h\ot\bar e_1)=\bar e_1(h\triangleright'\bar e_1)=\varepsilon(h)\bar e_1$: the image $\iota(A)$ is a unital right ideal of~$B'$, since $\bar e_1\bar h_1=0$, and $H_4\triangleright'\iota(A)=B'$, since $h_1\triangleright'\bar e_1=\bar h_1$; the action $\gamma$ is global, so it satisfies \eqref{eq:pa1} to~\eqref{eq:pa3} by Proposition~\ref{prop:partialization}.
\item $(A,\cdot,\id_A)$, with $h\cdot\bar e_1=\varepsilon(h)\bar e_1$, is an enveloping action for $(A,\gamma)$ too.
\item $\Phi_{B'}(\bar h_1)=0$, so $(B',\triangleright',\iota)$ is not minimal, and $M=\kk\bar h_1$ is an $H_4$-submodule with $\bar e_1M=0$; $\Phi_A$ is injective, so $(A,\cdot,\id_A)$ is minimal.
\item The two enveloping actions are not isomorphic, since $\dim B'=2$ and $\dim A=1$; the morphism $F$ of Theorem~\ref{thm:universal} with $\alpha=\id_A$, into $(A,\cdot,\id_A)$, is $\bar e_1\mapsto\bar e_1$, $\bar h_1\mapsto0$, and there is no morphism of enveloping actions from $(A,\cdot,\id_A)$ to $(B',\triangleright',\iota)$, since it would be~$\iota$, and $h_1\triangleright'\iota(\bar e_1)=\bar h_1\neq0=\iota(h_1\cdot\bar e_1)$.
\item $\iota(A)$ is not a left ideal of $B'$, since $\bar h_1\bar e_1=\bar h_1$.
\end{enumerate}
Hence the uniqueness up to isomorphism of Theorem~\ref{thm:uniqueness}(iii) fails without minimality.
\end{example}

\subsection{Symmetric partial actions}\label{subsec:two_sided}

Finally, we characterize when the image of an enveloping action is a two-sided ideal, and we relate this property to symmetric partial actions. A morphism $z\colon\unit\to R$ into a non-unital algebra~$R$ in~$\CC$ is \emph{central} in~$R$ if $m_R\circ(z\ot\id_R)=m_R\circ(\id_R\ot z)$.

\begin{lemma}\label{lem:central_unit}
Let $\CC$ be a monoidal category, let $A$ be a unital algebra and $R$ a non-unital algebra in~$\CC$, and let $j\colon A\to R$ be a monomorphism and $\rho\colon A\ot R\to A$ a morphism satisfying
\begin{gather}
m_R\circ(j\ot j)=j\circ m_A,\label{eq:central_mult}\\*
m_R\circ(j\ot\id_R)=j\circ\rho.\label{eq:central_rho}
\end{gather}
Then $(A,j)$ is a two-sided ideal of~$R$ if and only if $j\circ u_A$ is central in~$R$. In that case, 
\[
\lambda:=\rho\circ(u_A\ot(m_R\circ(\id_R\ot j))) : R \otimes A \to A
\]
is the unique morphism such that $m_R\circ(\id_R\ot j)=j\circ\lambda$.
\end{lemma}
\begin{proof}
Note that~\eqref{eq:central_rho} is~\eqref{eq:ri1} for~$(A,j,\rho)$. We draw $j$, $\rho$, its mirror image~$\lambda$ and $j\circ u_A$ as follows:
\[
j=\diag[scale=0.85]{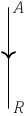},\qquad \rho=\diag[scale=0.85]{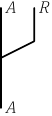},\qquad \lambda=\diag[scale=0.85]{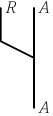},\qquad j\circ u_A=\diag[scale=0.85]{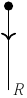}.
\]
Suppose first that $(A,j)$ is a two-sided ideal, with a left action~$\lambda$; its right action is~$\rho$, since $j$ is a monomorphism. We have:
\begin{align*}
&m_R\circ(\id_R\ot(j\circ u_A))\\*
&\quad=\; \diag[scale=0.85]{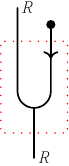}
\;\overset{\eqref{eq:li1}}{=}\; \diag[scale=0.85]{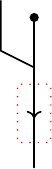}
\;\overset{\substack{\eqref{eq:alg}\\\eqref{eq:central_mult}}}{=}\; \diag[scale=0.85]{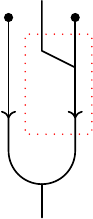}
\;\overset{\eqref{eq:li1}}{=}\; \diag[scale=0.85]{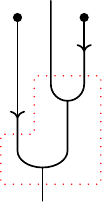}\displaybreak[0]\\[2ex]
&\quad\overset{\eqref{eq:alg}}{=}\; \diag[scale=0.85]{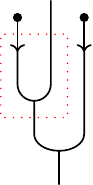}
\;\overset{\eqref{eq:central_rho}}{=}\; \diag[scale=0.85]{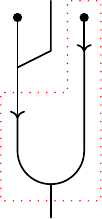}
\;\overset{\substack{\eqref{eq:central_mult}\\\eqref{eq:alg}}}{=}\; \diag[scale=0.85]{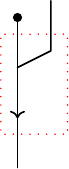}
\;\overset{\eqref{eq:central_rho}}{=}\; \diag[scale=0.85]{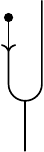}
\;=\; m_R\circ((j\circ u_A)\ot\id_R).
\end{align*}
Conversely, let $j\circ u_A$ be central, and let $\lambda$ be as stated. In the chain below, the step tagged \emph{central} uses the centrality of~$j\circ u_A$:
\begin{align*}
&j\circ\lambda\\*
&\quad\overset{\text{def. }\lambda}{=}\; \diag[scale=0.85]{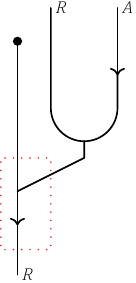}
\;\overset{\eqref{eq:central_rho}}{=}\; \diag[scale=0.85]{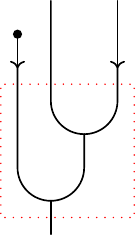}
\;\overset{\eqref{eq:alg}}{=}\; \diag[scale=0.85]{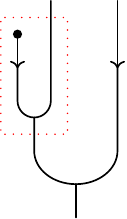}\displaybreak[0]\\[2ex]
&\quad\overset{\text{central}}{=}\; \diag[scale=0.85]{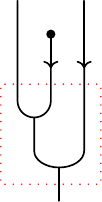}
\;\overset{\eqref{eq:alg}}{=}\; \diag[scale=0.85]{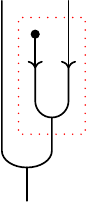}
\;\overset{\substack{\eqref{eq:central_mult}\\\eqref{eq:alg}}}{=}\; \diag[scale=0.85]{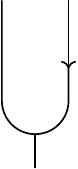}
\;=\; m_R\circ(\id_R\ot j),
\end{align*}
which is~\eqref{eq:li1}. Then~\eqref{eq:li2} follows from~\eqref{eq:li1}, the associativity of~$m_R$ and the cancellation of the monomorphism~$j$, by the mirror image of the first chain of the proof of Lemma~\ref{lem:ideal1}, and~\eqref{eq:ri2} follows from~\eqref{eq:ri1}, here~\eqref{eq:central_rho}, by that chain itself, which uses only~\eqref{eq:ri1}, the associativity of~$m_R$ and the cancellation of~$j$. So $\rho$ and $\lambda$ make $(A,j)$ a right and a left ideal of~$R$, and $\lambda$ is unique because $j$ is a monomorphism.
\end{proof}

Recall that $\CC$ denotes a braided monoidal category and $H$ a bialgebra in~$\CC$.

\begin{definition}[Symmetric partial actions]\label{def:symmetric}
A partial (left) $H$-module algebra $(A,\gamma)$ in~$\CC$ is \emph{symmetric} if
\begin{equation}\label{eq:pa4}\tag{PA4}
	\gamma \circ (\id_H \ot \gamma)
	= m_A \circ (\gamma \ot \gamma) \circ (m_H \ot \id_{A \ot H \ot A}) \circ (\id_H \ot c_{H, H \ot A} \ot \id_A) \circ (\Delta_H \ot \id_{H \ot A} \ot u_A).
\end{equation}
In this case, we also say that $\gamma$ is a \emph{symmetric partial action}.
\end{definition}

Condition~\eqref{eq:pa4} is drawn as
\[
\diag{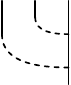}
\; = \;
\diag[scale=0.85]{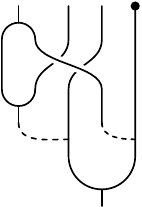}
\quad.
\]
This condition generalizes the symmetric partial actions of~\cite{AB09} on unital algebras over a field, which~\cite[Def.~1]{AF25} calls symmetrical and extends to algebras that need not be unital. Clearly, none of the results above assumes~\eqref{eq:pa4}. In contrast, \cite[Thms.~35 and~37]{AF25}, whose unital case Theorem~\ref{thm:universal} and Corollary~\ref{cor:functor} extend, assume symmetric partial actions.

\begin{lemma}\label{lem:pa4_conv}
Let $\CC$ be left closed, let $A$ be an algebra in~$\CC$, and let $\gamma\colon H\ot A\to A$ be a morphism in~$\CC$. Let $\theta\colon A\to[H,A]$ be the transpose of~$\gamma$, and let $\delta:=\triangleright\circ(\id_H\ot\theta)$, with $\triangleright$ the canonical global $H$-action on~$[H,A]$. Then $\gamma$ satisfies~\eqref{eq:pa4} if and only if
\[
m_{[H,A]}\circ\bigl(\delta\ot(\theta\circ u_A)\bigr)=\theta\circ\gamma.
\]
\end{lemma}
\begin{proof}
The uncurried form of the left side is the right side of~\eqref{eq:pa4}. In the chain below, the first diagram is $\eval_{H,A}\circ\bigl(\id_H\ot(m_{[H,A]}\circ(\delta\ot(\theta\circ u_A)))\bigr)$ and the last diagram is the right side of~\eqref{eq:pa4}:
\begingroup\predisplaypenalty=0
\begin{align*}
&\diag[scale=0.85]{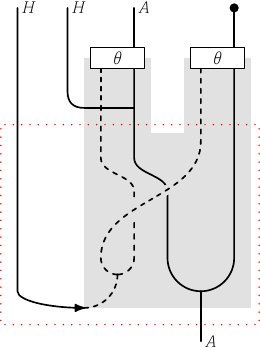}
\;\overset{\eqref{eq:conv3}}{=}\; \diag[scale=0.85]{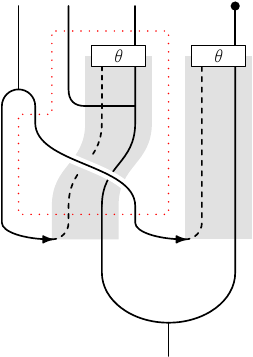}\displaybreak[0]\\[2ex]
&\quad\overset{\substack{\eqref{eq:nat_braid}\\\eqref{eq:braid1}}}{=}\; \diag[scale=0.85]{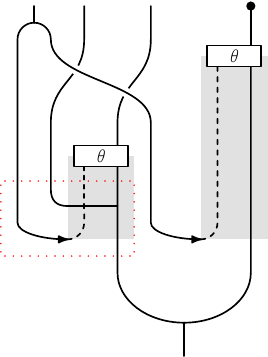}
\;\overset{\eqref{eq:conv_act2}}{=}\; \diag[scale=0.85]{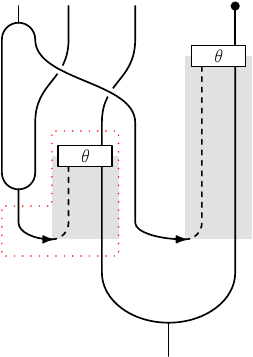}\displaybreak[0]\\[2ex]
&\quad\overset{\eqref{eq:curry}}{=}\; \diag[scale=0.85]{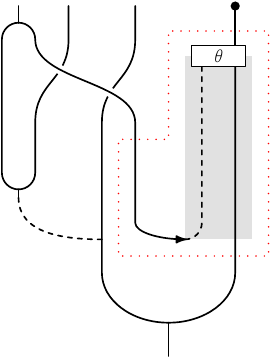}
\;\overset{\eqref{eq:curry}}{=}\; \diag[scale=0.85]{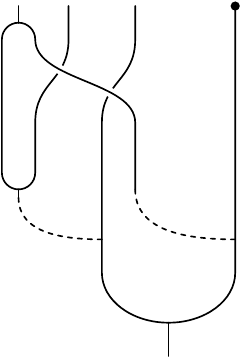}\;.
\end{align*}
\endgroup
The uncurried form of the right side is $\eval_{H,A}\circ(\id_H\ot(\theta\circ\gamma))=\gamma\circ(\id_H\ot\gamma)$, by~\eqref{eq:curry}. By the uniqueness of currying, the two sides are equal if and only if~\eqref{eq:pa4} holds.
\end{proof}

The image of a dilation is a two-sided ideal only for a symmetric partial action, and, when $\CC$ is left closed, the converse holds for a minimal enveloping action, as the next result shows.

\needspace{5\baselineskip}
\begin{proposition}\label{prop:two_sided}
Let $(A,\gamma)$ be a partial left $H$-module algebra in~$\CC$.
\begin{enumerate}
\item Let $(B',\triangleright',\theta')$ be a dilation of $(A,\gamma)$. If $\Img(\theta')$ is a two-sided ideal of~$B'$, then $\theta'\circ u_A$ is central in~$B'$,
\begin{equation}\label{eq:env_central}
\theta'\circ\gamma=m_{B'}\circ\bigl((\triangleright'\circ(\id_H\ot\theta'))\ot(\theta'\circ u_A)\bigr),
\end{equation}
and $\gamma$ is symmetric.
\item Let $\CC$ be left closed, and let $(B',\triangleright',\theta')$ be a minimal enveloping action for $(A,\gamma)$. If $\gamma$ is symmetric, then $\theta'\circ u_A$ is central in~$B'$, and $\Img(\theta')$ is a two-sided ideal of~$B'$.
\end{enumerate}
In particular, if $H$ is a Hopf algebra and $\CC$ is abelian and left closed, and $(B,\triangleright_B,\theta_0)$ is the standard enveloping action for $(A,\gamma)$, then $\Img(\theta_0)$ is a two-sided ideal of~$B$ if and only if $\gamma$ is symmetric.
\end{proposition}
\begin{proof}
(i) By Remark~\ref{rem:triple}, the morphism $\rho'$ of~\eqref{cond:ea2} satisfies~\eqref{eq:ri1} with~$\theta'$, and $\theta'$ is a multiplicative monomorphism by~\eqref{cond:ea1}. So Lemma~\ref{lem:central_unit}, for $R=B'$ and $j=\theta'$, shows that $\theta'\circ u_A$ is central in~$B'$. Then~\eqref{eq:env_central} follows from~\eqref{eq:env_identity} and this centrality:
\begin{align*}
\theta'\circ\gamma&\overset{\eqref{eq:env_identity}}{=}m_{B'}\circ\bigl((\theta'\circ u_A)\ot(\triangleright'\circ(\id_H\ot\theta'))\bigr)\\
&=m_{B'}\circ\bigl((\triangleright'\circ(\id_H\ot\theta'))\ot(\theta'\circ u_A)\bigr).
\end{align*}
We draw $\theta'$ and $\theta'\circ u_A$ as follows:
\[
\theta'=\diag[scale=0.85]{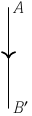},\qquad \theta'\circ u_A=\diag[scale=0.85]{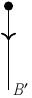}.
\]
We have:
\begin{align*}
&\theta'\circ\gamma\circ(\id_H\ot\gamma)\\*
&\quad=\; \diag[scale=0.85]{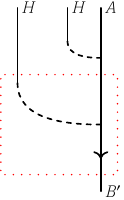}
\;\overset{\eqref{eq:env_identity}}{=}\; \diag[scale=0.85]{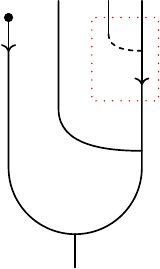}
\;\overset{\eqref{eq:env_central}}{=}\; \diag[scale=0.85]{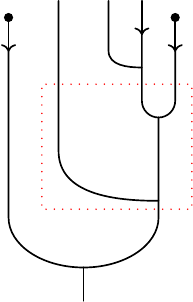}\displaybreak[0]\\[2ex]
&\quad\overset{\eqref{eq:ga1}}{=}\; \diag[scale=0.85]{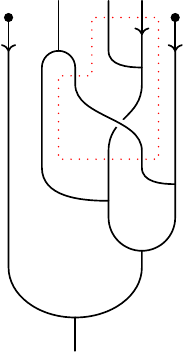}
\;\overset{\substack{\eqref{eq:nat_braid}\\\eqref{eq:braid1}}}{=}\; \diag[scale=0.85]{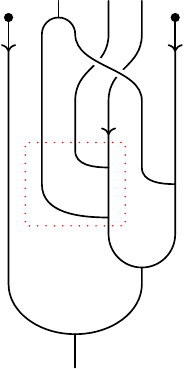}
\;\overset{\eqref{eq:lm}}{=}\; \diag[scale=0.85]{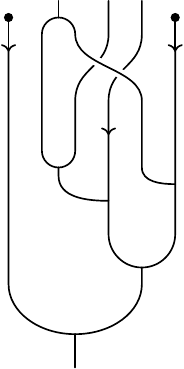}\;.
\end{align*}
The second chain starts with $\theta'$ composed with the right side of~\eqref{eq:pa4}. In it, the steps tagged~\eqref{cond:ea1} use the multiplicativity of~$\theta'$, and the step tagged \emph{central} uses the centrality of~$\theta'\circ u_A$:
\begingroup\predisplaypenalty=0
\begin{align*}
&\theta'\circ m_A\circ(\gamma\ot\gamma)\circ(m_H\ot\id_{A\ot H\ot A})\circ(\id_H\ot c_{H,H\ot A}\ot\id_A)\circ(\Delta_H\ot\id_{H\ot A}\ot u_A)\\*
&=\; \diag[scale=0.85]{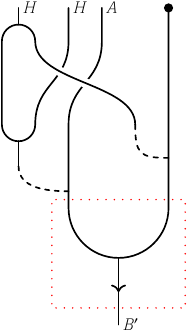}
\;\overset{\eqref{cond:ea1}}{=}\; \diag[scale=0.85]{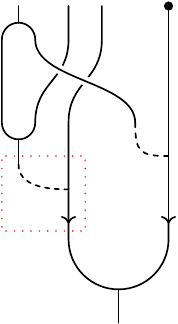}
\;\overset{\eqref{eq:env_central}}{=}\; \diag[scale=0.85]{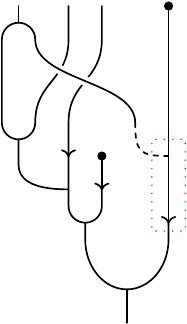}\displaybreak[0]\\[2ex]
&\overset{\eqref{eq:env_identity}}{=}\; \diag[scale=0.85]{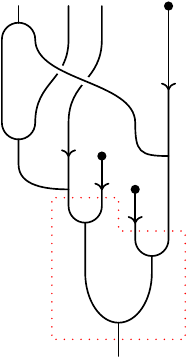}
\;\overset{\eqref{eq:alg}}{=}\; \diag[scale=0.85]{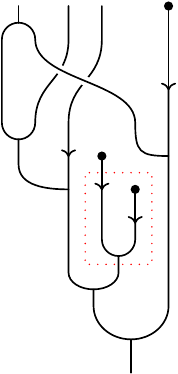}
\;\overset{\substack{\eqref{cond:ea1}\\\eqref{eq:alg}}}{=}\; \diag[scale=0.85]{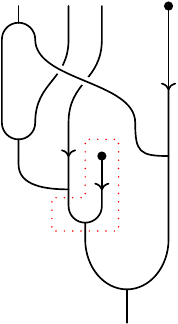}\displaybreak[0]\\[2ex]
&\overset{\text{central}}{=}\; \diag[scale=0.85]{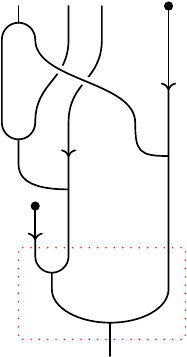}
\;\overset{\eqref{eq:alg}}{=}\; \diag[scale=0.85]{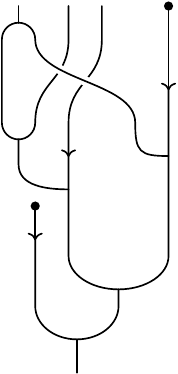}\;.
\end{align*}
\endgroup
The last diagrams of the two chains draw, each in the frame of its chain, the same composite
\begin{align*}
&m_{B'}\circ\bigl((\theta'\circ u_A)\ot(m_{B'}\circ((\triangleright'\circ(m_H\ot\theta'))\ot(\triangleright'\circ(\id_H\ot(\theta'\circ u_A)))))\bigr)\\
&\qquad\circ(\id_H\ot c_{H,H\ot A})\circ(\Delta_H\ot\id_{H\ot A}).
\end{align*}
So $\theta'\circ\gamma\circ(\id_H\ot\gamma)$ equals $\theta'$ composed with the right side of~\eqref{eq:pa4}, and, since $\theta'$ is a monomorphism, $\gamma$ satisfies~\eqref{eq:pa4}, that is, $\gamma$ is symmetric.

(ii) By~\eqref{cond:ea4}, the morphism~$\delta'$ is an epimorphism. Let $\Phi_{B'}$ be the comparison morphism of Lemma~\ref{lem:comparison}, a monomorphism by minimality and Lemma~\ref{lem:comparison}(iv). Let $\theta$ be the transpose of~$\gamma$ and $\delta=\triangleright\circ(\id_H\ot\theta)$, as in Lemma~\ref{lem:pa4_conv}. By~\eqref{cond:ea3}, $\gamma^{\theta'}=\gamma$, so $\Phi_{B'}\circ\theta'=\theta$ by Lemma~\ref{lem:comparison}(iii). By Lemma~\ref{lem:comparison}(i), (ii) and~(iii) and Lemma~\ref{lem:pa4_conv},
\[
\Phi_{B'}\circ m_{B'}\circ\bigl(\delta'\ot(\theta'\circ u_A)\bigr)=m_{[H,A]}\circ\bigl(\delta\ot(\theta\circ u_A)\bigr)=\theta\circ\gamma,
\]
and by~\eqref{eq:env_identity} and Lemma~\ref{lem:comparison}(iii),
\[
\Phi_{B'}\circ m_{B'}\circ((\theta'\circ u_A)\ot\delta')=\Phi_{B'}\circ\theta'\circ\gamma=\theta\circ\gamma.
\]
Canceling the monomorphism~$\Phi_{B'}$ and then the epimorphism~$\delta'$ gives
\[
m_{B'}\circ(\id_{B'}\ot(\theta'\circ u_A))=m_{B'}\circ((\theta'\circ u_A)\ot\id_{B'}).
\]
So $\theta'\circ u_A$ is central, and $\Img(\theta')$ is a two-sided ideal of~$B'$ by Lemma~\ref{lem:central_unit}.

The last assertion follows from~(i), (ii) and Proposition~\ref{prop:standard_minimal}.
\end{proof}

Over a field, Proposition~\ref{prop:two_sided} for the standard enveloping action is~\cite[Prop.~4]{AB10} and, for a unital~$A$, \cite[Lemma~32]{AF25}; the centrality of $\theta'(1_A)$ for a two-sided ideal is the argument after~\cite[Thm.~5.9]{BHV27}. Part~(i) needs neither~\eqref{cond:ea4} nor a closed structure, but part~(ii) needs minimality: the partial action of Example~\ref{ex:sweedler} is symmetric, since both sides of~\eqref{eq:pa4} send $h\ot k\ot\bar e_1$ to $\varepsilon(h)\varepsilon(k)\bar e_1$, but, by item~(v) there, the image of~$A$ is not a left ideal of~$B'$.

The next example gives a partial action that is not symmetric: its minimal enveloping action has a unit, and in no enveloping action is its image a two-sided ideal.

\begin{example}\label{ex:not_symmetric}
Let $\CC=\Vec$, and let $H=\kk[\Z/3\Z]$, the generator~$r$ of~$\Z/3\Z$, the global $H$-module algebra $(B',\triangleright')$ with $B'=T_2(\kk)^3$, $f=(1,f_1,f_2)$ and the partial action $h\cdot a=f(h\triangleright'a)$ of~$H$ on $A=fB'$ be as in Example~\ref{ex:induced}. This partial action does not satisfy~\eqref{eq:pa4}, which for $g,h\in\Z/3\Z$ reads $g\cdot(h\cdot a)=(gh\cdot a)(g\cdot1_A)$: it fails at $a=(E_{12},0,0)$, since $r^2\cdot a=(0,0,f_2E_{12})=0$, so $r\cdot(r^2\cdot a)=0$, while $(r^3\cdot a)(r\cdot1_A)=(E_{12}f_2,0,0)=a$. The inclusion~$\iota$ of~$A$ makes $(B',\triangleright',\iota)$ an enveloping action for $(A,\cdot)$: \eqref{cond:ea1} to~\eqref{cond:ea3} hold by construction, and~\eqref{cond:ea4} holds since the images of $T_2(\kk)\times0\times0\subseteq A$ under $1$, $r$ and~$r^2$ span~$B'$. It is minimal, by Proposition~\ref{prop:minimal_forms}: the elements of an $H$-submodule~$M$ of~$B'$ with $fM=0$ have first coordinate~$0$, since the first coordinate of~$f$ is~$1$, and $r$ permutes the coordinates, so $M=0$. By Corollary~\ref{cor:minimal_unique}, it is the standard enveloping action, up to a unique isomorphism, and its algebra has a unit. As Proposition~\ref{prop:two_sided}(i) predicts, since \eqref{eq:pa4} fails, the image of~$A$ is a two-sided ideal in no enveloping action for $(A,\cdot)$; here $(0,E_{12},0)f=(0,E_{12},0)\notin A$, and $f$ is not central in~$B'$, since $f(0,E_{12},0)=0$.
\end{example}

\section{Examples and applications}\label{sec:examples}

In this section we apply the results of Section~\ref{sec:glob_act} in categories of vector spaces, of graded vector spaces and of abelian groups, and we show by examples what their hypotheses do. Over a field, the results recover the globalization theory of~\cite{AB10}, which extends that of~\cite[Thm.~4.5]{DE05} for partial actions of groups with unital ideals. For unital algebras, they also extend the universal property and the functoriality of~\cite[Thms.~35 and~37]{AF25} to partial actions that need not be symmetric.

\subsection{Vector spaces}\label{subsec:vec}
Take $\CC = \Vec$, the category of $\kk$-vector spaces over a fixed field $\kk$. Then $\Vec$, braided by the flip, is a braided monoidal category that is abelian and left closed, so the hypotheses of Theorem~\ref{thm:globalization} on~$\CC$ are satisfied; moreover, $\Vec$ is symmetric. A Hopf algebra in $\Vec$ is an ordinary $\kk$-Hopf algebra, and an algebra in $\Vec$ is an ordinary unital associative $\kk$-algebra. For any algebra $A$ and coalgebra $C$, the internal Hom $[C,A]$ is the $\kk$-vector space $\Hom_\kk(C,A)$, and the convolution algebra of Lemma~\ref{lem:conv_alg} is the classical convolution algebra on $\Hom_\kk(C,A)$.

In this setting, Definition~\ref{def:partial_act} of a partial $H$-module algebra reduces to the notion of~\cite[Prop.~4.5]{CJ08}, which~\cite[Def.~1]{AB09} states for a Hopf algebra, and, for a Hopf algebra with bijective antipode and a symmetric partial action, the standard enveloping action is also the standard dilation of the underlying partial module, by~\cite[Prop.~5.4]{ABV19}. For every Hopf algebra~$H$, Theorem~\ref{thm:globalization} and Corollary~\ref{cor:minimal_unique} recover the globalization theorem of~\cite[Thms.~1, 2 and~3]{AB10}, and, by Proposition~\ref{prop:minimal_forms}, the minimality of Definition~\ref{def:minimal} is that of~\cite[Def.~4]{AB10}.

\subsection{Graded vector spaces}\label{subsec:vecg}
The graded vector spaces of an abelian group carry a braiding for each bicharacter of the group, and the results hold for all of them, also when the braiding is not symmetric.

Let $G$ be a group, with neutral element~$e$, and let $\mathrm{Vec}_G$ denote the category of $G$-graded $\kk$-vector spaces and linear maps that preserve the grading, with
\[
(V\ot W)_g=\bigoplus_{hk=g}V_h\ot W_k,
\]
the unit object $\kk$ in degree~$e$ and the trivial associativity constraint. Then $\mathrm{Vec}_G$ is an abelian monoidal category that is left closed, with left internal Hom
\[
[V,W] = \bigoplus_{g \in G} [V,W]_g, \qquad [V,W]_g := \{\, f \in \Hom_\kk(V,W) \mid f(V_h) \subseteq W_{hg} \text{ for all } h \in G \,\}.
\]
When $G$ is finite, when $V$ is finite-dimensional, or when $V$ and $W$ both have finitely supported gradings, this direct sum coincides with $\Hom_\kk(V,W)$. In general it is the subspace of $\Hom_\kk(V,W)$ spanned by the homogeneous maps, and the inclusion can be proper. The category $\mathrm{Vec}_G$ admits a braiding only when $G$ is abelian, since a braiding gives an isomorphism from the one-dimensional object of degree~$gh$ to that of degree~$hg$. For $G$ abelian, every bicharacter $\beta\colon G\times G\to\kk^\times$ gives a braiding
\[
c^\beta_{V,W}(v\ot w)=\beta(g,h)\,w\ot v,
\]
for $v\in V_g$ and $w\in W_h$, which is the flip for $\beta=1$ and is symmetric if and only if $\beta(g,h)\beta(h,g)=1$ for all $g,h\in G$, since $c^\beta_{W,V}c^\beta_{V,W}$ acts on $V_g\ot W_h$ by $\beta(g,h)\beta(h,g)$ (cf.~\cite[Exs.~2.3.6, 8.2.1 and~8.3.22, and Def.~8.1.12]{EGNO15}). With any of these braidings, Theorem~\ref{thm:globalization} and Corollary~\ref{cor:minimal_unique} apply, since neither assumes the braiding to be symmetric.

For $G$ abelian, a Hopf algebra in $\mathrm{Vec}_G$ with the flip is a $G$-graded Hopf $\kk$-algebra, and an algebra in $\mathrm{Vec}_G$ is a $G$-graded $\kk$-algebra. In particular, Definition~\ref{def:partial_act} specializes to the notion of a partial action of a $G$-graded Hopf algebra on a $G$-graded algebra in which every structural map respects the grading. These partial actions differ from the partial $G$-gradings of~\cite[\S6]{ABV15}: for a finite group~$G$ whose order is invertible in~$\kk$, those are the symmetric partial actions of the Hopf algebra $\kk^G$ on an algebra in $\Vec$, whereas here the grading belongs to the category and $H$ is any Hopf algebra in $\mathrm{Vec}_G$ with the flip. For a finite group~$G$, every partial action of~$\kk^G$ on an algebra in~$\Vec$, in particular every partial $G$-grading of that paper, falls under the case of vector spaces: by Theorem~\ref{thm:globalization} and Corollary~\ref{cor:minimal_unique}, it has a minimal enveloping action, unique up to a unique isomorphism, whatever the characteristic of~$\kk$ and whether or not it satisfies~\eqref{eq:pa4}.

\subsection{Super vector spaces}\label{subsec:super}
Super vector spaces, with the Koszul braiding, also satisfy the hypotheses of Theorem~\ref{thm:globalization}, and an enveloping action can have no unit, already for even objects.

Let $\kk$ be a field of characteristic other than~$2$, and let $\mathrm{sVec}$ be the category of $\Z/2\Z$-graded $\kk$-vector spaces, with the monoidal structure of graded vector spaces and the Koszul braiding
\[
c_{V,W}(v\ot w)=(-1)^{|v||w|}\,w\ot v,
\]
for homogeneous $v$ and~$w$ of degrees $|v|$ and~$|w|$ (cf.~\cite[Ex.~8.2.2]{EGNO15}); in characteristic~$2$ this braiding would be the flip. As a monoidal category, $\mathrm{sVec}$ is abelian and left closed, with $[V,W]=\Hom_\kk(V,W)$, graded by the degree of maps. An algebra in $\mathrm{sVec}$ is a superalgebra, and a Hopf algebra in $\mathrm{sVec}$ is a Hopf superalgebra, whose comultiplication is multiplicative for the Koszul-signed product on $H\ot H$. By Theorem~\ref{thm:globalization}, every partial action of a Hopf superalgebra~$H$ on a superalgebra~$A$ has an enveloping action, the standard one $(B,\triangleright_B,\theta_0)$, in which $(B,\triangleright_B)$ is a non-unital global $H$-module algebra in $\mathrm{sVec}$. This~$B$ need not have a unit, already for an even~$H$ and an even~$A$. Let $G$ be an infinite group, let $H=\kk G$ and $A=\kk$, both even, so that the Koszul braiding of these objects is the flip, and let the neutral element~$e$ of~$G$ act on~$\kk$ as the identity and every other element of~$G$ act as zero. The transpose of this partial action sends $1$ to the indicator function $1_{\{e\}}\in[H,A]=\kk^G$, and $g\triangleright1_{\{e\}}=1_{\{g^{-1}\}}$ by~\eqref{eq:conv_act2}, so $B$ is the non-unital algebra of finitely supported functions on~$G$, whose product, that of~$[H,A]$, is pointwise; it has no unit. No enveloping action for this partial action has a unit either: by Corollary~\ref{cor:minimal_unique}, each maps onto $(B,\triangleright_B,\theta_0)$ by a multiplicative epimorphism, which is surjective and would send a unit to a unit of~$B$.

\subsection{Anyonic vector spaces}\label{subsec:anyonic}
The Koszul braiding has a $\Z/n\Z$-graded analogue. Let $n>2$ and let $q\in\kk$ be a primitive $n$-th root of unity, so that $n$ is invertible in~$\kk$. The category~$\mathcal C_n$ of anyonic vector spaces, the $\Z/n\Z$-graded vector spaces with the braiding
\[
c_{V,W}(v\ot w)=q^{|v||w|}\,w\ot v,
\]
for homogeneous $v$ and~$w$, is abelian and left closed, and its braiding is not symmetric. It is the category of modules over the group algebra of $\Z/n\Z=\langle g\rangle$ with the quasitriangular structure
\[
\frac1n\sum_{a,b=0}^{n-1}q^{-ab}g^a\ot g^b,
\]
in which $v$ has degree~$a$ if $gv=q^av$, as in~\cite[Ex.~9.2.5]{Maj95} for $\kk=\C$, and, with the coaction $v\mapsto g^{|v|}\ot v$, a full braided subcategory of the Yetter--Drinfeld modules over this group algebra, by a direct check (cf.~\cite[Ex.~8.5.6 and Prop.~8.6.1]{EGNO15} for finite-dimensional objects over an algebraically closed field). So Theorem~\ref{thm:globalization} applies to the anyonic line $U_n(1)$, the Hopf algebra in~$\mathcal C_n$ generated by a primitive element~$x$ of degree~$1$ with $x^n=0$, as in~\cite[Ex.~10.1.7]{Maj95} for $\kk=\C$. But every partial action~$\gamma$ of a bialgebra~$H$ in~$\mathcal C_n$ that is generated as an algebra by primitive elements, on an algebra~$A$ in~$\mathcal C_n$, is global. Indeed, write $h\cdot a=\gamma(h\ot a)$; for a primitive~$x$, \eqref{eq:pa2} at $x\ot1_A\ot1_A$ gives $x\cdot1_A=2\,(x\cdot1_A)$, since $1_A$ has degree~$0$, so $x\cdot1_A=0$, and then \eqref{eq:pa3} gives $x\cdot(k\cdot a)=(xk)\cdot a$; so the elements~$h$ with $h\cdot1_A=\varepsilon(h)1_A$ and $h\cdot(k\cdot a)=(hk)\cdot a$ for all $k$ and~$a$, which form a subalgebra, are all of~$H$, and $\gamma$ is global by~\eqref{eq:pa1} and~\eqref{eq:pa2}. This is the argument of~\cite[Prop.~4.10]{CJ08} for the enveloping algebra of a Lie algebra; it applies verbatim to Yetter--Drinfeld modules, so the Nichols algebras, which are generated by primitive elements, have only global partial actions. By contrast, a transmutation of a group algebra has a partial action that is not global and whose axioms depend on the braiding.

Let $\kk$ contain a primitive cube root of unity~$\omega$, and let $\mathcal C_3$ be the category $\mathcal C_n$ for $n=3$ and $q=\omega$. Let $G=A_4$ be the alternating group on $\{0,1,2,3\}$, with permutations composed from right to left, and $g=(0\,1\,2)$; grade $\kk G$ by $|b|=a$ if $gbg^{-1}=\omega^ab$, and let $\pi_a$ be the projection onto the degree~$a$. Majid's transmutation~\cite[p.~536]{Maj95}, stated there for $\kk=\C$, gives a Hopf algebra~$H$ in~$\mathcal C_3$ with the algebra and the counit of~$\kk G$, the comultiplication and the antipode
\[
\Delta_H(\sigma)=\sum_{a=0}^{2}\sigma g^{-a}\ot\pi_a(\sigma),\qquad S_H(\pi_a(\sigma))=g^a\pi_a(\sigma^{-1}),
\]
for $\sigma\in G$; these are Majid's formulas~(9.43) for the quasitriangular group algebra of~$\langle g\rangle$, and the axioms follow directly from
\[
\pi_a(b)=\frac13\sum_{k=0}^{2}\omega^{-ak}g^kbg^{-k}\quad\text{and}\quad g^{-a}b=\omega^{-a|b|}\,bg^{-a},
\]
for homogeneous~$b$, over any field that contains~$\omega$. The algebra $B'=\kk^G$ of functions on~$G$, with the basis of the indicator functions~$e_x$ of the points, the action $\sigma\triangleright'e_x=e_{\sigma x}$ and the grading $|f|=a$ if $g\triangleright'f=\omega^af$, is a global $H$-module algebra in~$\mathcal C_3$: its product, its unit and the action have degree~$0$, \eqref{eq:ga2} holds, and, for $\sigma\in G$ and a homogeneous~$f$, since $g^{-a}\triangleright'f=\omega^{-a|f|}f$ and $\sum_a\pi_a(\sigma)=\sigma$, the right side of~\eqref{eq:ga1} at $\sigma\ot f\ot f'$ is
\[
\sum_a\omega^{a|f|}(\sigma g^{-a}\triangleright'f)(\pi_a(\sigma)\triangleright'f')=(\sigma\triangleright'f)(\sigma\triangleright'f')=\sigma\triangleright'(ff').
\]

Let $t=(0\,1)(2\,3)$ and $X=\langle g\rangle\cup\langle g\rangle t$. Since $gX=X$, the indicator function~$1_X$ of~$X$ is a central idempotent of degree~$0$, so, by Proposition~\ref{prop:partialization},
\[
\gamma(h\ot f)=1_X(h\triangleright'f)
\]
is a partial action of~$H$ on the algebra $A=1_XB'$ of the functions supported in~$X$. The triple $(B',\triangleright',\iota)$, with $\iota$ the inclusion, is an enveloping action for it: \eqref{cond:ea1} to~\eqref{cond:ea3} hold by construction, and~\eqref{cond:ea4} holds since $e_y=yx^{-1}\triangleright'e_x$ for $x\in X$. So $\gamma$ satisfies~\eqref{eq:pa4}, by Proposition~\ref{prop:two_sided}(i), since $A=1_XB'=B'1_X$ is a two-sided ideal of~$B'$; and, since a $G$-stable subspace~$M$ of~$B'$ with $1_XM=0$ is zero, the enveloping action is minimal by Proposition~\ref{prop:minimal_forms}, so it is the standard enveloping action, up to a unique isomorphism, by Corollary~\ref{cor:minimal_unique}. The partial action~$\gamma$ is not global, since $\gamma(t\ot1_X)$ is the indicator function of $X\cap tX\neq X$, and the braiding enters its axioms: for $f_1=\sum_{k=0}^{2}\omega^{-k}e_{g^k}$, of degree~$1$, the left side of~\eqref{eq:pa2} at $t\ot f_1\ot1_X$ is $1_X(t\triangleright'f_1)=e_t$, while its right side with the flip in place of~$c$ is
\[
\sum_a\omega^{-a}\,1_X(t\triangleright'f_1)(\pi_a(t)\triangleright'1_X)=e_t\,(g^{-1}tg\triangleright'1_X)=0,
\]
since $g^{-1}tg=(0\,2)(1\,3)$ and $t\notin(0\,2)(1\,3)X$.

\subsection{A bialgebra without antipode}\label{subsec:no_antipode}
The antipode cannot be dropped from Theorem~\ref{thm:globalization}, already for a symmetric partial action on the base field.

Let $\CC=\Vec$, let $W$ be the free monoid on two letters $a$ and~$b$, and let $H=\kk W$, with
\[
\Delta(w)=w\ot w\quad\text{and}\quad\varepsilon(w)=1,
\]
for every word~$w$; it has no antipode~$S$, since every word in the support of $S(a)a$ has length at least one, so $S(a)a\neq1$. Let $\lambda$ be the indicator function of the set~$P$ of products of the words $aa$, $aba$ and~$bba$, the empty word included. Since none of these three words is a prefix of another, $w\in P$ and $wv\in P$ imply $v\in P$, so
\[
\gamma(w\ot x)=\lambda(w)x
\]
is a partial action of~$H$ on~$\kk$ that satisfies~\eqref{eq:pa4}: both \eqref{eq:pa3} and~\eqref{eq:pa4} read
\[
\lambda(w)\lambda(v)=\lambda(w)\lambda(wv).
\]
The product of $[H,\kk]$ is pointwise on words, by~\eqref{eq:conv3}, and $\delta(w\ot1)$ of~\eqref{eq:gl} is the function $x\mapsto\lambda(xw)$, by~\eqref{eq:conv_act2}. Every word of~$P$ other than~$1$ is $aa$, $aba$ or~$bba$ followed by a word of~$P$, so $aw\in P$ exactly when one of $abw$ and~$bw$ is in~$P$, and the two are never both in~$P$. Hence the linear form
\[
\ell(f)=f(a)-f(b)-f(ab)
\]
vanishes on every $\delta(w\ot1)$, while it takes the value~$1$ on the product of $\delta(a\ot1)$ and $\delta(ba\ot1)$, since $\lambda(aa)=\lambda(aba)=1$ and $\lambda(ba)=\lambda(abba)=0$, so $\Img(\delta)$ is not closed under the product. If $(B',\triangleright',\theta')$ were an enveloping action, Theorem~\ref{thm:uniqueness}(i) and Lemma~\ref{lem:comparison}(ii), which hold for a bialgebra, would make $\Img(\delta)$ the image of the multiplicative morphism~$\Phi_{B'}$, which is closed under the product. Let $\sim$ be the syntactic congruence of~$P$ ($w\sim w'$ when $\lambda(xwy)=\lambda(xw'y)$ for all words $x$ and~$y$); the monoid $W/{\sim}$ is the transition monoid of the minimal automaton of~$P$, which has five states, and it has $19$ elements. The partial action of the $19$-dimensional bialgebra $\kk[W/{\sim}]$ through which $\gamma$ factors has no enveloping action either, by the same argument, with~$\ell$ evaluated at the classes of $a$, $b$ and~$ab$.

\subsection{Abelian groups}\label{subsec:nonflat}
Finally, abelian groups also satisfy the hypotheses of Theorem~\ref{thm:globalization}, although their tensor product is not exact.

Let $\mathrm{Ab}$ be the category of abelian groups, with the tensor product over~$\Z$ and the flip; it is abelian and left closed, with $[M,N]=\Hom_\Z(M,N)$. Let $G=\{1,g\}$ be a group of order two, and let $H$ be the quotient of the group algebra~$\Z G$ by its ideal $2\Z(g-1)$, which is a Hopf ideal, since
\[
\Delta(2(g-1))=2(g-1)\ot g+1\ot2(g-1),\qquad\varepsilon(2(g-1))=0,\qquad S(2(g-1))=2(g-1).
\]
As an abelian group, $H$ is the direct sum of~$\Z$, spanned by~$1$, and~$\Z/2\Z$, spanned by the class of~$g-1$, so $H\ot-$ sends the monomorphism $2\colon\Z\to\Z$ to the multiplication by~$2$ on~$H$, which is not a monomorphism. Let
\[
B'=\Z/4\Z\times\Z/2\Z\times\Z/2\Z,
\]
with the coordinatewise product, and let $g\triangleright'b=\sigma(b)$, where $\sigma(r,x,y)=(r,y,x)$; since $\sigma$ is an automorphism of algebras with $\sigma^2=\id$ and $2(\sigma-\id)=0$, this makes $B'$ a global $H$-module algebra. The idempotent $p=(1,1,0)$ is the unit of the two-sided ideal $A=pB'$, so, by Proposition~\ref{prop:partialization}, the partial action of~$H$ on~$A$ induced by~$\triangleright'$ is given by
\[
g\cdot(r,x,0)=(r,0,0),
\]
and it is not global, since $g\cdot p\neq p$. The triple $(B',\triangleright',\iota)$, with $\iota$ the inclusion, is an enveloping action for it: \eqref{cond:ea1} to~\eqref{cond:ea3} hold by construction, and~\eqref{cond:ea4} holds since
\[
(r,x,y)=(r,x,0)+g\triangleright'(0,y,0).
\]
So the partial action satisfies~\eqref{eq:pa4}, by Proposition~\ref{prop:two_sided}(i), and, since a $\sigma$-stable subgroup~$M$ of~$B'$ with $pM=0$ is zero, the enveloping action is minimal by Proposition~\ref{prop:minimal_forms}, so it is the standard enveloping action, up to a unique isomorphism, by Corollary~\ref{cor:minimal_unique}. Here neither $H\ot-$ nor $A\ot-$ is exact: $A\ot-$ also sends the monomorphism~$2$ to the multiplication by~$2$ on~$A$, whose kernel, the elements $a$ of~$A$ with $2a=0$, is not zero.

\ifmorphismappendix
	\appendix
	\input{appendix}
\fi


		\bibliographystyle{alpha}
		\bibliography{biblio}

	\end{document}

%% file: appendix.tex
\section{Diagrammatic proofs in formulas}\label{sec:morphismApp}

This appendix rewrites the diagrammatic proofs of the main text as chains of composites of morphisms, written with~$\circ$ and~$\ot$. It contains no new result: it is meant for readers who prefer formulas to string diagrams, and for checking a diagrammatic step symbol by symbol. The first subsection gives the formula form of the identities that Section~\ref{sec:prelim} states only as diagrams; the other subsections follow the diagrammatic proofs, and the chains drawn outside proofs, in the order of the paper. In each chain, every diagram of the main-text proof appears as a composite, in the same order, and the tag over each equality sign is the justification that the main text gives for that step. An equality without a tag is either untagged in the main text too or makes explicit a rewriting that the diagrams leave implicit, such as the interchange law $(f \ot \id) \circ (\id \ot g) = f \ot g = (\id \ot g) \circ (f \ot \id)$, which the diagrams show as a level exchange. Leg indices of braidings follow the convention of~\S\ref{subsec:mon_cat}. For objects $X_1,\dots,X_n$ and $1\le i\le k<l\le n$, the \emph{block swap} $c_{i,k\mid k+1,l}:=\id_{X_1\ot\cdots\ot X_{i-1}}\ot c_{X_i\ot\cdots\ot X_k,\,X_{k+1}\ot\cdots\ot X_l}\ot\id_{X_{l+1}\ot\cdots\ot X_n}$ interchanges the block of factors $i$ to~$k$ with the block of factors $k+1$ to~$l$; by~\eqref{eq:braid1} and~\eqref{eq:braid2} it is a composite of the~$c_j$, and we write $c_{i\mid k+1,l}$ or $c_{i,k\mid l}$ when a block is a single factor.

\subsection*{The identities of Section~\ref{sec:prelim}}

The identities that Section~\ref{sec:prelim} states only as string diagrams read as follows, in the same order.

The naturality~\eqref{eq:nat_braid} of the braiding, for morphisms $f : X \to Y$ and $g : Z \to W$:
\begin{equation}\label{eq:nat_braidApp}
c_{Y,W} \circ (f \ot g) = (g \ot f) \circ c_{X,Z}.
\end{equation}

The associativity and unitality axioms~\eqref{eq:alg} of an algebra $(A,m_A,u_A)$:
\begin{equation}\label{eq:algApp}
\begin{gathered}
m_A \circ (m_A \ot \id_A) = m_A \circ (\id_A \ot m_A), \\
m_A \circ (u_A \ot \id_A) = \id_A = m_A \circ (\id_A \ot u_A).
\end{gathered}
\end{equation}

The coassociativity and counitality axioms~\eqref{eq:coalg} of a coalgebra $(C,\Delta,\varepsilon)$:
\begin{equation}\label{eq:coalgApp}
\begin{gathered}
(\id_C \ot \Delta) \circ \Delta = (\Delta \ot \id_C) \circ \Delta, \\
(\varepsilon \ot \id_C) \circ \Delta = \id_C = (\id_C \ot \varepsilon) \circ \Delta.
\end{gathered}
\end{equation}

A morphism of algebras $f : (A,m_A,u_A) \to (B,m_B,u_B)$ satisfies
\begin{equation}\label{eq:algmorApp}
m_B \circ (f \ot f) = f \circ m_A
\qquad \text{and} \qquad
f \circ u_A = u_B.
\end{equation}

The left associativity and unitality axioms~\eqref{eq:lm} of a left $A$-module $(M,\triangleright)$:
\begin{equation}\label{eq:lmApp}
\begin{gathered}
\triangleright \circ (\id_A \ot \triangleright) = \triangleright \circ (m_A \ot \id_M), \\
\triangleright \circ (u_A \ot \id_M) = \id_M.
\end{gathered}
\end{equation}

A morphism of left $A$-modules $f : (M,\triangleright_M) \to (N,\triangleright_N)$ satisfies
\begin{equation}\label{eq:lmodmorApp}
\triangleright_N \circ (\id_A \ot f) = f \circ \triangleright_M.
\end{equation}

\subsection*{Lemma~\ref{lem:ideal1}(i) and (ii)}

We rewrite the two chains of the proof of Lemma~\ref{lem:ideal1}(i) and (ii), with each diagram replaced by its composite. In each chain, the equality without a tag is the interchange law, which the diagrams leave implicit.
\begin{align*}
	\iota \circ \rho \circ (\rho \ot \id_A)
	&\overset{\eqref{eq:ri1}}{=} m_A \circ ((\iota \circ \rho) \ot \id_A)
	\overset{\eqref{eq:ri1}}{=} m_A \circ (m_A \ot \id_A) \circ (\iota \ot \id_A \ot \id_A) \\
	&\overset{\eqref{eq:alg}}{=} m_A \circ (\id_A \ot m_A) \circ (\iota \ot \id_A \ot \id_A)
	= m_A \circ (\iota \ot \id_A) \circ (\id_I \ot m_A) \\
	&\overset{\eqref{eq:ri1}}{=} \iota \circ \rho \circ (\id_I \ot m_A),
\end{align*}
and
\[
	\iota \circ \rho \circ (\id_I \ot u_A)
	\overset{\eqref{eq:ri1}}{=} m_A \circ (\iota \ot u_A)
	= m_A \circ (\id_A \ot u_A) \circ \iota
	\overset{\eqref{eq:alg}}{=} \iota.
\]

\subsection*{Lemma~\ref{lem:ideal1}(iii)}

We first prove~\eqref{eq:ri5}: by~\eqref{eq:ri4}, $m_I = \rho \circ (\id_I \ot \iota)$, and therefore
\begin{align*}
	\iota \circ m_I
	&= \iota \circ \rho \circ (\id_I \ot \iota)
	\overset{\eqref{eq:ri1}}{=} m_A \circ (\iota \ot \id_A) \circ (\id_I \ot \iota)
	= m_A \circ (\iota \ot \iota).
\end{align*}
For associativity, with $m_I$ written as $\rho \circ (\id_I \ot \iota)$ by~\eqref{eq:ri4} and with the level-exchange move in the first and last steps, we compute
\begin{align*}
	\iota \circ m_I \circ (\id_I \ot m_I)
	&\overset{\eqref{eq:ri5}}{=} m_A \circ (\iota \ot \iota) \circ (\id_I \ot \rho) \circ (\id_{I \ot I} \ot \iota) \\
	&\overset{\eqref{eq:ri5}}{=} m_A \circ (\id_A \ot m_A) \circ (\iota \ot \iota \ot \iota) \\
	&\overset{\eqref{eq:alg}}{=} m_A \circ (m_A \ot \id_A) \circ (\iota \ot \iota \ot \iota) \\
	&\overset{\eqref{eq:ri5}}{=} m_A \circ (\iota \ot \iota) \circ (\rho \ot \id_I) \circ (\id_I \ot \iota \ot \id_I) \\
	&\overset{\eqref{eq:ri5}}{=} \iota \circ m_I \circ (m_I \ot \id_I).
\end{align*}
Since $\iota$ is a monomorphism, $m_I$ is associative.

\subsection*{Lemma~\ref{lem:ideal2}}

For~\eqref{eq:ri6}, each equality below is a unit law of the algebra $(I, m_I, u_I)$ after the substitution $m_I = \rho \circ (\id_I \ot \iota)$ of~\eqref{eq:ri4}:
\begin{align*}
	\rho \circ (\id_I \ot \iota) \circ (\id_I \ot u_I)
	= \id_I
	= \rho \circ (u_I \ot \iota).
\end{align*}
For~\eqref{eq:ri7}, the first step writes the $I$-strand between the two copies of $\rho$ as $\id_I$, and the second step replaces this $\id_I$ by $\rho \circ (\id_I \ot (\iota \circ u_I))$ according to the first equality of~\eqref{eq:ri6}:
\begin{align*}
	\rho \circ (\rho \ot \id_A)
	&= \rho \circ \big((\id_I \circ \rho) \ot \id_A\big) \\
	&\overset{\eqref{eq:ri6}}{=} \rho \circ (\rho \ot \id_A) \circ (\rho \ot \iota \ot \id_A) \circ (\id_{I \ot A} \ot u_I \ot \id_A) \\
	&\overset{\eqref{eq:ri2}}{=} \rho \circ (\id_I \ot m_A) \circ (\rho \ot \iota \ot \id_A) \circ (\id_{I \ot A} \ot u_I \ot \id_A) \\
	&\overset{\eqref{eq:ri1}}{=} \rho \circ (\id_I \ot \iota) \circ (\rho \ot \rho) \circ (\id_{I \ot A} \ot u_I \ot \id_A).
\end{align*}
The last expression is the right-hand side of~\eqref{eq:ri7}.

\subsection*{Lemma~\ref{lem:conv_alg}}

We rewrite the two chains of the proof of Lemma~\ref{lem:conv_alg}, with each diagram replaced by its composite. In each chain, the first equality writes $m_{[C,A]}$ or $u_{[C,A]}$ by its definition~\eqref{eq:conv1} or~\eqref{eq:conv2}, which the pictures of these morphisms draw, and the equality without a tag before the last step is the interchange law; neither is a step of the main-text chain.
\begin{align*}
	\eval_{C,A} \circ (\id_C \ot m_{[C,A]})
	&= \eval_{C,A} \circ (\id_C \ot [\Delta_C, m_A]) \circ (\id_C \ot \tau_{C,C,A,A})\\
	&\overset{\eqref{eq:curry1}}{=} m_A \circ \eval_{C \ot C, A \ot A} \circ (\Delta_C \ot \id_{[C \ot C, A \ot A]}) \circ (\id_C \ot \tau_{C,C,A,A})\\
	&= m_A \circ \eval_{C \ot C, A \ot A} \circ (\id_{C \ot C} \ot \tau_{C,C,A,A}) \circ (\Delta_C \ot \id_{[C,A] \ot [C,A]})\\
	&\overset{\eqref{eq:curry2}}{=} m_A \circ (\eval_{C,A} \ot \eval_{C,A}) \circ c_{2} \circ (\Delta_C \ot \id_{[C,A] \ot [C,A]}),
\end{align*}
and
\begin{align*}
	\eval_{C,A} \circ (\id_C \ot u_{[C,A]})
	&= \eval_{C,A} \circ (\id_C \ot [\varepsilon_C, u_A]) \circ (\id_C \ot \varphi_{\unit})\\
	&\overset{\eqref{eq:curry1}}{=} u_A \circ \eval_{\unit,\unit} \circ (\varepsilon_C \ot \id_{[\unit,\unit]}) \circ (\id_C \ot \varphi_{\unit})\\
	&= u_A \circ \eval_{\unit,\unit} \circ (\id_{\unit} \ot \varphi_{\unit}) \circ \varepsilon_C
	\overset{\eqref{eq:curry3}}{=} u_A \circ \varepsilon_C.
\end{align*}
In the untagged interchange of the second chain, strictness identifies $C\ot\unit$ with $C$ and $\unit\ot\unit$ with $\unit$.

\subsection*{A left module over a Hopf algebra}

We rewrite the chain of diagrams after~\eqref{eq:lm_hopf} in~\S\ref{subsec:modules}, for a left $H$-module $(M,\triangleright)$ over a Hopf algebra~$H$, with each diagram replaced by its composite; the source of every composite is~$H\ot M$:
\begin{align*}
&\triangleright\circ(\id_H\ot\triangleright)\circ(\id_H\ot S\ot\id_M)\circ(\Delta_H\ot\id_M)\\
&\quad\overset{\eqref{eq:lm}}{=}\; \triangleright\circ\bigl((m_H\circ(\id_H\ot S)\circ\Delta_H)\ot\id_M\bigr)\\
&\quad\overset{\eqref{eq:antipode}}{=}\; \triangleright\circ\bigl((u_H\circ\varepsilon_H)\ot\id_M\bigr)\\
&\quad\overset{\eqref{eq:lm}}{=}\; \varepsilon_H\ot\id_M.
\end{align*}

\subsection*{Lemma~\ref{lem:submod}}
We rewrite the first chain of the proof of Lemma~\ref{lem:submod}, with each diagram replaced by its composite. The factorization $\delta=\iota^\delta\circ e^\delta$ of Remark~\ref{rem:images} and the definition of~$\delta$ give the steps tagged ``def.~$\delta$''.
\begin{align*}
& {\triangleright}\circ(\id_H\ot \iota^\delta)\circ(\id_H\ot e^\delta) = \triangleright\circ\bigl(\id_H\ot (\iota^\delta\circ e^\delta)\bigr)\\
&\quad\overset{\text{def. }\delta}{=} \triangleright\circ(\id_H\ot \triangleright)\circ(\id_H\ot\id_H\ot \theta)\\
&\quad\overset{\eqref{eq:lm}}{=} \triangleright\circ(m_H\ot \id_M)\circ(\id_H\ot\id_H\ot \theta)\\
&\quad= \triangleright\circ(\id_H\ot \theta)\circ(m_H\ot \id_{M'})\\
&\quad\overset{\text{def. }\delta}{=} \iota^\delta\circ e^\delta\circ(m_H\ot \id_{M'}).
\end{align*}
We rewrite the two chains for the module axioms of~$(N, \triangleright_N)$, with each diagram replaced by its composite; in each, the equality without a tag is the interchange law:
\begin{align*}
& \iota^\delta \circ \triangleright_N \circ (\id_H \ot \triangleright_N)
\overset{\eqref{eq:submod}}{=} \triangleright \circ (\id_H \ot \iota^\delta) \circ (\id_H \ot \triangleright_N)\\
&\quad\overset{\eqref{eq:submod}}{=} \triangleright \circ (\id_H \ot \triangleright) \circ (\id_{H \ot H} \ot \iota^\delta)
\overset{\eqref{eq:lm}}{=} \triangleright \circ (m_H \ot \id_M) \circ (\id_{H \ot H} \ot \iota^\delta)\\
&\quad= \triangleright \circ (\id_H \ot \iota^\delta) \circ (m_H \ot \id_N)
\overset{\eqref{eq:submod}}{=} \iota^\delta \circ \triangleright_N \circ (m_H \ot \id_N),
\end{align*}
and
\[
\iota^\delta \circ \triangleright_N \circ (u_H \ot \id_N)
\overset{\eqref{eq:submod}}{=} \triangleright \circ (\id_H \ot \iota^\delta) \circ (u_H \ot \id_N)
= \triangleright \circ (u_H \ot \id_M) \circ \iota^\delta
\overset{\eqref{eq:lm}}{=} \iota^\delta.
\]

\subsection*{Proposition~\ref{prop:conv_act}: associativity and unitality}

We rewrite with formulas the two chains that make $[H,A]$ a left $H$-module, writing the currying out explicitly.

By definition, $\triangleright$ is the transpose of $\eval_{H,A}\circ(m_H\ot\id_{[H,A]})\colon H\ot H\ot[H,A]\to A$ under~\eqref{eq:cmc}, with $X=H$, $Y=A$ and $Z=H\ot[H,A]$, and~\eqref{eq:curry}, applied to this transpose, gives~\eqref{eq:conv_act2}; its left side is the left diagram and its right side is the right diagram of the display after~\eqref{eq:conv_act2}:
\[
	\eval_{H,A}\circ(\id_H\ot\triangleright)=\eval_{H,A}\circ(m_H\ot\id_{[H,A]}).
\]
In the associativity chain below, the equalities with no tag are instances of the interchange law; they only change the way a diagram is written and are not steps of the main-text chain.

\emph{Associativity.} The five diagrams of the chain are, in order, the first line, the last formula of the second line, and the fourth, fifth and sixth lines:
\begin{align*}
	&\eval_{H,A}\circ(\id_H\ot\triangleright)\circ(\id_H^{\ot 2}\ot\triangleright)\\
	&\quad\overset{\eqref{eq:conv_act2}}{=}\eval_{H,A}\circ(m_H\ot\id_{[H,A]})\circ(\id_H^{\ot 2}\ot\triangleright)
	=\eval_{H,A}\circ(m_H\ot\triangleright)\\
	&\quad=\eval_{H,A}\circ(\id_H\ot\triangleright)\circ(m_H\ot\id_{H\ot[H,A]})\\
	&\quad\overset{\eqref{eq:conv_act2}}{=}\eval_{H,A}\circ(m_H\ot\id_{[H,A]})\circ(m_H\ot\id_{H\ot[H,A]})\\
	&\quad\overset{\eqref{eq:alg}}{=}\eval_{H,A}\circ(m_H\ot\id_{[H,A]})\circ(\id_H\ot m_H\ot\id_{[H,A]})\\
	&\quad\overset{\eqref{eq:conv_act2}}{=}\eval_{H,A}\circ(\id_H\ot\triangleright)\circ(\id_H\ot m_H\ot\id_{[H,A]}).
\end{align*}
The third line rewrites the second diagram so that it exhibits the factor $\eval_{H,A}\circ(\id_H\ot\triangleright)$ (the red box of the second diagram) to which~\eqref{eq:conv_act2} is applied, and the last line is the closing formula of the main-text chain. The two ends of the chain are
\begin{align*}
	\eval_{H,A}\circ(\id_H\ot\triangleright)\circ(\id_H^{\ot 2}\ot\triangleright)
	&=\eval_{H,A}\circ\bigl(\id_H\ot(\triangleright\circ(\id_H\ot\triangleright))\bigr),\\
	\eval_{H,A}\circ(\id_H\ot\triangleright)\circ(\id_H\ot m_H\ot\id_{[H,A]})
	&=\eval_{H,A}\circ\bigl(\id_H\ot(\triangleright\circ(m_H\ot\id_{[H,A]}))\bigr),
\end{align*}
so by~\eqref{eq:curry} the morphisms $\triangleright\circ(\id_H\ot\triangleright)$ and $\triangleright\circ(m_H\ot\id_{[H,A]})$ are transposes of the same morphism $H\ot H\ot H\ot[H,A]\to A$. By the uniqueness of currying they are equal.

\emph{Unitality.} The two diagrams of the chain are the first line and the formula after the step tagged~\eqref{eq:conv_act2}:
\begin{align*}
	&\eval_{H,A}\circ(\id_H\ot\triangleright)\circ(\id_H\ot u_H\ot\id_{[H,A]})\\
	&\quad\overset{\eqref{eq:conv_act2}}{=}\eval_{H,A}\circ(m_H\ot\id_{[H,A]})\circ(\id_H\ot u_H\ot\id_{[H,A]})
	\overset{\eqref{eq:alg}}{=}\eval_{H,A}.
\end{align*}
The last step is the unit axiom $m_H\circ(\id_H\ot u_H)=\id_H$ of~\eqref{eq:alg}. Since the first line equals $\eval_{H,A}\circ\bigl(\id_H\ot(\triangleright\circ(u_H\ot\id_{[H,A]}))\bigr)$ and $\eval_{H,A}=\eval_{H,A}\circ(\id_H\ot\id_{[H,A]})$, the uniqueness of currying gives $\triangleright\circ(u_H\ot\id_{[H,A]})=\id_{[H,A]}$.

\subsection*{Proposition~\ref{prop:conv_act}: conditions \texorpdfstring{\eqref{eq:ga1}}{(GA1)} and \texorpdfstring{\eqref{eq:ga2}}{(GA2)}}

We rewrite the last two chains of the proof of Proposition~\ref{prop:conv_act} with morphisms; each step has the justification of the main text.

For \eqref{eq:ga1}, the source of every composite in the chain is $H \ot H \ot [H,A] \ot [H,A]$:
\begin{align*}
&\eval_{H,A} \circ (\id_H \ot \triangleright) \circ (\id_H^{\ot 2} \ot m_{[H,A]})
\overset{\eqref{eq:conv_act2}}{=} \eval_{H,A} \circ (\id_H \ot m_{[H,A]}) \circ (m_H \ot \id_{[H,A] \ot [H,A]})\\
&\overset{\eqref{eq:conv3}}{=} m_A \circ (\eval_{H,A} \ot \eval_{H,A}) \circ c_{2} \circ (\Delta_H \ot \id_{[H,A] \ot [H,A]}) \circ (m_H \ot \id_{[H,A] \ot [H,A]})\\
&\overset{\eqref{eq:bi1}}{=} m_A \circ (\eval_{H,A} \ot \eval_{H,A}) \circ c_{2} \circ (m_H \ot m_H \ot \id_{[H,A] \ot [H,A]})\\
&\qquad \circ c_{2} \circ (\Delta_H \ot \Delta_H \ot \id_{[H,A] \ot [H,A]})\\
&\overset{\substack{\eqref{eq:nat_braid}\\\eqref{eq:braid2}}}{=} m_A \circ (\eval_{H,A} \ot \eval_{H,A}) \circ (m_H \ot \id_{[H,A]} \ot m_H \ot \id_{[H,A]})\\
&\qquad \circ c_{3} \circ c_{2} \circ c_{4} \circ (\Delta_H \ot \Delta_H \ot \id_{[H,A] \ot [H,A]})\\
&\overset{\eqref{eq:conv_act2}}{=} m_A \circ (\eval_{H,A} \ot \eval_{H,A}) \circ (\id_H \ot \triangleright \ot \id_H \ot \triangleright)\\
&\qquad \circ c_{3} \circ c_{2} \circ c_{4} \circ (\Delta_H \ot \Delta_H \ot \id_{[H,A] \ot [H,A]})\\
&\overset{\substack{\eqref{eq:nat_braid}\\\eqref{eq:braid1}}}{=} m_A \circ (\eval_{H,A} \ot \eval_{H,A}) \circ c_{2} \circ (\Delta_H \ot \id_{[H,A] \ot [H,A]})\\
&\qquad \circ (\id_H \ot \triangleright \ot \triangleright) \circ c_{3} \circ (\id_H \ot \Delta_H \ot \id_{[H,A] \ot [H,A]})\\
&\overset{\eqref{eq:conv3}}{=} \eval_{H,A} \circ (\id_H \ot m_{[H,A]}) \circ (\id_H \ot \triangleright \ot \triangleright) \circ c_{3} \circ (\id_H \ot \Delta_H \ot \id_{[H,A]}^{\ot 2}).
\end{align*}
In the first \eqref{eq:nat_braid} step, $m_H \ot m_H$ moves below the second braiding $c_2$, which becomes the block swap $c_{3,4 \mid 5} = c_3 \circ c_4$ by~\eqref{eq:braid2}, and $c_4 \circ c_2 = c_2 \circ c_4$ by far-commutativity. In the second, $c_3 \circ c_2 = c_{2 \mid 3,4}$ by~\eqref{eq:braid1}, and the action on the second and third factors moves above this block swap, which becomes $c_2$; then $\Delta_H$ on the first factor moves below the braiding $c_4$, which becomes $c_3$, and below the two actions. By~\eqref{eq:curry}, the left end of the chain is the uncurried form of the left side $\triangleright \circ (\id_H \ot m_{[H,A]})$ of~\eqref{eq:ga1} for $[H,A]$, and its right end is the uncurried form of the right side $m_{[H,A]} \circ (\triangleright \ot \triangleright) \circ c_{2} \circ (\Delta_H \ot \id_{[H,A] \ot [H,A]})$, because placing $\id_H$ to the left of the braiding $c_2$ of that side gives the braiding $c_3$. By the uniqueness of currying, the two sides are equal, which is~\eqref{eq:ga1}.

For \eqref{eq:ga2}, the source of every composite in the chain is $H \ot H$:
\begin{align*}
\eval_{H,A} \circ (\id_H \ot \triangleright) \circ (\id_H^{\ot 2} \ot u_{[H,A]})
&\overset{\eqref{eq:conv_act2}}{=} \eval_{H,A} \circ (\id_H \ot u_{[H,A]}) \circ m_H\\
&\overset{\eqref{eq:conv4}}{=} u_A \circ \varepsilon_H \circ m_H
\overset{\eqref{eq:bi2}}{=} u_A \circ (\varepsilon_H \ot \varepsilon_H)\\
&\overset{\eqref{eq:conv4}}{=} \eval_{H,A} \circ (\id_H \ot u_{[H,A]}) \circ (\id_H \ot \varepsilon_H).
\end{align*}
Here $\eval_{H,A} \circ (\id_H \ot u_{[H,A]}) \circ m_H = \eval_{H,A} \circ (m_H \ot \id_{[H,A]}) \circ (\id_H^{\ot 2} \ot u_{[H,A]})$ because $\CC$ is strict, and the last step reads $u_A \circ (\varepsilon_H \ot \varepsilon_H) = u_A \circ \varepsilon_H \circ (\id_H \ot \varepsilon_H)$. By~\eqref{eq:curry}, the two ends of the chain are the uncurried forms $H \ot H \to A$ of the two sides $\triangleright \circ (\id_H \ot u_{[H,A]})$ and $u_{[H,A]} \circ \varepsilon_H$ of~\eqref{eq:ga2} for $[H,A]$. By the uniqueness of currying, the two sides are equal, which is~\eqref{eq:ga2}.

\subsection*{Lemma~\ref{lem:Hopf1}}

We rewrite the two chains of the proof of Lemma~\ref{lem:Hopf1}, with each diagram replaced by its composite.

For the identity~\eqref{eq:mult1} of the proof:
\begin{align*}
&{\triangleright} \circ (\id_H\ot m_A) \circ (\id_{H\ot A} \ot \triangleright) \circ c_{2}\circ (((\id_H\ot S)\circ\Delta_H)\ot \id_{A\ot A})\\
&\quad\overset{\eqref{eq:ga1}}{=} m_A\circ(\triangleright\ot\triangleright)\circ c_2\circ(\Delta_H\ot\id_{A\ot A})\circ(\id_{H\ot A}\ot\triangleright)\\
&\qquad\qquad\circ c_2\circ(((\id_H\ot S)\circ\Delta_H)\ot\id_{A\ot A})\\
&\quad\overset{\substack{\eqref{eq:coalg}\\\eqref{eq:nat_braid}\\\eqref{eq:braid2}}}{=} m_A\circ\bigl(\triangleright\ot(\triangleright\circ(\id_H\ot\triangleright)\circ(\id_H\ot S\ot\id_A)\circ(\Delta_H\ot\id_A))\bigr)\\
&\qquad\qquad\circ c_2\circ(\Delta_H\ot\id_{A\ot A})\\
&\quad\overset{\substack{\eqref{eq:lm_hopf}\\\eqref{eq:nat_braid}\\\eqref{eq:coalg}}}{=} m_A\circ(\triangleright\ot\id_A).
\end{align*}
In the last step, \eqref{eq:lm_hopf} for $M=A$ gives $m_A\circ(\triangleright\ot\varepsilon_H\ot\id_A)\circ c_2\circ(\Delta_H\ot\id_{A\ot A})$; naturality~\eqref{eq:nat_braid} of the braiding, with $c_{\unit,A}=\id_A$, gives $(\id_A\ot\varepsilon_H)\circ c_{H,A}=\varepsilon_H\ot\id_A$; and~\eqref{eq:coalg} gives $(\id_H\ot\varepsilon_H)\circ\Delta_H=\id_H$.

For~\eqref{eq:mult2}:
\begin{align*}
&m_A\circ(\triangleright\ot\triangleright)\\
&\quad\overset{\eqref{eq:mult1}}{=} \triangleright\circ(\id_H\ot m_A)\circ(\id_{H\ot A}\ot\triangleright)\circ c_2\circ(((\id_H\ot S)\circ\Delta_H)\ot\id_{A\ot A})\\
&\qquad\qquad\circ(\id_{H\ot A}\ot\triangleright)\\
&\quad\overset{\substack{\eqref{eq:lm}\\\eqref{eq:nat_braid}}}{=} \triangleright \circ (\id_H\ot m_A) \circ (\id_{H\ot A} \ot (\triangleright \circ (m_H\ot \id_A) \circ (S\ot \id_{H\ot A})))\\
&\qquad\qquad\circ c_{2} \circ (\Delta_H\ot \id_{A\ot H\ot A}).
\end{align*}

\subsection*{Proposition~\ref{prop:partialization}}
We rewrite the three computations of the proof, starting from the composite~\eqref{eq:ind} and its form after a level exchange:
\[
\gamma = \rho \circ (\id_I \ot \triangleright) \circ (u_I \ot \id_H \ot \iota) = \rho \circ (u_I \ot \triangleright) \circ (\id_H \ot \iota).
\]

For~\eqref{eq:pa1}:
\[
\gamma \circ (u_H \ot \id_I) = \rho \circ (u_I \ot \triangleright) \circ (u_H \ot \iota)
\overset{\eqref{eq:lm}}{=} \rho \circ (u_I \ot \iota)
\overset{\eqref{eq:ri6}}{=} \id_I.
\]

For~\eqref{eq:pa2}:
\begin{align*}
\gamma \circ (\id_H \ot m_I)
&= \rho \circ (u_I \ot \triangleright) \circ (\id_H \ot (\iota \circ m_I)) \\
&\overset{\eqref{eq:ri5}}{=} \rho \circ (u_I \ot \triangleright) \circ (\id_H \ot m_A) \circ (\id_H \ot \iota \ot \iota) \\
&\overset{\eqref{eq:ga1}}{=} \rho \circ (\id_I \ot m_A) \circ (u_I \ot \triangleright \ot \triangleright) \circ c_2 \circ (\Delta_H \ot \iota \ot \iota) \\
&\overset{\substack{\eqref{eq:ri2}\\\eqref{eq:ri7}}}{=} \rho \circ (\id_I \ot \iota) \circ (\rho \ot \rho) \circ (u_I \ot \id_A \ot u_I \ot \id_A) \\
&\qquad \circ (\triangleright \ot \triangleright) \circ c_2 \circ (\Delta_H \ot \iota \ot \iota) \\
&= m_I \circ (\gamma \ot \gamma) \circ (\id_H \ot c_{H,I} \ot \id_I) \circ (\Delta_H \ot \id_{I\ot I}).
\end{align*}

For~\eqref{eq:pa3}:
\begin{align*}
\gamma \circ (\id_H \ot \gamma)
&= \rho \circ (u_I \ot \triangleright) \circ (\id_H \ot (\iota \circ \rho)) \circ (\id_H \ot u_I \ot \triangleright) \circ (\id_{H \ot H} \ot \iota) \\
&\overset{\eqref{eq:ri1}}{=} \rho \circ (u_I \ot \triangleright) \circ (\id_H \ot m_A) \circ (\id_H \ot (\iota \circ u_I) \ot \triangleright) \circ (\id_{H \ot H} \ot \iota) \\
&\overset{\eqref{eq:ga1}}{=} \rho \circ (\id_I \ot m_A) \circ (u_I \ot \triangleright \ot \triangleright) \circ c_2 \\
&\qquad \circ (\Delta_H \ot (\iota \circ u_I) \ot \triangleright) \circ (\id_{H \ot H} \ot \iota) \\
&\overset{\substack{\eqref{eq:ri2}\\\eqref{eq:ri7}}}{=} \rho \circ (\id_I \ot \iota) \circ (\rho \ot \rho) \circ (u_I \ot \id_A \ot u_I \ot \id_A) \circ (\triangleright \ot \triangleright) \\
&\qquad \circ c_2 \circ (\Delta_H \ot (\iota \circ u_I) \ot \triangleright) \circ (\id_{H \ot H} \ot \iota) \\
&\overset{\eqref{eq:nat_braid}}{=} \rho \circ (\id_I \ot \iota) \circ (\rho \ot \rho) \circ (u_I \ot \id_A \ot u_I \ot \id_A) \circ (\triangleright \ot \triangleright) \\
&\qquad \circ (\id_H \ot (\iota \circ u_I) \ot \id_H \ot \triangleright) \circ (\Delta_H \ot \id_H \ot \iota) \\
&\overset{\eqref{eq:lm}}{=} \rho \circ (\id_I \ot \iota) \circ (\rho \ot \rho) \circ (u_I \ot \id_A \ot u_I \ot \id_A) \circ (\triangleright \ot \triangleright) \\
&\qquad \circ (\id_H \ot (\iota \circ u_I) \ot m_H \ot \id_A) \circ (\Delta_H \ot \id_H \ot \iota) \\
&= m_I \circ (\gamma \ot \gamma) \circ (\id_H \ot u_I \ot m_H \ot \id_I) \circ (\Delta_H \ot \id_{H \ot I}).
\end{align*}
In the step marked~\eqref{eq:nat_braid}, naturality is applied to $\iota \circ u_I \colon \unit \to A$ in the second variable of $c_{H,A}$, so that $c_{H,A} \circ (\id_H \ot (\iota \circ u_I)) = (\iota \circ u_I) \ot \id_H$.

\subsection*{Lemma~\ref{lem:theta_delta}}

We rewrite the chain of the proof of~\eqref{eq:gl1}, with each diagram replaced by its composite; the first equality exchanges the levels of $u_H$ and~$\theta$:
\[
\eval_{H,A}\circ(u_H\ot\id_{[H,A]})\circ\theta
= \eval_{H,A}\circ(\id_H\ot\theta)\circ(u_H\ot\id_A)
\overset{\eqref{eq:curry}}{=} \gamma\circ(u_H\ot\id_A)
\overset{\eqref{eq:pa1}}{=} \id_A.
\]

We rewrite the chain of the proof of~\eqref{eq:gl2}, with each diagram replaced by its composite:
\begin{align*}
\delta\circ(u_H\ot\id_A)
&\overset{\text{def. }\delta}{=} \triangleright\circ(\id_H\ot\theta)\circ(u_H\ot\id_A)
= \triangleright\circ(u_H\ot\id_{[H,A]})\circ\theta
\overset{\eqref{eq:lm}}{=} \theta.
\end{align*}

We rewrite the chain of the proof of~\eqref{eq:gl3}, with each diagram replaced by its composite:
\begin{align*}
\eval_{H,A}\circ(\id_H\ot\delta)
&\overset{\text{def. }\delta}{=} \eval_{H,A}\circ(\id_H\ot\triangleright)\circ(\id_{H\ot H}\ot\theta)\\
&\overset{\eqref{eq:conv_act2}}{=} \eval_{H,A}\circ(m_H\ot\id_{[H,A]})\circ(\id_{H\ot H}\ot\theta)\\
&= \eval_{H,A}\circ(\id_H\ot\theta)\circ(m_H\ot\id_A)
\overset{\eqref{eq:curry}}{=} \gamma\circ(m_H\ot\id_A).
\end{align*}

We rewrite the chain of the proof of~\eqref{eq:gl4}, with each diagram replaced by its composite, from the uncurried left side to the uncurried right side; its source is $H\ot A\ot H\ot A$. In the second composite, $c_2$ is $\id_H\ot c_{H,[H,A]}\ot\id_{[H,A]}$; in every other composite, $c_2$ is $\id_H\ot c_{H,A}\ot\id_{H\ot A}$, or $\id_H\ot c_{H,A}\ot\id_A$ after $\Delta_H\ot\id_{A\ot A}$. The two equalities without a tag are instances of the interchange law, and the step tagged~\eqref{eq:pa3} and the second step tagged~\eqref{eq:pa2} are applied from right to left:
\begin{align*}
&\eval_{H,A}\circ\bigl(\id_H\ot(m_{[H,A]}\circ(\theta\ot\delta))\bigr)\\
&\overset{\eqref{eq:conv3}}{=} m_A\circ(\eval_{H,A}\ot\eval_{H,A})\circ c_{2}\circ(\Delta_H\ot\theta\ot\delta)\\
&\overset{\eqref{eq:nat_braid}}{=} m_A\circ(\eval_{H,A}\ot\eval_{H,A})\circ(\id_H\ot\theta\ot\id_H\ot\delta)\circ c_{2}\circ(\Delta_H\ot\id_{A\ot H\ot A})\\
&\overset{\substack{\eqref{eq:curry}\\\eqref{eq:gl3}}}{=} m_A\circ\bigl(\gamma\ot(\gamma\circ(m_H\ot\id_A))\bigr)\circ c_{2}\circ(\Delta_H\ot\id_{A\ot H\ot A})\\
&= m_A\circ(\gamma\ot\gamma)\circ(\id_{H\ot A}\ot m_H\ot\id_A)\circ c_{2}\circ(\Delta_H\ot\id_{A\ot H\ot A})\\
&\overset{\eqref{eq:alg}}{=} m_A\circ\bigl((\gamma\circ(\id_H\ot m_A))\ot\gamma\bigr)\circ(\id_{H\ot A}\ot u_A\ot m_H\ot\id_A)\circ c_{2}\circ(\Delta_H\ot\id_{A\ot H\ot A})\\
&\overset{\eqref{eq:pa2}}{=} m_A\circ\bigl((m_A\circ(\gamma\ot\gamma)\circ c_{2}\circ(\Delta_H\ot\id_{A\ot A}))\ot\gamma\bigr)\circ(\id_{H\ot A}\ot u_A\ot m_H\ot\id_A)\\*
&\qquad\circ c_{2}\circ(\Delta_H\ot\id_{A\ot H\ot A})\\
&\overset{\substack{\eqref{eq:nat_braid},\,\eqref{eq:braid2}\\\eqref{eq:coalg},\,\eqref{eq:alg}}}{=} m_A\circ\bigl(\gamma\ot(m_A\circ(\gamma\ot\gamma)\circ(\id_H\ot u_A\ot m_H\ot\id_A)\circ(\Delta_H\ot\id_{H\ot A}))\bigr)\\*
&\qquad\circ c_{2}\circ(\Delta_H\ot\id_{A\ot H\ot A})\\
&\overset{\eqref{eq:pa3}}{=} m_A\circ\bigl(\gamma\ot(\gamma\circ(\id_H\ot\gamma))\bigr)\circ c_{2}\circ(\Delta_H\ot\id_{A\ot H\ot A})\\
&= m_A\circ(\gamma\ot\gamma)\circ c_{2}\circ(\Delta_H\ot\id_{A\ot A})\circ(\id_{H\ot A}\ot\gamma)\\
&\overset{\eqref{eq:pa2}}{=} \gamma\circ(\id_H\ot m_A)\circ(\id_{H\ot A}\ot\gamma)\\
&\overset{\eqref{eq:curry}}{=} \eval_{H,A}\circ\bigl(\id_H\ot(\theta\circ m_A\circ(\id_A\ot\gamma))\bigr).
\end{align*}

We rewrite the chain of the proof of~\eqref{eq:gl5}, with each diagram replaced by its composite:
\begin{align*}
m_{[H,A]}\circ(\theta\ot\theta)
&\overset{\eqref{eq:gl2}}{=} m_{[H,A]}\circ(\theta\ot\delta)\circ(\id_A\ot u_H\ot\id_A)\\
&\overset{\eqref{eq:gl4}}{=} \theta\circ m_A\circ(\id_A\ot\gamma)\circ(\id_A\ot u_H\ot\id_A)
\overset{\eqref{eq:pa1}}{=} \theta\circ m_A.
\end{align*}

We rewrite the chain of the proof of~\eqref{eq:gl6}, with each diagram replaced by its composite:
\begin{align*}
&m_{[H,A]}\circ(\delta\ot\delta)\\
&\quad\overset{\text{def. }\delta}{=} m_{[H,A]}\circ(\triangleright\ot\triangleright)\circ(\id_H\ot\theta\ot\id_H\ot\theta)\\
&\quad\overset{\eqref{eq:mult2}}{=} \triangleright\circ(\id_H\ot m_{[H,A]})\circ(\id_{H\ot[H,A]}\ot\triangleright)\circ(\id_{H\ot[H,A]}\ot m_H\ot\id_{[H,A]})\\
&\qquad\quad\circ(\id_{H\ot[H,A]}\ot S\ot\id_{H\ot[H,A]})\circ c_{2}\circ(\Delta_H\ot\theta\ot\id_H\ot\theta)\\
&\quad\overset{\eqref{eq:nat_braid}}{=} \triangleright\circ(\id_H\ot m_{[H,A]})\circ(\id_{H\ot[H,A]}\ot\triangleright)\circ(\id_{H\ot[H,A]}\ot m_H\ot\theta)\\
&\qquad\quad\circ(\id_H\ot\theta\ot S\ot\id_{H\ot A})\circ c_{2}\circ(\Delta_H\ot\id_{A\ot H\ot A})\\
&\quad\overset{\text{def. }\delta}{=} \triangleright\circ(\id_H\ot m_{[H,A]})\circ(\id_{H\ot[H,A]}\ot\delta)\circ(\id_H\ot\theta\ot m_H\ot\id_A)\\
&\qquad\quad\circ(\id_{H\ot A}\ot S\ot\id_{H\ot A})\circ c_{2}\circ(\Delta_H\ot\id_{A\ot H\ot A})\\
&\quad\overset{\eqref{eq:gl4}}{=} \triangleright\circ(\id_H\ot\theta)\circ(\id_H\ot m_A)\circ(\id_{H\ot A}\ot\gamma)\circ(\id_{H\ot A}\ot m_H\ot\id_A)\\
&\qquad\quad\circ(\id_{H\ot A}\ot S\ot\id_{H\ot A})\circ c_{2}\circ(\Delta_H\ot\id_{A\ot H\ot A})\\
&\quad\overset{\text{def. }\delta}{=} \delta\circ(\id_H\ot m_A)\circ(\id_{H\ot A}\ot\gamma)\circ(\id_{H\ot A}\ot m_H\ot\id_A)\circ(\id_{H\ot A}\ot S\ot\id_{H\ot A})\\
&\qquad\quad\circ c_{2}\circ(\Delta_H\ot\id_{A\ot H\ot A}).
\end{align*}

\subsection*{Theorem~\ref{thm:globalization}, Part~1}
We rewrite the chain of Part~1 of the proof of Theorem~\ref{thm:globalization}, with each diagram replaced by its composite:
\begin{align*}
\eval_{H,A}\circ(u_H\ot\delta)
&= \eval_{H,A}\circ(\id_H\ot\delta)\circ(u_H\ot\id_{H\ot A})\\
&\overset{\eqref{eq:gl3}}{=} \gamma\circ(m_H\ot\id_A)\circ(u_H\ot\id_{H\ot A})
\overset{\eqref{eq:alg}}{=} \gamma.
\end{align*}

\subsection*{Theorem~\ref{thm:globalization}, Part~2}
We rewrite the two chains of Part~2 of the proof of Theorem~\ref{thm:globalization}, with each diagram replaced by its composite. For the first display,
\begin{align*}
m_{[H,A]}\circ(\theta\ot\delta)
&\overset{\substack{\text{def. }\theta_0\\\text{epi-mono}}}{=} m_{[H,A]}\circ(\iota^\delta\circ\theta_0\ot\iota^\delta\circ e^\delta)
= m_{[H,A]}\circ(\iota^\delta\ot\iota^\delta)\circ(\theta_0\ot e^\delta)\\
&\overset{\text{def. }m_B}{=} \iota^\delta\circ m_B\circ(\theta_0\ot e^\delta)
= \iota^\delta\circ m_B\circ(\theta_0\ot\id_B)\circ(\id_A\ot e^\delta),
\end{align*}
where the step tagged ``epi-mono'' uses $\delta=\iota^\delta\circ e^\delta$. For the second display,
\begin{align*}
\theta\circ m_A\circ(\id_A\ot\gamma)
&\overset{\text{def. }\theta_0}{=} \iota^\delta\circ\theta_0\circ m_A\circ(\id_A\ot\gamma)
\overset{\eqref{eq:pi}}{=} \iota^\delta\circ\theta_0\circ m_A\circ\bigl(\id_A\ot(\pi\circ e^\delta)\bigr)\\
&\overset{\text{def. }\rho}{=} \iota^\delta\circ\theta_0\circ\rho\circ(\id_A\ot e^\delta).
\end{align*}

\subsection*{Theorem~\ref{thm:globalization}, Part~3}
We rewrite the chain of Part~3 of the proof of Theorem~\ref{thm:globalization}, with its diagram replaced by its composite:
\[
\rho\circ(\id_A\ot\theta_0)
\overset{\text{def. }\rho}{=} m_A\circ\bigl(\id_A\ot(\pi\circ\theta_0)\bigr)
\overset{\eqref{eq:pi}}{=} m_A.
\]

\subsection*{Theorem~\ref{thm:globalization}, Part~4}
We rewrite the chain of Part~4 of the proof of Theorem~\ref{thm:globalization}, with each diagram replaced by its composite; for $B=\Img(\delta)$, Lemmas~\ref{lem:submod} and~\ref{lem:B_module_alg} give~\eqref{eq:submod} in the form $\iota^\delta\circ\triangleright_B=\triangleright\circ(\id_H\ot\iota^\delta)$:
\[
\delta
\overset{\text{def. }\delta}{=} \triangleright\circ(\id_H\ot\theta)
\overset{\text{def. }\theta_0}{=} \triangleright\circ(\id_H\ot\iota^\delta\circ\theta_0)
\overset{\eqref{eq:submod}}{=} \iota^\delta\circ\triangleright_B\circ(\id_H\ot\theta_0).
\]

\subsection*{Theorem~\ref{thm:globalization}, Part~5}
We rewrite the chain of Part~5 of the proof of Theorem~\ref{thm:globalization}, with its diagram replaced by its composite:
\[
\gamma^{\theta_0}
\overset{\substack{\eqref{eq:ind}\\\text{def. }\rho}}{=} m_A\circ\bigl(u_A\ot(\pi\circ\triangleright_B\circ(\id_H\ot\theta_0))\bigr)
\overset{\eqref{eq:alg}}{=} \pi\circ\triangleright_B\circ(\id_H\ot\theta_0)
\overset{\eqref{eq:e_delta}}{=} \pi\circ e^\delta
\overset{\eqref{eq:pi}}{=} \gamma.
\]

\subsection*{Lemma~\ref{lem:env_identity}}

We rewrite the chain of the proof of Lemma~\ref{lem:env_identity}, with each diagram replaced by its composite; $(\Img(\theta'),\iota^{\theta'},\rho')$ is the right ideal of~\eqref{cond:ea2}, $\gamma'$ the partial action that it induces, and the third composite writes the unit of $\Img(\theta')$ as $e^{\theta'}\circ u_A$; the identity~\eqref{eq:ri1} is applied from right to left:

\begin{align*}
&\iota^{\theta'}\circ e^{\theta'}\circ\gamma\\
&\overset{\eqref{cond:ea3}}{=} \iota^{\theta'}\circ\gamma'\circ(\id_H\ot e^{\theta'})\\
&\overset{\eqref{eq:ind}}{=} \iota^{\theta'}\circ\rho'\circ(\id_{\Img(\theta')}\ot\triangleright')\circ\bigl((e^{\theta'}\circ u_A)\ot\id_H\ot(\iota^{\theta'}\circ e^{\theta'})\bigr)\\
&\overset{\eqref{eq:ri1}}{=} m_{B'}\circ\bigl((\iota^{\theta'}\circ e^{\theta'}\circ u_A)\ot(\triangleright'\circ(\id_H\ot(\iota^{\theta'}\circ e^{\theta'})))\bigr)
\end{align*}

\subsection*{Lemma~\ref{lem:comparison}}

We rewrite the chains of Parts~(i) and~(ii) of the proof of Lemma~\ref{lem:comparison}, with each diagram replaced by its composite and $\Psi_{B'}$ expanded using~\eqref{eq:psi}. Part~(i), where the steps tagged~\eqref{eq:phi} after the first and~\eqref{eq:conv_act2} apply them from right to left:

\begin{align*}
&\eval_{H,A}\circ(\id_H\ot\Phi_{B'})\circ(\id_H\ot\triangleright')\\
&\overset{\eqref{eq:phi}}{=} \rho'\circ(\id_A\ot\triangleright')\circ(\id_{A\ot H}\ot\triangleright')\circ(u_A\ot\id_{H\ot H\ot B'})\\
&\overset{\eqref{eq:lm}}{=} \rho'\circ(\id_A\ot\triangleright')\circ(u_A\ot m_H\ot\id_{B'})\\
&\overset{\eqref{eq:phi}}{=} \eval_{H,A}\circ(m_H\ot\Phi_{B'})\\
&\overset{\eqref{eq:conv_act2}}{=} \eval_{H,A}\circ(\id_H\ot\triangleright)\circ(\id_{H\ot H}\ot\Phi_{B'})
\end{align*}

Part~(ii), where $c_3$ is $\id_{A\ot H}\ot c_{H,B'}\ot\id_{B'}$, $c_2$ is $\id_H\ot c_{H,B'}\ot\id_{B'}$ in the sixth to eighth composites and $\id_H\ot c_{H,[H,A]}\ot\id_{[H,A]}$ in the ninth, and the steps tagged~\eqref{eq:ri2}, \eqref{eq:phi} after the first, and~\eqref{eq:conv3} apply them from right to left:

\begin{align*}
&\eval_{H,A}\circ(\id_H\ot\Phi_{B'})\circ(\id_H\ot m_{B'})\\
&\overset{\eqref{eq:phi}}{=} \rho'\circ(\id_A\ot\triangleright')\circ(u_A\ot\id_H\ot m_{B'})\\
&\overset{\eqref{eq:ga1}}{=} \rho'\circ(\id_A\ot m_{B'})\circ(\id_A\ot\triangleright'\ot\triangleright')\circ c_3\circ(u_A\ot\Delta_H\ot\id_{B'\ot B'})\\
&\overset{\eqref{eq:ri2}}{=} \rho'\circ(\rho'\ot\id_{B'})\circ(\id_A\ot\triangleright'\ot\triangleright')\circ c_3\circ(u_A\ot\Delta_H\ot\id_{B'\ot B'})\\
&\overset{\eqref{eq:ri7}}{=} \rho'\circ(\id_A\ot\theta')\circ(\rho'\ot\rho')\circ(\id_{A\ot B'}\ot u_A\ot\id_{B'})\\
&\qquad\circ(\id_A\ot\triangleright'\ot\triangleright')\circ c_3\circ(u_A\ot\Delta_H\ot\id_{B'\ot B'})\\
&\overset{\eqref{eq:ri4}}{=} m_A\circ(\rho'\ot\rho')\circ(u_A\ot\triangleright'\ot u_A\ot\triangleright')\circ c_2\circ(\Delta_H\ot\id_{B'\ot B'})\\
&\overset{\eqref{eq:phi}}{=} m_A\circ(\eval_{H,A}\ot\rho')\circ(\id_H\ot\Phi_{B'}\ot u_A\ot\triangleright')\circ c_2\circ(\Delta_H\ot\id_{B'\ot B'})\\
&\overset{\eqref{eq:phi}}{=} m_A\circ(\eval_{H,A}\ot\eval_{H,A})\circ(\id_H\ot\Phi_{B'}\ot\id_H\ot\Phi_{B'})\circ c_2\circ(\Delta_H\ot\id_{B'\ot B'})\\
&\overset{\eqref{eq:nat_braid}}{=} m_A\circ(\eval_{H,A}\ot\eval_{H,A})\circ c_2\circ(\Delta_H\ot\Phi_{B'}\ot\Phi_{B'})\\
&\overset{\eqref{eq:conv3}}{=} \eval_{H,A}\circ\bigl(\id_H\ot(m_{[H,A]}\circ(\Phi_{B'}\ot\Phi_{B'}))\bigr)
\end{align*}

\subsection*{Proposition~\ref{prop:minimal_forms}}

We rewrite the three chains of the proof of Proposition~\ref{prop:minimal_forms}, which give~\eqref{eq:forms1} to~\eqref{eq:forms3}, with each diagram replaced by its composite; the step of the second is~\eqref{eq:submodule}, applied from right to left, and the step of the third applies~\eqref{eq:ri1} from right to left:

\begin{gather*}
\rho'\circ\bigl(u_A\ot(\triangleright'\circ(u_H\ot\id_{B'}))\bigr)\overset{\eqref{eq:lm}}{=}\rho'\circ(u_A\ot\id_{B'}),\\
\rho'\circ\bigl(u_A\ot(\triangleright'\circ(\id_H\ot j))\bigr)\overset{\eqref{eq:submodule}}{=}\rho'\circ\bigl(u_A\ot(j\circ\triangleright_M)\bigr),\\
\theta'\circ\rho'\circ(u_A\ot j)\overset{\eqref{eq:ri1}}{=}m_{B'}\circ\bigl((\theta'\circ u_A)\ot j\bigr).
\end{gather*}

\subsection*{Lemma~\ref{lem:hom_alpha}}

We rewrite the three chains of the proof of Lemma~\ref{lem:hom_alpha}, with each diagram replaced by its composite; $\triangleright$ is the action of Proposition~\ref{prop:conv_act} on $[H,A_1]$ and on $[H,A_2]$, and, in each of the first two chains, a step that carries the tag of an earlier step of the same chain applies it from right to left. The first chain:

\begin{align*}
&\eval_{H,A_2}\circ(\id_H\ot[\id_H,\alpha])\circ(\id_H\ot\triangleright)\\
&\overset{\eqref{eq:curry1}}{=} \alpha\circ\eval_{H,A_1}\circ(\id_H\ot\triangleright)\\
&\overset{\eqref{eq:conv_act2}}{=} \alpha\circ\eval_{H,A_1}\circ(m_H\ot\id_{[H,A_1]})\\
&\overset{\eqref{eq:curry1}}{=} \eval_{H,A_2}\circ(m_H\ot[\id_H,\alpha])\\
&\overset{\eqref{eq:conv_act2}}{=} \eval_{H,A_2}\circ(\id_H\ot\triangleright)\circ(\id_{H\ot H}\ot[\id_H,\alpha])
\end{align*}

The second chain, where $c_2$ is $\id_H\ot c_{H,[H,A_1]}\ot\id_{[H,A_1]}$ in the third to sixth composites and $\id_H\ot c_{H,[H,A_2]}\ot\id_{[H,A_2]}$ in the seventh, and the step tagged \emph{hyp.} is the multiplicativity of~$\alpha$:

\begin{align*}
&\eval_{H,A_2}\circ\bigl(\id_H\ot([\id_H,\alpha]\circ m_{[H,A_1]})\bigr)\\
&\overset{\eqref{eq:curry1}}{=} \alpha\circ\eval_{H,A_1}\circ(\id_H\ot m_{[H,A_1]})\\
&\overset{\eqref{eq:conv3}}{=} \alpha\circ m_{A_1}\circ(\eval_{H,A_1}\ot\eval_{H,A_1})\circ c_2\circ(\Delta_H\ot\id_{[H,A_1]\ot[H,A_1]})\\
&\overset{\text{hyp.}}{=} m_{A_2}\circ(\alpha\ot\alpha)\circ(\eval_{H,A_1}\ot\eval_{H,A_1})\circ c_2\circ(\Delta_H\ot\id_{[H,A_1]\ot[H,A_1]})\\
&\overset{\eqref{eq:curry1}}{=} m_{A_2}\circ\bigl((\alpha\circ\eval_{H,A_1})\ot(\eval_{H,A_2}\circ(\id_H\ot[\id_H,\alpha]))\bigr)\\
&\qquad\circ c_2\circ(\Delta_H\ot\id_{[H,A_1]\ot[H,A_1]})\\
&\overset{\eqref{eq:curry1}}{=} m_{A_2}\circ(\eval_{H,A_2}\ot\eval_{H,A_2})\circ(\id_H\ot[\id_H,\alpha]\ot\id_H\ot[\id_H,\alpha])\\
&\qquad\circ c_2\circ(\Delta_H\ot\id_{[H,A_1]\ot[H,A_1]})\\
&\overset{\eqref{eq:nat_braid}}{=} m_{A_2}\circ(\eval_{H,A_2}\ot\eval_{H,A_2})\circ c_2\circ(\Delta_H\ot[\id_H,\alpha]\ot[\id_H,\alpha])\\
&\overset{\eqref{eq:conv3}}{=} \eval_{H,A_2}\circ\bigl(\id_H\ot(m_{[H,A_2]}\circ([\id_H,\alpha]\ot[\id_H,\alpha]))\bigr)
\end{align*}

The third chain, where the step tagged \emph{hyp.} is the identity $\alpha\circ\gamma_1=\gamma_2\circ(\id_H\ot\alpha)$, and where the first step tagged~\eqref{eq:curry} applies it from right to left and the second from left to right:

\begin{align*}
&\eval_{H,A_2}\circ\bigl(\id_H\ot([\id_H,\alpha]\circ\widehat{\gamma_1})\bigr)\\
&\overset{\eqref{eq:curry1}}{=} \alpha\circ\eval_{H,A_1}\circ(\id_H\ot\widehat{\gamma_1})\\
&\overset{\eqref{eq:curry}}{=} \alpha\circ\gamma_1\\
&\overset{\text{hyp.}}{=} \gamma_2\circ(\id_H\ot\alpha)\\
&\overset{\eqref{eq:curry}}{=} \eval_{H,A_2}\circ\bigl(\id_H\ot(\widehat{\gamma_2}\circ\alpha)\bigr)
\end{align*}

\subsection*{Lemma~\ref{lem:central_unit}}

We rewrite the two chains of the proof of Lemma~\ref{lem:central_unit}, with each diagram replaced by its composite; the step tagged \emph{central} uses the centrality of $j\circ u_A$. The first chain:
\begin{align*}
& m_R\circ (\id_R\ot j)\circ (\id_R\ot u_A)\\
& \overset{\eqref{eq:li1}}{=} j\circ \lambda\circ (\id_R\ot u_A)\\
& \overset{\substack{\eqref{eq:alg}\\\eqref{eq:central_mult}}}{=} m_R\circ (j\ot j)\circ (u_A\ot \lambda)\circ (\id_R\ot u_A)\\
& \overset{\eqref{eq:li1}}{=} m_R\circ (j\ot m_R)\circ (\id_{A\ot R}\ot j)\circ (u_A\ot \id_R\ot u_A)\\
& \overset{\eqref{eq:alg}}{=} m_R\circ (m_R\ot \id_R)\circ (j\ot \id_R\ot j)\circ (u_A\ot \id_R\ot u_A)\\
& \overset{\eqref{eq:central_rho}}{=} m_R\circ (j\ot \id_R)\circ (\rho\ot j)\circ (u_A\ot \id_R\ot u_A)\\
& \overset{\substack{\eqref{eq:central_mult}\\\eqref{eq:alg}}}{=} j\circ \rho\circ (u_A\ot \id_R)\\
& \overset{\eqref{eq:central_rho}}{=} m_R\circ (j\ot \id_R)\circ (u_A\ot \id_R).
\end{align*}
The second chain, whose first step is the definition of~$\lambda$:
\begin{align*}
& j\circ\lambda\\
& \overset{\text{def. }\lambda}{=} j\circ \rho\circ (u_A\ot m_R)\circ (\id_R\ot j)\\
& \overset{\eqref{eq:central_rho}}{=} m_R\circ (j\ot \id_R)\circ (u_A\ot m_R)\circ (\id_R\ot j)\\
& \overset{\eqref{eq:alg}}{=} m_R\circ (m_R\ot \id_R)\circ (j\ot \id_{R\ot R})\circ (u_A\ot \id_R\ot j)\\
& \overset{\text{central}}{=} m_R\circ (m_R\ot \id_R)\circ (\id_R\ot j\ot \id_R)\circ (\id_R\ot u_A\ot j)\\
& \overset{\eqref{eq:alg}}{=} m_R\circ (\id_R\ot m_R)\circ (\id_R\ot j\ot \id_R)\circ (\id_R\ot u_A\ot j)\\
& \overset{\substack{\eqref{eq:central_mult}\\\eqref{eq:alg}}}{=} m_R\circ (\id_R\ot j).
\end{align*}

\subsection*{Lemma~\ref{lem:pa4_conv}}

We rewrite the chain of the proof of Lemma~\ref{lem:pa4_conv}, with each diagram replaced by its composite; $\triangleright$ is the action of Proposition~\ref{prop:conv_act} on~$[H,A]$:
\begin{align*}
& \eval_{H,A}\circ (\id_H\ot m_{[H,A]})\circ (\id_{H\ot [H,A]}\ot \theta)\circ (\id_H\ot \triangleright\ot u_A)\circ (\id_{H\ot H}\ot \theta)\\
& \overset{\eqref{eq:conv3}}{=} m_A\circ (\eval_{H,A}\ot \eval_{H,A})\circ c_2\circ (\Delta_H\ot \id_{[H,A]}\ot \theta)\circ (\id_H\ot \triangleright\ot u_A)\circ (\id_{H\ot H}\ot \theta)\\
& \overset{\substack{\eqref{eq:nat_braid}\\\eqref{eq:braid1}}}{=} m_A\circ (\eval_{H,A}\ot \id_A)\circ (\id_H\ot \triangleright\ot \eval_{H,A})\circ (\id_{H\ot H}\ot \theta\ot \id_{H\ot [H,A]})\circ c_{2\mid 3,4}\\
& \qquad\circ (\Delta_H\ot \id_{H\ot A}\ot \theta)\circ (\id_{H\ot H\ot A}\ot u_A)\\
& \overset{\eqref{eq:conv_act2}}{=} m_A\circ (\eval_{H,A}\ot \id_A)\circ (m_H\ot \theta\ot \eval_{H,A})\circ c_{2\mid 3,4}\circ (\Delta_H\ot \id_{H\ot A}\ot \theta)\circ (\id_{H\ot H\ot A}\ot u_A)\\
& \overset{\eqref{eq:curry}}{=} m_A\circ (\gamma\ot \id_A)\circ (m_H\ot \id_A\ot \eval_{H,A})\circ c_{2\mid 3,4}\circ (\Delta_H\ot \id_{H\ot A}\ot \theta)\circ (\id_{H\ot H\ot A}\ot u_A)\\
& \overset{\eqref{eq:curry}}{=} m_A\circ (\gamma\ot \id_A)\circ (m_H\ot \id_A\ot \gamma)\circ c_{2\mid 3,4}\circ (\Delta_H\ot \id_{H\ot A}\ot u_A).
\end{align*}

\subsection*{Proposition~\ref{prop:two_sided}}

We rewrite the two chains of the proof of Proposition~\ref{prop:two_sided}(i), with each diagram replaced by its composite; the step tagged \emph{central} uses the centrality of $\theta'\circ u_A$. The first chain:
\begin{align*}
& \theta'\circ \gamma\circ (\id_H\ot \gamma)\\
& \overset{\eqref{eq:env_identity}}{=} m_{B'}\circ (\id_{B'}\ot \triangleright')\circ (\theta'\ot \id_H\ot \theta')\circ (u_A\ot \id_H\ot \gamma)\\
& \overset{\eqref{eq:env_central}}{=} m_{B'}\circ (\id_{B'}\ot \triangleright')\circ (\id_{B'\ot H}\ot m_{B'})\circ (\id_{B'\ot H\ot B'}\ot \theta')\circ (\id_{B'\ot H}\ot \triangleright'\ot u_A)\\
& \qquad\circ (\theta'\ot \id_{H\ot H}\ot \theta')\circ (u_A\ot \id_{H\ot H\ot A})\\
& \overset{\eqref{eq:ga1}}{=} m_{B'}\circ (\id_{B'}\ot m_{B'})\circ (\id_{B'}\ot \triangleright'\ot \triangleright')\circ c_3\circ (\id_{B'}\ot \Delta_H\ot \id_{B'}\ot \theta')\\
& \qquad\circ (\id_{B'\ot H}\ot \triangleright'\ot u_A)\circ (\theta'\ot \id_{H\ot H}\ot \theta')\circ (u_A\ot \id_{H\ot H\ot A})\\
& \overset{\substack{\eqref{eq:nat_braid}\\\eqref{eq:braid1}}}{=} m_{B'}\circ (\id_{B'}\ot m_{B'})\circ (\id_{B'}\ot \triangleright'\ot \id_{B'})\circ (\id_{B'\ot H}\ot \triangleright'\ot \triangleright')\\
& \qquad\circ (\id_{B'\ot H\ot H}\ot \theta'\ot \id_{H\ot B'})\circ c_{3\mid 4,5}\circ (\id_{B'}\ot \Delta_H\ot \id_{H\ot A}\ot \theta')\\
& \qquad\circ (\theta'\ot \id_{H\ot H\ot A}\ot u_A)\circ (u_A\ot \id_{H\ot H\ot A})\\
& \overset{\eqref{eq:lm}}{=} m_{B'}\circ (\id_{B'}\ot m_{B'})\circ (\id_{B'}\ot \triangleright'\ot \triangleright')\circ (\id_{B'}\ot m_H\ot \theta'\ot \id_{H\ot B'})\circ c_{3\mid 4,5}\\
& \qquad\circ (\id_{B'}\ot \Delta_H\ot \id_{H\ot A}\ot \theta')\circ (\theta'\ot \id_{H\ot H\ot A}\ot u_A)\circ (u_A\ot \id_{H\ot H\ot A}).
\end{align*}
The second chain:
\begin{align*}
& \theta'\circ m_A\circ (\gamma\ot \id_A)\circ (m_H\ot \id_A\ot \gamma)\circ c_{2\mid 3,4}\circ (\Delta_H\ot \id_{H\ot A}\ot u_A)\\
& \overset{\eqref{cond:ea1}}{=} m_{B'}\circ (\theta'\ot \id_{B'})\circ (\gamma\ot \theta')\circ (m_H\ot \id_A\ot \gamma)\circ c_{2\mid 3,4}\circ (\Delta_H\ot \id_{H\ot A}\ot u_A)\\
& \overset{\eqref{eq:env_central}}{=} m_{B'}\circ (m_{B'}\ot \theta')\circ (\id_{B'}\ot \theta'\ot \id_A)\circ (\triangleright'\ot u_A\ot \id_A)\circ (m_H\ot \theta'\ot \gamma)\circ c_{2\mid 3,4}\\
& \qquad\circ (\Delta_H\ot \id_{H\ot A}\ot u_A)\\
& \overset{\eqref{eq:env_identity}}{=} m_{B'}\circ (\id_{B'}\ot m_{B'})\circ (\id_{B'\ot B'}\ot \triangleright')\circ (\id_{B'}\ot \theta'\ot \id_H\ot \theta')\\
& \qquad\circ (m_{B'}\ot u_A\ot \id_{H\ot A})\circ (\id_{B'}\ot \theta'\ot \id_{H\ot A})\circ (\triangleright'\ot u_A\ot \id_{H\ot A})\\
& \qquad\circ (m_H\ot \theta'\ot \id_{H\ot A})\circ c_{2\mid 3,4}\circ (\Delta_H\ot \id_{H\ot A}\ot u_A)\\
& \overset{\eqref{eq:alg}}{=} m_{B'}\circ (m_{B'}\ot \id_{B'})\circ (\id_{B'}\ot m_{B'}\ot \triangleright')\circ (\id_{B'\ot B'}\ot \theta'\ot \id_H\ot \theta')\\
& \qquad\circ (\id_{B'}\ot \theta'\ot u_A\ot \id_{H\ot A})\circ (\triangleright'\ot u_A\ot \id_{H\ot A})\circ (m_H\ot \theta'\ot \id_{H\ot A})\circ c_{2\mid 3,4}\\
& \qquad\circ (\Delta_H\ot \id_{H\ot A}\ot u_A)\\
& \overset{\substack{\eqref{cond:ea1}\\\eqref{eq:alg}}}{=} m_{B'}\circ (m_{B'}\ot \id_{B'})\circ (\id_{B'}\ot \theta'\ot \triangleright')\circ (\triangleright'\ot u_A\ot \id_H\ot \theta')\circ (m_H\ot \theta'\ot \id_{H\ot A})\\
& \qquad\circ c_{2\mid 3,4}\circ (\Delta_H\ot \id_{H\ot A}\ot u_A)\\
& \overset{\text{central}}{=} m_{B'}\circ (m_{B'}\ot \id_{B'})\circ (\theta'\ot \id_{B'\ot B'})\circ (u_A\ot \id_{B'}\ot \triangleright')\circ (\triangleright'\ot \id_H\ot \theta')\\
& \qquad\circ (m_H\ot \theta'\ot \id_{H\ot A})\circ c_{2\mid 3,4}\circ (\Delta_H\ot \id_{H\ot A}\ot u_A)\\
& \overset{\eqref{eq:alg}}{=} m_{B'}\circ (\theta'\ot m_{B'})\circ (u_A\ot \id_{B'}\ot \triangleright')\circ (\triangleright'\ot \id_H\ot \theta')\circ (m_H\ot \theta'\ot \id_{H\ot A})\\
& \qquad\circ c_{2\mid 3,4}\circ (\Delta_H\ot \id_{H\ot A}\ot u_A).
\end{align*}
The last composites of the two chains are equal by the interchange law, and both are the composite displayed after the two chains in the proof of Proposition~\ref{prop:two_sided}(i).